\documentclass[reqno,11pt,oneside]{amsart}

\usepackage{amsthm,amsmath,amssymb}
\usepackage{subfigure,graphicx,verbatim,longtable, epic,eepic,stmaryrd,rotating, xcolor, bm}

\usepackage{enumerate}

\usepackage[colorlinks]{hyperref}
\hypersetup{colorlinks = true, allcolors = blue}
\usepackage{extarrows}
\usepackage[all]{xy}
\usepackage[margin=1in]{geometry}
\newgeometry{left=3.18cm, right=3.18cm, top=2.54cm, bottom=2.54cm}

\usepackage{pgfplots,tikz}
\usepackage{xkeyval,tkz-base,tikz-3dplot}
\usetikzlibrary{arrows,calc,shapes,automata,backgrounds,petri,positioning,fadings,decorations.pathreplacing, spy, intersections}
\tikzset{>=stealth}
\usetikzlibrary{external}
\usetikzlibrary{decorations.markings}
\usetikzlibrary{lindenmayersystems}
\tikzset{
	external/system call={
		xelatex \tikzexternalcheckshellescape
		-halt-on-error -interaction=batchmode --shell-escape --enable-write18
		-jobname "\image" "\texsource"}
}
\def\nextAngle{0}
\tikzset{
	next angle/.style={
		in=#1+180, out=\nextAngle,
		prefix after command={\pgfextra{\def\nextAngle{#1}}}	},
	start angle/.style={
		out=#1, nangle=#1,	},
	nangle/.code={
		\def\nextAngle{#1}	}
}
\usepackage{etoolbox}
\AtBeginEnvironment{tikzcd}{\tikzexternaldisable}
\AtEndEnvironment{tikzcd}{\tikzexternalenable}

\theoremstyle{plain}

\newtheorem{thm}{Theorem}[section]
\newtheorem{lemma}[thm]{Lemma}
\newtheorem{cor}[thm]{Corollary}
\newtheorem{prop}[thm]{Proposition}

\theoremstyle{definition}
\newtheorem{example}[thm]{Example}
\newtheorem{mydef}[thm]{Definition}
\newtheorem{notation}[thm]{Notation}
\newtheorem{cond}[thm]{Condition}

\theoremstyle{remark}
\newtheorem{remark}[thm]{Remark}

\newtheorem*{namedtheorem}{\theoremname}
\newcommand{\theoremname}{testing}

\usepackage{arydshln, extarrows}
\usepackage{mathdots}
\newcommand{\mtrx}[2]{\begin{#1matrix}#2\end{#1matrix}}
\newcommand{\strx}[2]{\left(\begin{array}{#1}#2\end{array}\right)}

\def\bbn{\mathbb{N}}
\def\bbz{\mathbb{Z}}

\def\bbr{\mathbb{R}}
\def\bbc{\mathbb{C}}

\def\bbt{\mathbb{T}}

\def\mfd{\mathfrak{D}}
\def\mff{\mathfrak{f}}
\def\mfg{\mathfrak{g}}

\def\mch{\mathcal{H}}
\def\mcn{\mathcal{N}}

\newcommand{\dbar}{d\kern-3.8pt\bar{\phantom{q}}\kern-1.2pt}
\newcommand{\rsln}[2]{\mathfrak{R}_{#1}(#2)}
\newcommand{\rmfc}{\mathfrak{r}}

\newcommand{\pre}[1]{\langle{#1}\rangle}

\newcommand{\Xm}{\overline{X}}
\newcommand{\Ym}{\overline{Y}}

\newcommand{\rk}{{\rm rank}}

\newcommand{\diag}{{\rm diag}}
\newcommand{\ord}{{\rm ord}}
\newcommand{\sgn}{\text{sgn}}

\newcommand{\lcm}{{\rm lcm}}

\begin{document}

\title{On Heegaard diagrams of (1,1) knots}
\author{Cheng Chang}
\address{School of Mathematical Sciences, Peking University, Beijing, 100871, P. R. China}
\email{1901110009@pku.edu.cn}

\author{Xiliu Yang}
\address{School of Mathematics and Computational Science, Xiangtan University, Xiangtan, Hunan Province, 411105, P. R. China}
\email{yangxiliu@xtu.edu.cn}
\date{\today}

\maketitle

\begin{abstract}
	A $(1,1)$ knot in a lens space $L(p,q)$ admits a doubly pointed Heegaard diagram in a special form that is parameterized by four non-negative integers, say $ \mfd (a,b,c,d) $.
	Conversely, each quadruple of nonnegative integers satisfying $0\leq d<2a+b+c$ determines a formal diagram. We introduce parameters of the diagram and show how to compute them directly from the quadruple. These parameters provide an algebraic criterion for determining whether the diagram specifies a (1,1) knot.
	
	A \emph{geometric} presentation of the fundamental group of the knot complement is obtained from a Heegaard diagram $ \mfd (a,b,c,d) $ in a certain way. Given a presentation induced by a normalized standard diagram with $a>0$, we show how to recover all normalized standard diagrams inducing the given presentation. 
	We also give an algebraic way of checking whether a (2,1)-presentation satisfying some basic conditions is geometric.
\end{abstract}

\tableofcontents

\section{Introduction}\label{sec:introduction}

A properly embedded arc $ \gamma $ in a handlebody $ H $ is called \emph{trivial} if there exists an embedded disk $ D $ in $ H $ such that $ \gamma \subseteq \partial D $ and $ \partial D \cap \partial H = \partial D \setminus {\rm Int} \gamma $. A knot $ K $ in a three-manifold $ Y $ is called a \emph{(1,1) knot} if there exists a genus one Heegaard splitting $ Y = V_1 \cup V_2 $ such that $ K \cap V_i \ (i = 1, 2) $ is a properly embedded trivial arc.
Equivalently, $(1,1)$ knots are precisely those knots which admit genus one doubly pointed Heegaard diagrams $({T}^2,{\alpha},{\beta},z,w)$ (or \emph{$ (1,1) $ diagram} for brevity), see details in \cite{GMM05}.
Note that $Y$ must be the lens space $L(p,q) \ (0\leq q<p)$ or $S^1\times S^2$. In this paper, we only consider the (1,1) knots in lens spaces $ L(p,q) \ (0\leq q<p) $.

Knot Floer homology is a powerful invariant of null-homologous knots in a three-manifold. Building on Heegaard Floer homology \cite{OS01a, OS01b}, Peter Ozsv\'{a}th and Zolt\'{a}n Szab\'{o} \cite{OS04a} and Jacob Rasmussen \cite{Ras03} independently introduced knot Floer homology.
(1,1) knots are a frequently considered class of knots in Heegaard Floer theory, due to their richness and the fact that their knot Floer homology can be computed combinatorially \cite{GMM05,OS04a}.
The torus knots and two-bridge knots are (1,1) knots, and the Alexander polynomial of any knot in $ S^3 $ can be realized as that of a (1,1) knot in $ S^3 $ \cite{Fuj96}.
Nie \cite{Nie19} constructed infinitely many $ (1, 1) $ knots which are topologically slice, but not smoothly slice.
Himeno \cite{Him24} constructed infinitely many mutually non-concordant hyperbolic $ (1,1) $ knots whose Upsilon invariants are convex.
Alfieri, Celoria, and Stipsicz \cite{ACS21} established linear independence results in the smooth knot concordance group for certain families of alternating torus knots and twist knots. 
$(1,1)$ knots also provide examples of where the instanton knot homology $KHI$ and the knot Floer homology $\widehat{HFK}$ share the same dimension \cite{LY22,LY23} over $ \bbc $, which is closely related to \cite[Conjecture 7.24]{KM10}, which states that $ SHI (M, \gamma) \cong SFH(M, \gamma) \otimes \bbc $
for a balanced sutured manifold $ (M, \gamma) $.
Some important results have also been obtained for certain special (1,1) knots. In \cite{GLV18,BZ23}, the characterizations of $(1,1)$ L-space knots and $(1,1)$ almost L-space knots are given. 
Ye \cite{Ye23} classified \emph{constrained knots} in lens spaces using knot Floer homology and presentations of the fundamental groups of their complements. 

Given a (1,1) diagram $ \mch $ of a knot $ K $ in a lens space $ L(p,q) $, one can associate a two-generator, one-relator presentation $\pi$ of the fundamental group $\pi_1(L(p,q)\setminus K)$, called a {\em (2,1)-presentation}. Matthew Hedden, Jiajun Wang and the second author gave an algorithm \cite[Algorithms 4.1 and 5.4]{HWY23} to compute the knot Floer homology $ \widehat{HFK}(L(p,q), K) $ of the knot $ K $ from the presentation $ \pi $. One of the main goals of this paper is to establish a correspondence between standard (1,1) diagrams and their associated (2,1)-presentations.

Following Rasmussen \cite{Ras05}, every (1,1) diagram can be represented, up to isotopy, in a standard form parametrized by four nonnegative integers (here we use a different notation, see Section \ref{sec:preliminaries} for details). We call such a (1,1) diagram \emph{standard} and denote it by $ \mfd(a,b,c,d) $, $ a, b, c, d \in \bbn $. A standard diagram $ \mfd (a,b,c,d)$ is called \emph{normalized} if $b\le c$.
Although a standard diagram is described by four non-negative integers $a,b,c,d$, not every such quadruple determines a (1,1)-diagram of a knot. A central problem is therefore to characterize the quadruples for which the corresponding diagram represents a knot.
We assume $s=2a+b>0$ unless otherwise stated. Sections \ref{sec:newparameters}–\ref{sec:criteriondiagram} allow $a=0$. In Sections \ref{sec:presentation2K}–\ref{sec:criterionpresentation} we restrict attention to the case $a>0$.

In Section \ref{sec:newparameters}, we introduce several new parameters for standard (1,1) diagrams: the bunch parameter $\vec{k}$, the height parameters $\vec{h}$, the sign parameter $\vec{\delta}$ (Definition \ref{def:parameters of diagram}) and the length parameter $\vec{l}$ (Definition \ref{def:l parameter}), each of these parameters takes values in $ \bbz^3 $.
By the relation among the height parameters established in Lemma \ref{lemma:khdelta}, these parameters can be reduced to $\vec{K}$, $\vec{H} $, $\vec{L} $, and $\vec{\Delta} $, which take values in $ \bbz^2 $ (Notation \ref{note:reduced parameters}, Definition \ref{def:l parameter}). These parameters encode how the arcs are connected along the vertical lines and how their endpoints are identified under the twist determined by $d$.
\begin{thm}{\rm[Theorem \ref{thm:parameters}]}
	Let $ \mfd(a,b,c,d) $ be a standard (1,1) diagram specifying a knot in the lens space $ L(p ,q) $, where $ p > q \geq 0 $ and $ \gcd (p,q) = 1 $, and $ 2a+b > 0 $. Choose orientations of curves $ \alpha $ and $ \beta$ such that their intersection number $ \alpha\cdot\beta = p $. Let $ n = 2a+b+c $, and $ \tau $ be the period parameter. Then $ \tau \equiv q \pmod{p} $, and the reduced parameters $ \vec{K} $, $ \vec{H} $, $ \vec{L} $ and $ \vec{\Delta} $ of $ \mfd(a,b,c,d) $ satisfy
	\begin{equation}\label{eq:structure0}
		\mtrx{p}{\Delta_1&\Delta_3\\K_1&K_3}\mtrx{p}{h_1&l_1\\h_3&l_3}=\mtrx{p}{p&\tau\\n&d},
	\end{equation}
	and
	$$ \det \mtrx{p}{\Delta_1&\Delta_3\\K_1&K_3} = \tau n - pd, \quad  \det \mtrx{p}{h_1&l_1\\h_3&l_3} = \begin{cases}0,\quad& \text{ if } K_3=0,\\-1,& \text{ if } K_1,K_3>0,\end{cases} $$
\end{thm}

The preceding identities allow us to compute the reduced parameters $\vec{K}$, $\vec{H} $, $\vec{L}$ and $ \vec{\Delta}$ directly from the integers $a,b,c,d$. 
Thus, the parametrizations by $ (a,b,c,d) $ and by $ (a, b, \vec{H}, \vec{K}, \vec{L}, \vec{\Delta}) $ are equivalent.

\begin{thm}{\rm[Theorems \ref{thm:Delta,h,k from dbar,n,s} and \ref{thm:tau from a,b}]}
	Let $\mfd(a,b,c,d)$ be a standard $(1,1)$ diagram with $ 2a+b>0$. Then the reduced parameters $\vec{K}$, $\vec{H}$ and $\vec{L}$ can be computed directly from the triple $(2a+b+c, d, 2a+b)$. Moreover, the reduced sign parameter $\vec{\Delta}$ can be determined from $a,b,\vec{H},\vec{K} $ and $ \vec{L} $.
\end{thm}

In fact, to determine a standard $(1,1)$ diagram, only the parameters $a, b, \vec{K} $ and $ \vec{H} $ are required, except for the special case $ \vec{K} = (2a+b, 0) $ (called {\em isotropic}). This case can be completely classified and such isotropic diagrams are
$$ \mfd(a, b, (p-1)(2a+b), q(2a+b)), $$
where $ 0 \leq q < p $ and $ \gcd(2a,b) = \gcd(p,q) = 1 $. 
Under the stated coprimality conditions, each such diagram represents a knot in $L(p,q)$. (Corollary \ref{cor:s=gcd(n,d)}).

\begin{cor}{\rm [Corollary \ref{cor:2paraareequiv}]}
	For a non-isotropic standard (1,1) diagram, the parametrizations by $ (a,b,c,d) $ and $ (a,b,\vec H,\vec K) $ are equivalent.
\end{cor}

Furthermore, we find that for a standard $(1,1)$ diagram $ \mfd(a,b,c,d) $, the quadruple $ (a,b,c,d) $ must belong to
$$ 	\mcn=\{(a,b,c,d)\in\bbn^4 \,|\, d<2a+b+c, \ \gcd(2a+b+c,d) \leq 2a+b, \ \gcd(2a,b,c,d)=1 \}. $$
Although not every quadruple in $ \mcn $ determines a standard (1,1) diagram of a knot, each such quadruple defines a formal diagram 
(see Definition \ref{def:formal diagram} and Figure \ref{fig:HNF}). 
The parameters $\vec{k}$, $\vec{h}$, $\vec{l}$, and $\vec{\delta}$ can also be defined for formal diagrams, allowing us to establish an algebraic criterion for determining whether a formal diagram is standard.

\begin{thm}{\rm[Theorem \ref{thm:(a,b,c,d) geometric}]}
	Let $ D(a,b,c,d) $ be a formal diagram with $(a,b,c,d) \in \mcn $. Then its parameters $ \vec k,\vec h,\vec l $ can be computed directly from the triple $(2a+b+c,d,2a+b)$. Moreover, there is an algebraic criterion for checking whether $ D(a,b,c,d) $ is standard, involving the four integers $ a,b,c,d$.
\end{thm}

The algebraic criterion in Theorem \ref{thm:(a,b,c,d) geometric} depends only on $a,b,\vec h,\vec k$. Another advantage of the parametrization $ (a,b, \vec{h}, \vec{k})$, or equivalently $ (a,b, \vec{H}, \vec{K})$, is that these parameters can be recovered from the associated $(2,1)$-presentation when the standard diagram is normalized and $a>0$.
For simplicity, let
$${\mff}:\{\text{standard (1,1) diagrams}\}\to \{(2,1)\text{-presentations}\} $$
denote the map assigning to each standard diagram its associated (2,1)-presentation (see Section \ref{sec:preliminaries}).
Every (2,1)-presentation in the image of $ \mff$ must have the form
\begin{equation}\label{eq:normal (2,1)-presentation}
	\pre{X,Y\,|\,R(X,Y)=X^{\nu_1}Y^{\epsilon_1}X^{\nu_2}Y^{\epsilon_2}\cdots X^{\nu_s}Y^{\epsilon_s}},
\end{equation}
where $\nu_i\neq 0$, $\epsilon_{i}\in\{\pm 1\}$ for $1\leq i\leq s$.
A presentation $ \pi $ is called \emph{isotropic} if $ \pi = \mff(\mfd) $ for some isotropic diagram $ \mfd $. In fact, for a {normalized} standard diagram, isotropy is equivalent to the condition $|\nu_1|=\cdots=|\nu_s|$. In general, 
every normalized non-isotropic geometric presentation with $a>0$ satisfies the following conditions.
\begin{cond}\label{cond:Dg}~\hfill
	\begin{enumerate}
		\item\label{cond:reduced} $\nu_i\neq 0$, $\epsilon_{i}\in\{\pm 1\}$ for $1\leq i\leq s$, and $\displaystyle{\sum_{i=1}^s\nu_i=p>0}$. Both signs occur among the $ \nu_i $.
		
		\item $\gcd (|\nu_1|, \cdots, |\nu_s|) = 1 $.
		
		\item $R(X,Y)$ has no subword of the form $(XYX)^\pm$.
		
		\item\label{cond:3values} The set $\{|\nu_i|\,|\,1\leq i\leq s\}$ has two or three distinct elements. (Lemma \ref{lemma:khdelta})
		\begin{enumerate}
			\item\label{cond:3h} If $\{|\nu_i|\,|\,1\leq i\leq s\}$ has three distinct elements, say $u,v,w$ with $ u< v < w $, then $w=u+v$. (Lemma \ref{lemma:khdelta})
			
			\item\label{cond:2h} If $ \max \{|\nu_i|\} >2 $, let $u< v$ be the two smallest distinct values of $ |\nu_i| $. Then $R(X,Y)$ contains a subword of the form $(YX^lY)^\pm$ or $(\Ym X^lY)^\pm$ for some $ 0<l <u + v $.
			(Corollary \ref{lm:X^nu_i belongs when h_2>0})
			
			\item\label{cond:h12} If $\{|\nu_i|\,|\,1\leq i\leq s\}=\{1,2\}$ and $R(X,Y)$ contains neither $(YXY)^\pm$ nor $(YX^2Y)^\pm$, then exactly one type of subwords $(\Ym XY)^\pm$ and $(\Ym X^2Y)^\pm$ is contained in $R(X,Y)$. (Lemma \ref{lm:X^nu_i belongs when h_1=h_3}) 
		\end{enumerate}	
	\end{enumerate}
	Here, $R(X,Y)$ has a subword of the form $(W)^\pm$ means that either $W$ or $W^{-1}$ occurs as a subword of the cyclic relator $R(X,Y)$. We denote this by $(W)^\pm\subseteq R(X,Y)$.
\end{cond}
Conditions (1) and (3) follow from the construction of the relator and the ``anti-diagonal'' choice of slash lines in the standard (1,1) diagram. Condition (2) follows from Corollary \ref{cor:l}. The normalization condition $b\leq c$ can be expressed in terms of the relator as follows.
\begin{enumerate}\setcounter{enumi}{4}
	\item\label{cond:normalized} \label{cond:b<=c}  $\#\{(X\Ym X)^\pm\subseteq R(X,Y)\}\leq\#\{(X^2)^\pm\subseteq R(X,Y)\}$.
\end{enumerate}
As we shall see in Section \ref{sec:presentation2K}, the reconstruction of the diagram requires a suitable grouping of the occurrences of $X^{\nu_i}$ in $R(X,Y)$. Conditions (1)–(5) alone do not guarantee that such a grouping is well-defined. We therefore impose one further condition.
\begin{enumerate}\setcounter{enumi}{5}
	\item The relator $R(X,Y)$ satisfies the requirements of Definition \ref{def:admissible}\eqref{con:test}.
\end{enumerate}
We call a non-isotropic presentation $ \pi $ of the form \eqref{eq:normal (2,1)-presentation} \emph{admissible} if it satisfies Conditions (1)–(6).

For a (2,1)-presentation $ \pi=\pre{X,Y\,|\,R(X,Y)} = \mff(\mfd(a,b,c,d))$, where $ \mfd(a,b,c,d) $ is a standard diagram, the numbers $a,b $ and $c$ are uniquely determined by the relator $R(X,Y)$ as follows:
\begin{equation}\label{eq:abc}
	\begin{aligned}
		a & = \# \{ (X Y \Xm)^{\pm} \subseteq R(X,Y)\}, \\
		b & = \# \{ (X \Ym X)^{\pm} \subseteq R(X,Y)\}, \\
		c & = \# \{ (X^2)^{\pm} \subseteq R(X,Y)\}.
	\end{aligned}
\end{equation}
The set $\{|\nu_i|\,|\,1\leq i\leq s\}$ is closely related to the height parameters $\vec{h}$.
In fact, for a normalized non-isotropic geometric presentation with $a>0$, the height parameters $\vec{h}$ and the bunch parameters  $\vec{k}$ can be recovered from $R(X,Y)$ by Corollary \ref{lm:X^nu_i belongs when h_2>0} and Lemma \ref{lm:X^nu_i belongs when h_1=h_3}.
Consequently, the possible values of the twist parameter $d$, and hence $ \mff^{-1}(\pi)$, can be determined. 

\begin{thm}{\rm[Theorem \ref{thm:d from relator}]}
	Let $\pi=\pre{X,Y\,|\,R(X,Y)} $ be a normalized presentation in $ {\rm Im} \mff $. Let $ a, b, c$ be determined by Equation \eqref{eq:abc} and assume $a>0$. If $\pi$ is isotropic, then
	$$ \mff^{-1}(\pi) = \{ \mfd(a,b,c, (2a+b)q') \,|\, \gcd (p,q') =1, \ 0 < q' < p \}, $$
	where each diagram specifies a knot in $ L(p, q') $. Otherwise,
	$$ \mff^{-1}(\pi) = \{\mfd(a,b,c,d)\} $$
	which specifies a knot in $L(p,q) \ (0\leq q<p)$.
	In both cases, $p$ can be determined from $R(X,Y)$. In the non-isotropic case, $q$ and $d$ are uniquely determined, whereas in the isotropic case their possible values are given by the formula above.
\end{thm}


The reconstruction procedure in Theorem \ref{thm:d from relator} can also be applied to presentations not a priori known to belong to $ {\rm Im} \mff $.
By Proposition \ref{prop:test}, every admissible presentation $ \pi $ determines a unique candidate formal diagram $ D(a,b,c,d) $. Moreover, $\pi$ is geometric if and only if $ D(a,b,c,d) $ is standard and $\mff(D(a,b,c,d))=\pi$. This provides a method for determining whether an admissible presentation is geometric. 

However, evaluating $ \mff$ requires tracing the $\bm{\beta}$ curves in the associated formal diagram. 
To describe their connections algebraically, we introduce a \emph{transition matrix} for {candidate formal diagrams} with connected $ {\bm \beta} $ (Definition \ref{def:transition matrix}), which can be computed directly from $a,b,\vec k,\vec h$ (Proposition \ref{prop:transition matrix}). We also associate an \emph{immersed transition matrix} with each admissible presentation (Definition \ref{def:immersed transition matrix}), which can be computed directly from its relator (Proposition \ref{prop:immersed transition matrix}). Comparing these matrices yields a purely algebraic criterion for geometricity.

\begin{thm}{\rm[Theorem \ref{thm:criterion for hnf}]}\label{thm:main}
	There is an algebraic criterion for determining whether an admissible (2,1)-presentation is geometric.
\end{thm}

This criterion is relevant to the geometricity requirement of the knot Floer homology algorithm in \cite{HWY23}. 
For non-geometric presentations, it is natural to ask whether suitable presentation moves can transform them into geometric ones. We leave this question for future investigation.

\subsection*{Organization}
This paper is organized as follows.
In Section \ref{sec:newparameters}, we introduce the bunch, height, sign, length, and period parameters for standard (1,1) diagrams, establish relations among these parameters, and extend the constructions to formal diagrams.
In Section \ref{sec:d2K}, we give a way to compute the parameters $\vec{h}$, $\vec{k}$ and $\vec{l}$ directly from the parameter quadruple $(a,b,c,d)$ of a formal (1,1) diagram.
In Section \ref{sec:criteriondiagram}, we establish an algebraic criterion for determining whether a formal diagram is geometric.
In Section \ref{sec:presentation2K}, we provide a way to restore the underlying parameter quadruple $(a,b,c,d)$ from a normalized geometric presentation.
In Section \ref{sec:transitionmatrix}, we introduce transition matrices for formal diagrams and immersed transition matrices for admissible presentations, and describe how to compute them from the associated parameters and relators.
And in Section \ref{sec:criterionpresentation}, we use these transition matrices to give a criterion for an admissible presentation to be geometric.

\subsection*{Declaration of AI Use}
Most of the mathematical content of this paper was developed and written by the authors. AI suggested the addition of conditions \eqref{con:coprime} and \eqref{con:test} in Definition \ref{def:admissible} and the subsequent Proposition \ref{prop:test}. AI also assisted in refining the proof of Proposition \ref{prop:immersed transition matrix} and improving the English exposition. The authors take full responsibility for the content and correctness of this paper.

\subsection*{Acknowledgement}
The authors are grateful for discussions with Jiajun Wang and Shengyu Zou. The second author is grateful to BICMR, Peking University, as the main part of this work was completed during his stay there.

\newpage


\section{Preliminaries}\label{sec:preliminaries}

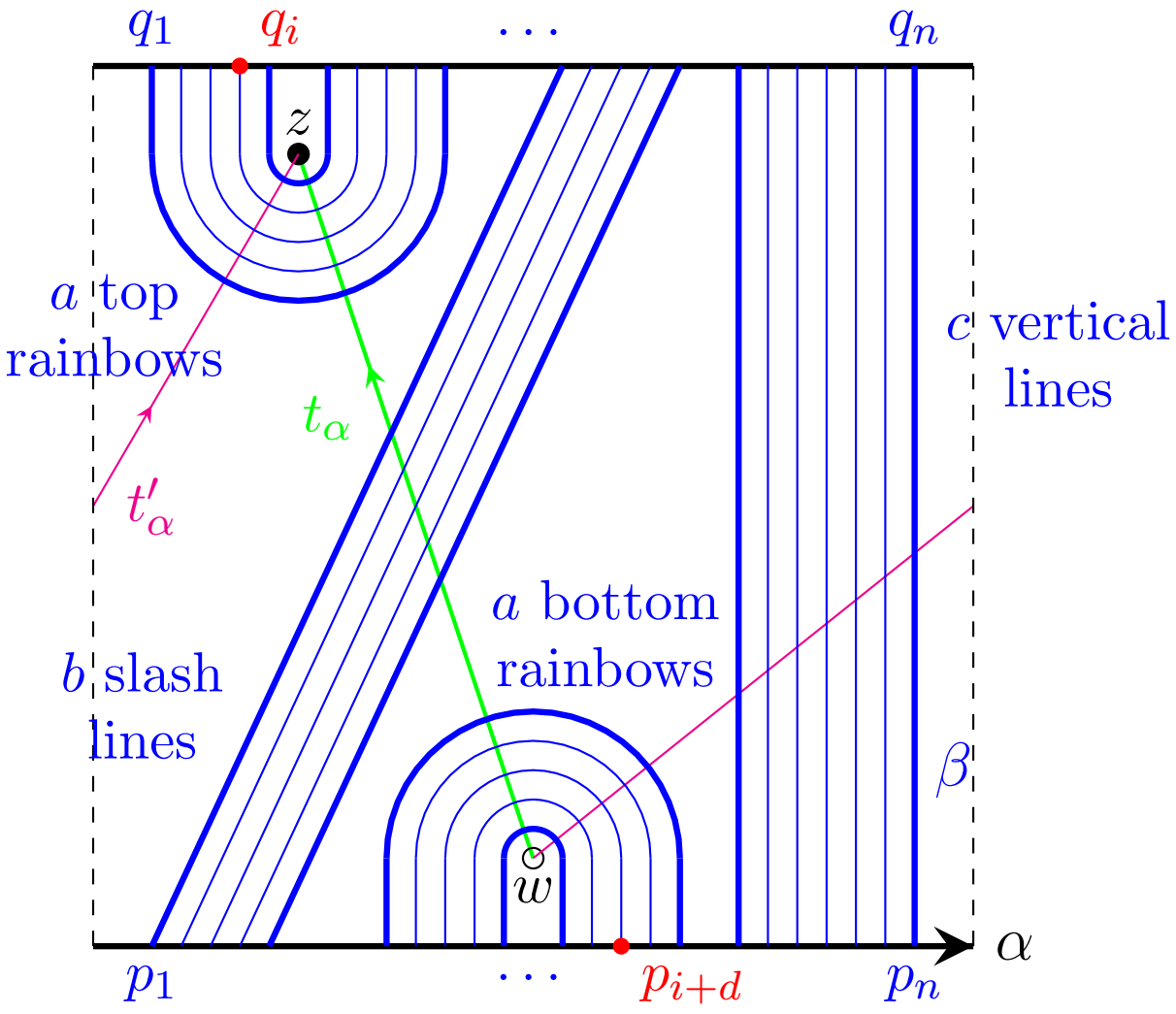
\begin{figure}[htbp]
	\centering
	\begin{tikzpicture}
		\def\y{2}
		\draw[very thick, decoration={markings, mark=at position 1 with {\arrow[scale=1.5]{>}}}, postaction={decorate}] (0,3*\y) -- (3*\y,3*\y)
		(0,0) -- (3*\y,0) node[right] {\large$ \alpha $};
		
		\draw[thick, green, decoration={markings, mark=at position 0.7 with \arrow{>}}, postaction={decorate}] (1.5*\y,0.3*\y) -- (0.7*\y,2.7*\y);
		\draw (1.5*\y,0.3*\y) circle(0.07) node[below] {$ w $};
		\draw[fill=black] (0.7*\y,2.7*\y) circle(0.07) node[above] {$ z $};
		\draw[green] (0.8*\y, 1.8*\y) node {$ t_{\alpha} $};
		
		\draw[magenta, decoration={markings, mark=at position 0.7 with \arrow{>}}, postaction={decorate}] (1.5*\y,0.3*\y) -- (3*\y,1.5*\y)
		(0,1.5*\y) -- (0.7*\y,2.7*\y);
		\draw[magenta] (0.2*\y, 1.5*\y) node {$ t'_{\alpha} $};
		
		\draw[very thick,blue](2.2*\y, 0) --  (2.2*\y, 3*\y)
		(2.8*\y, 0) --  (2.8*\y, 3*\y);
		\draw[thin,blue](2.3*\y, 0) --  (2.3*\y, 3*\y)
		(2.4*\y, 0) --  (2.4*\y, 3*\y)
		(2.5*\y, 0) --  (2.5*\y, 3*\y)
		(2.6*\y, 0) --  (2.6*\y, 3*\y)
		(2.7*\y, 0) --  (2.7*\y, 3*\y);
		\draw[blue] (2.8*\y, 0.6*\y) node[right] {\large$ \beta $};
		\draw[very thick, blue] (0.2*\y, 3*\y) -- (0.2*\y, 2.7*\y)
		(0.6*\y, 3*\y) -- (0.6*\y, 2.7*\y)
		(0.8*\y, 3*\y) -- (0.8*\y, 2.7*\y)
		(1.2*\y, 3*\y) -- (1.2*\y, 2.7*\y);
		\draw[thin, blue] (0.3*\y, 3*\y) -- (0.3*\y, 2.7*\y)
		(0.4*\y, 3*\y) -- (0.4*\y, 2.7*\y)
		(0.5*\y, 3*\y) -- (0.5*\y, 2.7*\y)
		(0.9*\y, 3*\y) -- (0.9*\y, 2.7*\y)
		(1.0*\y, 3*\y) -- (1.0*\y, 2.7*\y)
		(1.1*\y, 3*\y) -- (1.1*\y, 2.7*\y);
		\draw [very thick, blue,domain=-180:0] 
		plot ({0.7*\y + 0.5*\y*cos(\x)}, {2.7*\y + 0.5*\y*sin(\x)})
		plot ({0.7*\y + 0.1*\y*cos(\x)}, {2.7*\y + 0.1*\y*sin(\x)});
		\draw [thin, blue,domain=-180:0] 
		plot ({0.7*\y + 0.2*\y*cos(\x)}, {2.7*\y + 0.2*\y*sin(\x)})
		plot ({0.7*\y + 0.3*\y*cos(\x)}, {2.7*\y + 0.3*\y*sin(\x)})
		plot ({0.7*\y + 0.4*\y*cos(\x)}, {2.7*\y + 0.4*\y*sin(\x)});
		\draw[very thick, blue] (1.0*\y, 0) -- (1.0*\y, 0.3*\y)
		(1.4*\y, 0) -- (1.4*\y, 0.3*\y)
		(1.6*\y, 0) -- (1.6*\y, 0.3*\y)
		(2.0*\y, 0) -- (2.0*\y, 0.3*\y);
		\draw[thin, blue] (1.1*\y, 0) -- (1.1*\y, 0.3*\y)
		(1.2*\y, 0) -- (1.2*\y, 0.3*\y)
		(1.3*\y, 0) -- (1.3*\y, 0.3*\y)
		(1.7*\y, 0) -- (1.7*\y, 0.3*\y)
		(1.8*\y, 0) -- (1.8*\y, 0.3*\y)
		(1.9*\y, 0) -- (1.9*\y, 0.3*\y);
		\draw [very thick, blue,domain=180:0] 
		plot ({1.5*\y + 0.1*\y*cos(\x)}, {0.3*\y + 0.1*\y*sin(\x)})
		plot ({1.5*\y + 0.5*\y*cos(\x)}, {0.3*\y + 0.5*\y*sin(\x)});
		\draw [thin, blue,domain=180:0] 
		plot ({1.5*\y + 0.2*\y*cos(\x)}, {0.3*\y + 0.2*\y*sin(\x)})
		plot ({1.5*\y + 0.3*\y*cos(\x)}, {0.3*\y + 0.3*\y*sin(\x)})
		plot ({1.5*\y + 0.4*\y*cos(\x)}, {0.3*\y + 0.4*\y*sin(\x)});
		\draw[very thick,blue](0.2*\y, 0) --  (1.6*\y, 3*\y)
		(0.6*\y, 0) --  (2.0*\y, 3*\y);
		\draw[thin,blue] (0.3*\y, 0) --  (1.7*\y, 3*\y)
		(0.4*\y, 0) --  (1.8*\y, 3*\y)
		(0.5*\y, 0) --  (1.9*\y, 3*\y);
		
		\draw[dashed](0, 0) -- (0, 3*\y)
		(3*\y, 0) -- (3*\y, 3*\y);
		
		\draw[blue] (0.2*\y, 0) node[below] {$ p_1 $}
		(1.5*\y, 0) node[below] {$ \cdots $}
		(2.8*\y, 0) node[below] {$ p_n $}
		(0.2*\y, 3*\y) node[above] {$ q_1 $}
		(1.5*\y, 3*\y) node[above] {$ \cdots $}
		(2.8*\y, 3*\y) node[above] {$ q_n $};
		
		\draw[blue] (0.6*\y, 2.4*\y) node[below left] {$\begin{array}{c}a\text{ top}\\\text{rainbows}\end{array}$}
		(1.2*\y, 0.75*\y) node[above right] {$\begin{array}{c}a\text{ bottom}\\\text{rainbows}\end{array}$}
		(0.6*\y, 0.8*\y) node[left] {$\begin{array}{c}b\text{ slash}\\\text{lines}\end{array}$}
		(2.75*\y, 2*\y) node[right] {$\begin{array}{c}c\text{ vertical}\\\text{lines}\end{array}$};
		
		\draw[red, fill=red] (0.5*\y,3*\y) circle(0.05) node[above right] {$q_i$};
		\draw[red, fill=red] (1.8*\y,0*\y) circle(0.05) node[below right] {$p_{i+d}$};
	\end{tikzpicture}
	\caption{The standard $(1,1)$ diagram with $a$ top rainbows, $a$ bottom rainbows, $b$ slash lines and $c$ vertical lines. The points $ q_i$ and $ p_{i+d} $ marked in red are identified. The green arc $t_\alpha$ and the magenta arc $t'_\alpha$ show two choices of an arc connecting the basepoints $z$ and $w$.}
	\label{fig:HNF}
\end{figure}

Let $ (\bbt^2, \alpha, \beta, z, w) $ be a (1,1) diagram for a knot $ K $ in a lens space $L(p,q) \ (0\leq q<p, \gcd (p,q)=1) $. As described by Rasmussen in \cite{Ras05}, after isotopies, we can obtain another Heegaard diagram $ \mch $ whose curves $ \alpha $ and $ \beta $ are in the positions illustrated in Figure \ref{fig:HNF}.
Cutting the torus $ \bbt^2 $ along $ \alpha $, the curve $ \beta $ is decomposed into several arcs. We call them the top and bottom rainbows, the slash and vertical lines. Let $a,b,c$ denote the numbers of top rainbows, slash lines and vertical lines, respectively. Note that the number of top rainbows is always the same as that of bottom ones. 
Let $ n=2a+b+c> 0 $. Label the endpoints of the arcs on the top and bottom boundaries from left to right by $ q_1,\ldots,q_n $ and $ p_1,\ldots,p_n $, respectively. The \emph{twist parameter} $d $ is defined by the identification $ q_i\sim p_{i+d} $, where all indices are taken modulo $n$. 
With the conventions of Figure \ref{fig:HNF}, the diagram $ \mathcal{H} $ is completely determined by these four parameters. We call such a diagram a \emph{standard genus-one Heegaard knot diagram} (or \emph{standard (1,1) diagram} for short), denoted by $ \mfd (a, b, c, d) $, where $ a, b, c \in \bbn $ and $ d \in \{0 ,\cdots, n-1 \}$. 
This parametrization is a variant of Rasmussen’s description in \cite{Ras05}. In the notation of Rasmussen, the diagram $ \mfd(a,b,c,d) $ corresponds to $K(2a+b+c,a,b,d')$, where $d'\equiv-d\pmod{2a+b+c}$ and $0\leq d'<2a+b+c$. 

Let $ V_{\alpha} $ (resp. $ V_{\beta} $) be the solid torus in the Heegaard splitting defined by $ (\bbt^2, \alpha, \beta, z, w) $ in which $ \alpha $ (resp. $ \beta $) bounds a meridian disk. Let $ \tilde{t}_{\alpha} = K \cap V_{\alpha} $, which is a trivial arc in $V_{\alpha}$. Thus there is an arc $ t_{\alpha} $ in $ \bbt^2 $ that cobounds a disk with $ \tilde{t}_{\alpha} $ in $ V_{\alpha} $. Note that the choices of $t_\alpha$ and the cobounding disk are not unique. With all such arcs oriented from $w$ to $z$, their classes in $ H_1(T^2,\{z,w\};\mathbb Z)$ differ by integral multiples of $[\alpha]$. Throughout this paper, we choose the arc $t_\alpha\subset T^2\setminus\alpha$ shown in Figure \ref{fig:HNF}, which is disjoint from the vertical lines.

\begin{prop}\label{prop:b<=c}
	Suppose $\mfd(a,b,c,d)$ is a standard $(1,1)$ diagram specifying a knot $K$. Let $n=2a+b+c$. Then $\mfd(a,c,b,d')$, where $d'\equiv-2a-d\pmod n$, is a standard $(1,1)$ diagram specifying the mirror image $K^*$ of $K$.
	Moreover, when $b=0$, the diagram $\mfd(a,0,c,d'')$ also specifies the mirror image $K^*$, where $d''\equiv-d\pmod n$.
\end{prop}
\begin{proof}
	As shown in Figure \ref{fig:HNF}, the alternative arc $t'_\alpha$ intersects the $c$ vertical lines. Choosing this arc and reflecting the diagram interchanges the roles of the slash and vertical lines. The resulting standard (1,1) diagram represents the mirror image $ K^* $, with $c$ slash lines and $b$ vertical lines. Number the endpoints of the new diagram. Under the above transformation, the relabeling is $ q_i\mapsto q'_{2a+1-i}, \ p_j\mapsto p'_{1-j},$ 
	with all indices taken modulo $n$. Thus, the identification $q_i\sim p_{i+d}$ becomes $ q'_{2a+1-i}\sim p'_{1-i-d} $.
	Consequently,
	$$ 2a+1-i+d'\equiv1-i-d\pmod n, $$
	which gives $ d'\equiv-2a-d\pmod n $.
	
	When $ b = 0 $, we may reflect the diagram without changing the choice of $ t_\alpha $. In this case, both boundary labelings are reversed by $ i\mapsto2a+1-i $, so the identification becomes
	$q'_{2a+1-i}\sim p'_{2a+1-i-d} $.
	Hence $ d''\equiv-d\pmod n $, and $ \mfd (a,0,c,d'')$ is also a standard (1,1) diagram for $ K^*$.
\end{proof}

In this paper, we do not distinguish $K$ from its mirror image $K^*$, since the fundamental groups of their complements are isomorphic. 
Thus, up to mirroring, every (1,1) knot in a lens space admits a standard (1,1) diagram with $b\leq c$. We call a standard (1,1) diagram \emph{normalized} if its parameters satisfy $ b \leq c $.

\begin{mydef}\label{def:formal diagram}
	Given four non-negative integers $a,b,c,d$ with $ n=2a+b+c > 0 $ and $ 0 \leq d < n $, we can formally associate a diagram similar to that in Figure \ref{fig:HNF}.
	After identifying the endpoints, the $a$ top rainbows, $a$ bottom rainbows, $b$ slash lines, and $c$ vertical lines form a disjoint union of simple closed curves, denoted by $\bm{\beta}$. We also denote the horizontal closed curve by $\alpha$. We call this diagram a \emph{formal (1,1) diagram} (or \emph{formal diagram} for short), denoted by $D(a,b,c,d)$.
	We call a formal (1,1) diagram \emph{normalized} if $ b \leq c $.
	A formal (1,1) diagram and its associated quadruple $ (a,b,c,d) $ are called \emph{geometric} if $\bm{\beta}$ is a single closed curve with $ [\alpha]\cdot[\beta]\neq0 $. Such a diagram is a standard (1,1) diagram for a knot in a lens space with $ p>0 $.
\end{mydef}

Note that the argument in the proof of Proposition \ref{prop:b<=c} also applies to formal diagrams. Thus, $D(a,b,c,d)$ is geometric if and only if $D(a,c,b,d')$ is geometric, where $d'\equiv-2a-d\pmod {n} $.

\vspace{1em}

By a (2,1)-presentation, we mean a group presentation of the form $\langle X,Y\,|\,R(X,Y) \rangle $ with two generators $X, Y$ and one relator $ R(X,Y) $. For any word $W$ in the free group $F(X,Y)$, we write $\overline W=W^{-1}$.
The fundamental group of the complement of a (1,1) knot in $L(p,q) \ (0\leq q<p)$ admits a $(2,1)$-presentation read directly from its Heegaard diagram as follows.
Orient $ \alpha $ from left to right as in Figure \ref{fig:HNF} and orient $ \beta $ so that $ [\alpha]\cdot[\beta]>0$. Orient the arc $ t_{\alpha} $ from $ w $ to $ z $ in $ T^2\setminus \alpha $.
Traverse $\beta$ once in its oriented direction and record its intersections with $\alpha$ and $t_\alpha$. At an intersection of $\alpha$ and $\beta$ where the intersection number is positive (resp. negative), write $X$ (resp. $\Xm$); at an intersection of $t_\alpha$ and $\beta$ where the intersection number is positive (resp. negative), write $Y$ (resp. $\Ym$). Let $R(X,Y)$ be the resulting word. Then
\begin{equation}\label{eqn:fund_group_presentation}
	\pi_1(L(p,q) \setminus K) \cong \langle X,Y \,|\, R(X,Y) \rangle.
\end{equation}
This presentation arises from a genus-two Heegaard splitting of the knot exterior. See \cite[Section 2.2]{HWY23} for details.

\begin{example}
	The (right hand) trefoil $ T_{2,3} $ in $S^3$ has a Heegaard diagram as illustrated on the left of Figure \ref{fig:RHT}. The corresponding standard $(1,1)$ diagram $\mfd(1,1,0,0)$ is shown on the right.
	\begin{figure}[htbp]
		\centering
		\begin{minipage}{0.4\linewidth}
			\def \globalscale {6.2}
			\begin{tikzpicture}[y=0.80pt, x=0.80pt, yscale=-\globalscale, xscale=\globalscale, inner sep=0pt, outer sep=0pt]
				\begin{scope}
					\path[draw=black,very thick] (26.4583,36.3802) ellipse (0.4909cm and 0.3547cm);
					
					\path[draw=black,very thick] (20.4504,36.1338) .. controls
					(20.4504,36.1338) and (21.9965,37.7932) .. (23.1051,38.3646) .. controls
					(25.6718,39.6875) and (27.5103,39.6283) .. (29.9141,38.3646) .. controls
					(31.5223,37.5191) and (32.6259,36.0380) .. (32.6259,36.0380);
					
					\path[draw=black,very thick] (21.1667,36.8048) .. controls
					(21.1667,36.8048) and (22.3669,35.6039) .. (23.3787,34.8746) .. controls
					(24.1786,34.2980) and (25.4723,33.9278) .. (26.4583,33.9278) .. controls
					(27.4444,33.9278) and (29.0116,34.4690) .. (29.8115,35.0456) .. controls
					(30.8234,35.7749) and (31.9161,36.8601) .. (31.9161,36.8601);
					
					\path[draw=black,very thick] (26.7343,39.3017) .. controls
					(27.7760,39.3202) and (28.7355,41.9548) .. (28.7540,43.7339) .. controls
					(28.7771,45.9614) and (27.8335,48.8452) .. (26.8759,48.9479);
					
					\path[draw=black,very thick, dashed] (26.7511,39.2850) .. controls (26.2752,39.2974) and
					(24.9695,41.0798) .. (24.8976,43.7716) .. controls (24.8344,46.1358) and
					(25.7247,48.8727) .. (26.7864,48.9479);
					
					\path[fill=black] (26.7,38.5) node{$\alpha$};
					
					\path[draw=green, thick, dashed] (27.2888,42.0978) .. controls (9.7258,37.9379) and
					(10.3381,31.1523) .. (23.3064,30.3461) .. controls (36.2746,29.5399) and
					(46.4467,43.5783) .. (29.6951,45.6714);
					\path[fill=black] (39.2,43) node{$ \tilde{t}_\alpha $};

					\path[draw=red,thick] (37.1224,26.6162) ..
					controls (41.6970,30.5445) and (38.9846,39.0747) .. (31.4732,41.3857) ..
					controls (29.8446,41.8867) and (27.3229,42.1047) .. (27.3229,42.1047);
					
					\path[draw=red,thick, dashed] (36.7916,26.4643) .. controls (36.7916,26.4643) and
					(34.4147,25.2100) .. (32.0606,26.4991) .. controls (30.3807,27.4190) and
					(28.6815,29.7609) .. (27.9787,31.1286) .. controls (27.2760,32.4964) and
					(26.8569,33.7772) .. (26.8569,33.7772);
					
					\path[draw=red,thick] (26.7508,33.8425) ..
					controls (26.2768,33.5415) and (22.5353,32.3683) .. (20.7495,33.2884) ..
					controls (19.2510,34.0605) and (18.3790,35.9822) .. (18.2051,37.6589) ..
					controls (17.9816,39.8124) and (18.6266,42.3919) .. (20.2509,43.8234) ..
					controls (22.6452,45.9336) and (26.7038,46.1450) .. (29.6449,45.6735);
					
					\path[fill=black] (41,36) node{$ t_\beta $};

					\path[draw=blue, very thick] (32.8757,38.8441) ..
					controls (29.6435,40.6467) and (25.9240,40.1546) .. (25.8224,41.7732) ..
					controls (25.7208,43.3919) and (27.0755,43.7998) .. (28.7364,43.8626) ..
					controls (30.3972,43.9254) and (31.4212,44.6690) .. (31.4034,45.9138) ..
					controls (31.3856,47.1586) and (29.5702,47.7222) .. (27.9674,47.7239) ..
					controls (7.9052,47.7447) and (5.2971,25.7744) .. (26.3253,26.5041) ..
					controls (35.9513,26.8381) and (37.8497,36.0702) .. (32.8757,38.8441) --
					cycle;
					\path[fill=black]  (16.5,43)  node{$ \beta $};

					\draw (27.2888,42.0978) circle(0.3);
					\draw[fill=black] (27.2888,43) node{$ w $};
					\draw[fill=black] (29.6951,45.6714) circle(0.3);
					\draw[fill=black] (29.6951,46.5) node{$ z $};
				\end{scope}
			\end{tikzpicture}
		\end{minipage}
		\qquad \qquad \qquad
		\begin{minipage}{0.4\linewidth}
			\begin{tikzpicture}
				\def\y{2}
				\draw[very thick, decoration={markings, mark=at position 1 with {\arrow[scale=1.5]{>}}}, postaction={decorate},name path=alpha] (0,0) -- (2*\y,0);
				\draw[very thick] (0,2*\y) -- (2*\y,2*\y);
				\draw[thick,dashed] (0,0) -- (0,2*\y)
				(2*\y, 0) -- (2*\y,2*\y);
				\draw (1.85*\y, 0.1*\y) node {$ \alpha $};
				
				\draw[thick, green, decoration={markings, mark=at position 0.4 with \arrow{>}}, postaction={decorate}] (1.35*\y,0.3*\y) -- (0.65*\y,1.7*\y);
				\draw (1.35*\y,0.3*\y)circle(0.07) node[below] {$ w $};
				\draw[fill=black] (0.65*\y,1.7*\y) circle(0.07) node[above] {$ z $};
				\draw[green] (\y, 0.8*\y) node[below] {$ t_{\alpha} $};
				
				\draw[very thick,blue, decoration={markings, mark=at position 0.3 with \arrow{>}}, postaction={decorate},name path=beta] (0.3*\y, 0)
				to[start angle=90,next angle=90] (1.7*\y, 2*\y)
				(1.7*\y, 0) -- (1.7*\y, 0.3*\y)
				to[start angle=90,next angle=180] (1.35*\y, 0.65*\y)
				to[next angle=270] (\y, 0.3*\y) -- (\y, 0)
				(\y, 2*\y) -- (\y, 1.7*\y)
				to[start angle=-90,next angle=-180] (0.65*\y, 1.35*\y)
				to[next angle=-270] (0.3*\y, 1.7*\y) -- (0.3*\y, 2*\y);
				\draw[blue] (1.45*\y, 1.25*\y) node {$ \beta $};
				
				\draw[red, fill = red] (0.3*\y, 2*\y) circle(0.07);
				\draw[red, fill = red] (0.3*\y, 0) circle(0.07);
				\draw (0.3*\y, 0) node[below] {$p_1$}
				(1*\y, 0) node[below] {$p_2$}
				(1.7*\y, 0) node[below] {$p_3$}
				(0.3*\y, 2*\y) node[above] {$q_1$}
				(1*\y, 2*\y) node[above] {$q_2$}
				(1.7*\y, 2*\y) node[above] {$q_3$};
			\end{tikzpicture}
		\end{minipage}
		\caption{A Heegaard diagram for the right hand trefoil $ T_{2,3}$.}
		\label{fig:RHT}
	\end{figure}
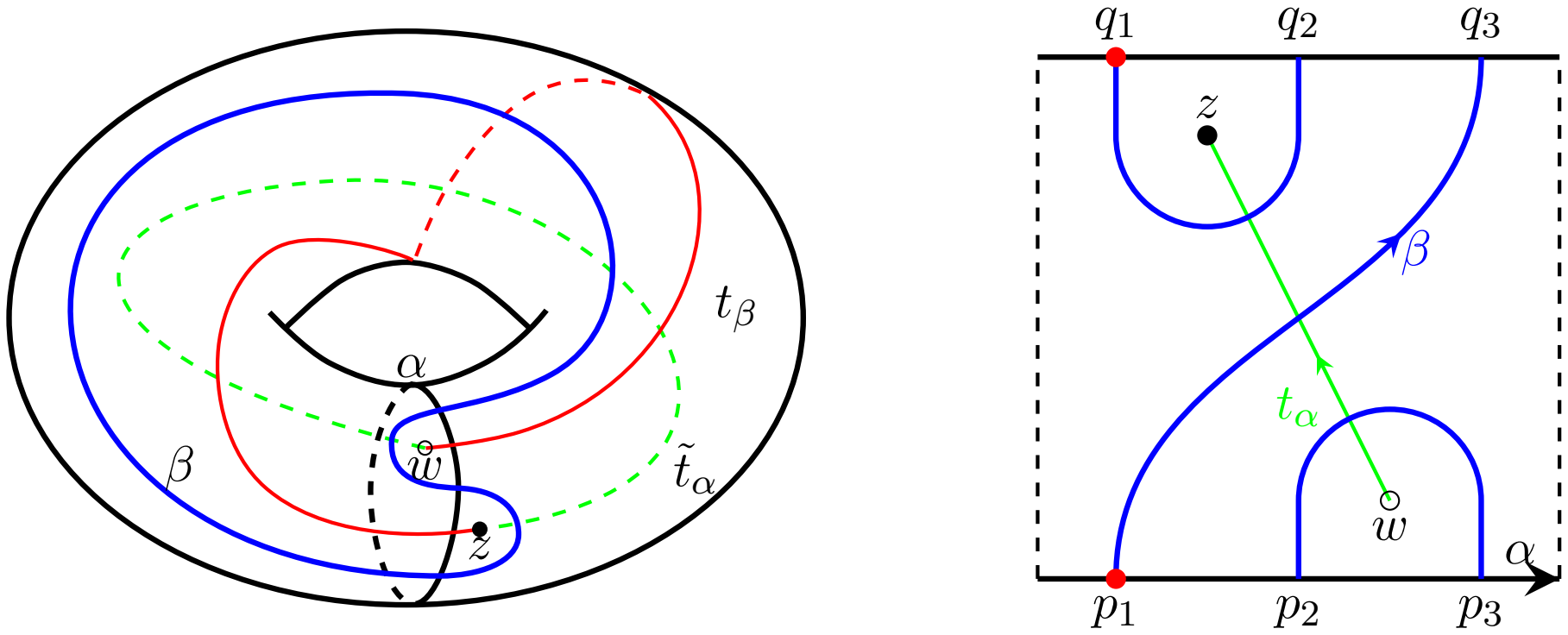
	 The knot $T_{2,3}$ is given by $\tilde{t}_{\alpha} \cup \tilde{t}_{\beta}$, where the arcs $ \tilde{t}_{\alpha} $ and $\tilde{t}_{\beta}$ connect $z$ and $w$ in $V_\alpha$ and $V_\beta$, respectively. The arc $t_\beta\subset T^2\setminus\beta$ is obtained by pushing $\widetilde t_\beta$ onto $T^2$ along a cobounding disk. 
	 For convenience, we represent the torus as a rectangle with opposite sides identified, and push $ \tilde{t}_{\alpha} $ onto $ t_{\alpha} $ along a cobounding disk, as shown on the right of Figure \ref{fig:RHT}. With the orientations chosen as above, traversing $\beta$ from $p_1$ gives a presentation of $\pi_1(S^3\setminus T_{2,3})$:
	\begin{equation}\label{eq:RHT}
		\pi_1(S^3 \setminus T_{2,3}) \cong \langle X,Y \,|\, R(X,Y) = X \Ym X Y \Xm Y \rangle. 
	\end{equation}
	Different choices of $t_\alpha$ may give rise to different standard $(1,1)$ diagrams, such as $\mfd(1,0,1,1)$ and $\mfd(1,0,1,2)$, both of which specify the trefoil knot.
\end{example}

The relator $R(X,Y)$ is regarded as a cyclic word. We write $(W)^\pm\subseteq R(X,Y)$ if either $W$ or its inverse $\overline W$ occurs as a cyclic subword of $R(X,Y)$. 
In particular, for a standard (1,1) diagram, the local words corresponding to individual arcs in a standard (1,1) diagram are
$$ XY\Xm, \quad \Xm YX, \quad  X \Ym X, \quad X^2 $$
and their inverses, corresponding respectively to bottom rainbows, top rainbows, slash lines, and vertical lines.
As a consequence, if $ s=2a+b>0 $, then, up to cyclic permutation, the (2,1)-presentation has the form
$$ \pre{X,Y\,|\,R(X,Y)=X^{\nu_1}Y^{\epsilon_1}X^{\nu_2}Y^{\epsilon_2}\cdots X^{\nu_s}Y^{\epsilon_s}}, $$
where $\nu_i\neq 0$, $\epsilon_{i}\in\{\pm 1\}$ for $1\leq i\leq s$. If $a=b=0$, then $R(X,Y)=X^c$ for some $c$.
Furthermore, $R(X, Y)$ contains no cyclic subword of the form $(XYX)^\pm$, as such a subword would correspond to a ``diagonal'' line.

When writing down the relator from a Heegaard diagram, changing the starting point on $\beta$ yields a cyclic permutation of $R(X,Y)$, while reversing the tracing direction yields its inverse $\overline{R(X,Y)}$.
We declare
$$ \langle X,Y\mid R(X,Y)\rangle \sim \langle X,Y\mid R'(X,Y)\rangle $$
if $R'(X,Y)$ is a cyclic permutation of either $R(X,Y)$ or $\overline{R(X,Y)}$.
Throughout this paper, a presentation $\pi$ means an equivalence class of $(2,1)$-presentations under $\sim$.
With these conventions, let
$${\mff}:\{\text{standard (1,1) diagrams}\}\to \{(2,1)\text{-presentations}\}, $$
which assigns to each diagram the equivalence class of the presentation read from it.
A presentation is called \emph{geometric} if it belongs to $ {\rm Im} \mff $. A geometric presentation is called \emph{normalized} if it is induced by a normalized standard diagram.

\newpage



\section{New parameters for the standard diagrams}\label{sec:newparameters}\hfill

Let $ \mfd (a,b,c,d) $ be a standard (1,1) diagram representing a knot in the lens space $ L(p,q) \ (p>q \geq 0) $. Orient $\alpha$ and $\beta$ so that $ \alpha\cdot\beta=p$, and set $ n=2a+b+c,\ s=2a+b>0 $. 
\subsection{Definitions of the new parameters}\label{subsec:defparameters}\hfill

\begin{figure}[htbp]
	\centering
	\begin{tikzpicture}
		\def\y{2.5}
		
		\draw (1.8*\y,0.3*\y) circle(0.07) node[below] {$ w $};
		\draw[fill=black] (0.6*\y,1.0*\y) circle(0.07) node[above] {$ z $};
		
		\draw[very thick,blue](2.4*\y, 0) --  (2.4*\y, 1.3*\y)
		(2.8*\y, 0) --  (2.8*\y, 1.3*\y);
		\draw[thin,blue](2.5*\y, 0) --  (2.5*\y, 1.3*\y)
		(2.6*\y, 0) --  (2.6*\y, 1.3*\y)
		(2.7*\y, 0) --  (2.7*\y, 1.3*\y);
		
		\draw[very thick, blue]
		(0.2*\y, 1.3*\y) -- (0.2*\y, 1.0*\y)
		(0.5*\y, 1.3*\y) -- (0.5*\y, 1.0*\y)
		(0.7*\y, 1.3*\y) -- (0.7*\y, 1.0*\y)
		(1.0*\y, 1.3*\y) -- (1.0*\y, 1.0*\y);
		\draw[thin, blue] 
		(0.3*\y, 1.3*\y) -- (0.3*\y, 1.0*\y)
		(0.4*\y, 1.3*\y) -- (0.4*\y, 1.0*\y)
		(0.8*\y, 1.3*\y) -- (0.8*\y, 1.0*\y)
		(0.9*\y, 1.3*\y) -- (0.9*\y, 1.0*\y);
		\draw [very thick, blue,domain=-180:0]
		plot ({0.6*\y + 0.4*\y*cos(\x)}, {1.0*\y + 0.4*\y*sin(\x)})
		plot ({0.6*\y + 0.1*\y*cos(\x)}, {1.0*\y + 0.1*\y*sin(\x)});
		\draw [thin, blue,domain=-180:0] 
		plot ({0.6*\y + 0.3*\y*cos(\x)}, {1.0*\y + 0.3*\y*sin(\x)})
		plot ({0.6*\y + 0.2*\y*cos(\x)}, {1.0*\y + 0.2*\y*sin(\x)});
		
		\draw[very thick, blue] 
		(1.4*\y, 0) -- (1.4*\y, 0.3*\y)
		(1.7*\y, 0) -- (1.7*\y, 0.3*\y)
		(1.9*\y, 0) -- (1.9*\y, 0.3*\y)
		(2.2*\y, 0) -- (2.2*\y, 0.3*\y);
		\draw[thin, blue] 
		(1.5*\y, 0) -- (1.5*\y, 0.3*\y)
		(1.6*\y, 0) -- (1.6*\y, 0.3*\y)
		(2.0*\y, 0) -- (2.0*\y, 0.3*\y)
		(2.1*\y, 0) -- (2.1*\y, 0.3*\y);
		\draw [very thick, blue, domain=180:0] 
		plot ({1.8*\y + 0.4*\y*cos(\x)}, {0.3*\y + 0.4*\y*sin(\x)})
		plot ({1.8*\y + 0.1*\y*cos(\x)}, {0.3*\y + 0.1*\y*sin(\x)});
		\draw [thin, blue, domain=180:0] 
		plot ({1.8*\y + 0.3*\y*cos(\x)}, {0.3*\y + 0.3*\y*sin(\x)})
		plot ({1.8*\y + 0.2*\y*cos(\x)}, {0.3*\y + 0.2*\y*sin(\x)});
		
		\draw[very thick,blue]
		(0.2*\y, 0) -- (1.8*\y, 1.3*\y)
		(0.6*\y, 0) -- (2.2*\y, 1.3*\y);
		\draw[thin,blue]
		(0.3*\y, 0) -- (1.9*\y, 1.3*\y)
		(0.4*\y, 0) -- (2.0*\y, 1.3*\y)
		(0.5*\y, 0) -- (2.1*\y, 1.3*\y);
		
		\foreach \x in {-0.6,-0.2,...,1.4} {
			\draw[thin, blue]
			(\x*\y, 1.7*\y) .. controls (\x*\y,2.0*\y) and (\x*\y+0.8*\y,2.7*\y) .. (\x*\y+0.8*\y, 3*\y);
		}
		\draw[very thick, blue]
		(1.0*\y, 1.7*\y) .. controls (1.0*\y,2.0*\y) and (1.8*\y,2.7*\y) .. (1.8*\y, 3*\y);
		\foreach \x in {1.4,1.8,...,3.0} {
			\draw[thin, blue]
			(\x*\y, 1.7*\y) .. controls (\x*\y,2.0*\y) and (\x*\y+0.8*\y,2.7*\y) .. (\x*\y+0.8*\y, 3*\y);
		}
		\draw[draw = none, fill = white]
		(3*\y,1.7*\y) -- (3*\y,3*\y) -- (3.6*\y,3*\y) -- (3.6*\y,1.7*\y)
		(-0.6*\y,1.7*\y) -- (-0.6*\y,3*\y) -- (0*\y,3*\y) -- (0*\y,1.7*\y);
		
		\draw[very thick, red, dashed, ->]
		(0.1*\y,0*\y) -- (0.1*\y,1.3*\y)
		(0.1*\y,1.7*\y) -- (0.1*\y,3.0*\y);
		
		\draw[very thick] (0,1.3*\y) -- (3*\y,1.3*\y)
		(0,0) -- (3*\y,0)
		(0,1.7*\y) -- (3*\y,1.7*\y)
		(0,3*\y) -- (3*\y,3*\y);
		
		\draw[blue] (0.2*\y, 0) node[below] {$ p_1 $}
		(1.5*\y, 0) node[below] {$ \cdots $}
		(2.8*\y, 0) node[below] {$ p_n $};
		
		\draw[blue] (0.2*\y, 1.3*\y) node[above] {$ q_1 $}
		(1.5*\y, 1.3*\y) node[above] {$ \cdots $}
		(2.8*\y, 1.3*\y) node[above] {$ q_n $};
		
		\draw[blue] (0.2*\y, 1.7*\y) node[below] {$ q_1 $}
		(1.5*\y, 1.7*\y) node[below] {$ \cdots $}
		(2.8*\y, 1.7*\y) node[below] {$ q_n $};
		
		\draw[blue] (0.2*\y, 3*\y) node[above] {$ p_1 $}
		(1.5*\y, 3*\y) node[above] {$ \cdots $}
		(2.8*\y, 3*\y) node[above] {$ p_n $};
		
		\draw[red, fill = red] 
		(1.0*\y, 1.7*\y) circle(0.05) node[below] {$q_i$}
		(1.8*\y, 3.0*\y) circle(0.05) node[above] {$p_{i+d}$};
		
		\draw (3.2*\y, 0.65*\y) node[right] {$D_v$};
		\draw (3.2*\y, 2.35*\y) node[right] {$D_t$};
		
		\draw[red]
		(0.1*\y, 0.65*\y) node[left] {$\gamma$}
		(0.1*\y, 2.35*\y) node[left] {$\gamma$};
		
	\end{tikzpicture}
	\caption{Two subdiagrams $D_v$ and $D_t$. The bottom endpoints of $D_v$ are labeled by $p_1$ to $p_n$ from left to right, and are identified with the corresponding top endpoints of $D_t$. Similarly, the top endpoints of $D_v$, labeled by $q_1$ to $q_n$, are identified with the corresponding bottom endpoints of $D_t$. By the definition of $d$, the arc starting at $q_i$ in $D_t$ ends at $p_{i+d}$.}
	\label{fig:D_v and D_t}
\end{figure}
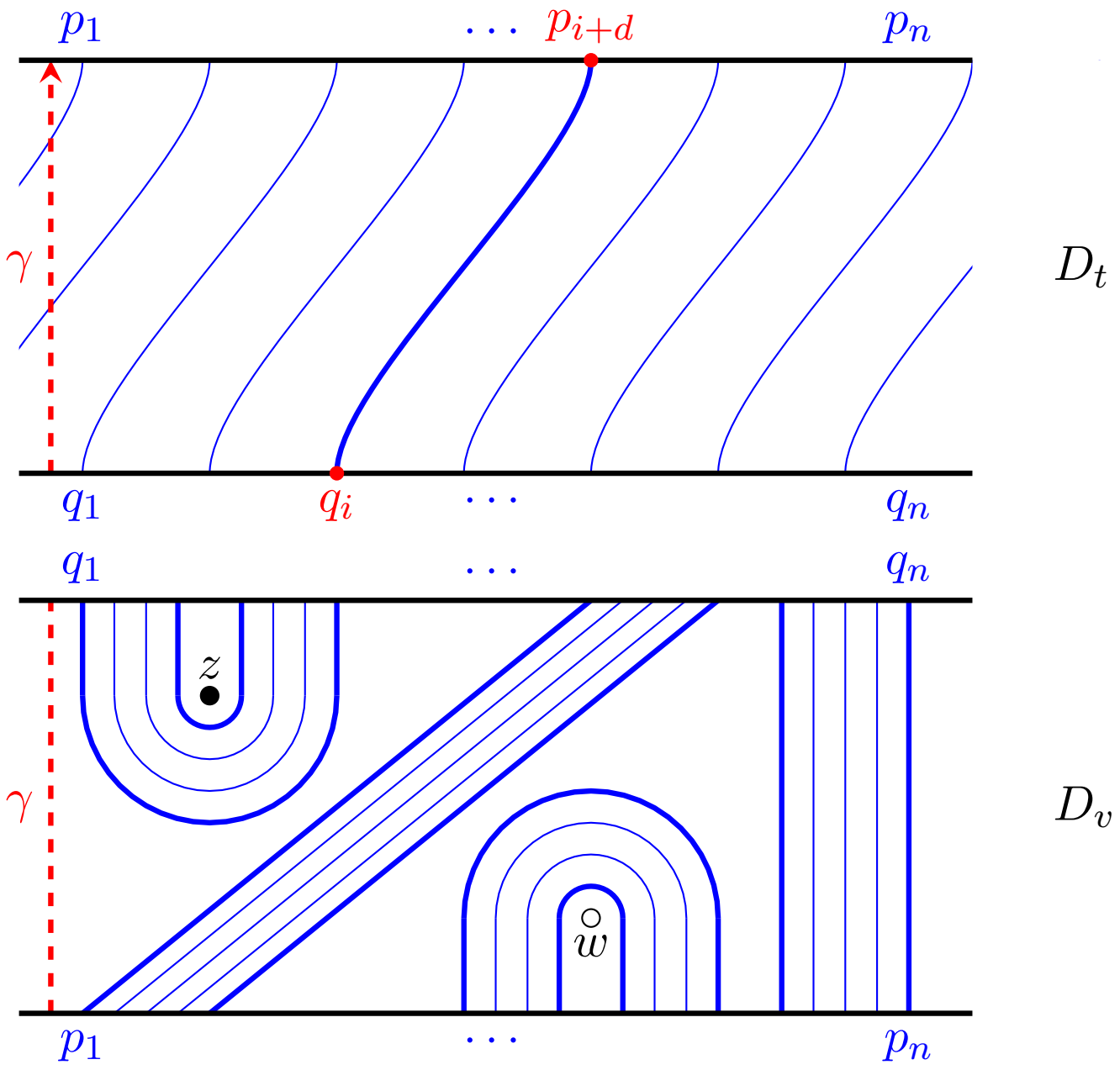

For a standard (1,1) diagram $ \mfd(a,b,c,d) $ as shown in Figure \ref{fig:HNF}, its top line and the bottom line are identified with a twist. Alternatively, we may decompose the diagram into two subdiagrams $D_v$ and $D_t$ as illustrated in Figure \ref{fig:D_v and D_t}.
The endpoints of $D_v$ and $D_t$ are labeled by $p_i$ and $q_i$.
For points on the torus, all subscripts are read modulo $ n$, i.e., $p_{i+kn}=p_i$ and $q_{i+kn}=q_i$
for any $k\in\bbz$. When working in the universal cover, we distinguish the corresponding lifts rather than identifying their integer indices modulo $n$. 
Let 
$$L=\{p_i\,|\,1\leq i\leq n\}, \quad L'=\{q_i\,|\,1\leq i\leq n\};$$
\begin{equation}\label{eq:S}
\quad S=\{p_i\,|\,1\leq i\leq s\}\subseteq L,\quad S'=\{q_i\,|\,1\leq i\leq s\}\subseteq L'.
\end{equation}
There are natural bijections $\psi_c$ and $\psi_d$ derived from the vertical lines in $D_v$ and arcs in $D_t$:
\begin{align*}
	&&&&&&\qquad&\psi_c:&L\setminus S&\to L'\setminus S',&p_i\mapsto& q_i,&&&&&\qquad&\\
	&&&&&&\qquad&\psi_d:&L'&\to L,&q_i\mapsto& p_{i+d}.&&&&&\qquad&
\end{align*}
Let
$$ T=\psi_d\circ\psi_c: L\setminus S\longrightarrow L\setminus\psi_d(S'),
\quad T(p_j)=p_{j+d}, $$
which is a bijection, where subscripts are read modulo $n$.
For each $p_i\in S$, start at $p_i$ and iterate $T^{-1}$ for as long as it is defined. This process terminates, otherwise, finiteness would force a repetition, and injectivity would then imply that the initial point in $S$ coincides with a subsequent point in $L\setminus S$, a contradiction.
Let $h(p_i)-1$ be the number of iterations. The final point lies in $\psi_d(S')$, and we define
$$ \psi_s: S\to S', \quad \psi_s(p_i) = \psi_d^{-1} \circ T^{-(h(p_i)-1)}(p_i).
$$ 
Reversing the construction uniquely recovers the starting point in $S$. Hence $\psi_s $ is injective, and therefore bijective since $|S|=|S'|=s $.


\begin{remark}\label{remark:mirror}
	The definition of $\psi_s $ uses only the arcs in $D_t $ and the vertical lines in $D_v$. 
	In particular, it depends only on $ n,s,d $, and not on the pairing of the remaining endpoints. The same construction applies to the mirror diagram of Figure \ref{fig:HNF} (see Figure \ref{fig:mirrorHNF}), with the corresponding labeling and parameter conventions. We will use this fact in the proof of Corollary \ref{cor:K3 from (n,d,s)}. 
\end{remark}

For each point $p_i\in S $, define
$$ \mathcal{O}_\psi(p_i)=\{T^{-k}(p_i):0\leq k<h(p_i)\}, $$
and call it the \textit{orbit} containing $p_i$. Intersecting orbits have the same endpoint in $S'$, so they coincide by the injectivity of $\psi_s$. In particular,
$$ \mathcal{O}_\psi(p_i)\cap S=\{p_i\},\qquad
\#\mathcal{O}_\psi(p_i)=h(p_i). $$
Any point outside the union of these orbits would lie on a closed component of $ \beta $ consisting entirely of vertical arcs in $D_v$ and arcs in $D_t$. Since $\beta$ is connected and $S\neq\varnothing$, no such component exists. Therefore
\begin{equation}\label{eq:L2orbits}
	L=\bigsqcup_{i=1}^s \mathcal{O}_\psi(p_i).
\end{equation}

\begin{mydef}\label{def:sign}
	Let $ \mfd(a,b,c,d) $ be a standard (1,1) diagram. For each point $p_i \in L$, define the \textit{sign} $\delta(p_i) \in \{\pm 1\} $ to be the local intersection number of $\alpha$ and ${\beta}$ at $ p_i $. For $ p_i\in S $, define the \textit{sign} of its orbit by $ \delta(\mathcal{O}_\psi(p_i)) =\delta(p_i) $.
\end{mydef}

Successive points in an orbit are connected through an arc in $D_t$ and a vertical arc in $D_v$. The local intersection sign with $\alpha$ is preserved along such a path. Hence all points in an orbit have the same sign.

\begin{lemma}\label{lm:delta condition}
	$\displaystyle{\sum_{i=1}^s\#\mathcal{O}_\psi(p_i) = \sum_{i=1}^s h(p_i)=n}, \quad
	\displaystyle{\sum_{i=1}^s h(p_i)\delta(\mathcal{O}_\psi(p_i))=p}$.
\end{lemma}
\begin{proof}
	The first identity follows from the disjoint decomposition \eqref{eq:L2orbits}. Since the sign is constant on each orbit,
	\begin{align*}
		\sum_{i=1}^s h(p_i)\delta(\mathcal{O}_\psi(p_i))
		=&\sum_{i=1}^s\#\mathcal{O}_\psi(p_i)\delta(\mathcal{O}_\psi(p_i))\\
		=&\sum_{i=1}^s\sum_{p_j\in\mathcal{O}_\psi(p_i)}\delta(p_j)
		=\alpha \cdot \beta=p.
	\end{align*}
\end{proof}

\begin{lemma}\label{lm:eta_i are different}
	Let $ \mfd(a,b,c,d) $ be a normalized standard (1,1) diagram with $ \alpha \cdot \beta = 1 $. Then the orbit lengths $ h(p_i), \ 1\leq i\leq s $, are not all equal.
\end{lemma} 
\begin{proof} Suppose $ h(p_i)= h \geq 1 $ for every  $p_i \in S $. By Lemma \ref{lm:delta condition},
	$$ h \sum_{i=1}^s \delta(\mathcal{O}_\psi(p_i))=1. $$
	Hence $ h = 1 $. On the other hand, 
	$$n=\sum_{i=1}^s h(p_i)=s=2a+b.$$
	Thus $c=0$, and the normalization $b\leq c$ also gives $b=0$. All bottom endpoints are therefore paired by rainbows. Since the endpoints of each bottom rainbow have opposite local intersection signs, 
	$ \alpha\cdot\beta = 0 $, contradicting the assumption $\alpha\cdot\beta=1$.
\end{proof}

We next show that the orbit lengths take at most three values. To this end, we examine $\psi_s$ more closely. Write
$$ \psi_s(p_1)=q_{1+K_3},
\quad 0\leq K_3<s. $$
If $K_3>0$, write
$$ \psi_s(p_s)=q_{s-K_1},
\quad {0\leq K_1<s}. $$ 
If $ K_3=0 $, set $ K_1=s$.
Define the following subsets of $S$ and $S'$:
\begin{equation}\label{eq:S and S'}
	\begin{aligned}
		S_1&=\{p_i:1\leq i\leq s-K_3\},
		&
		S_1'&=\{q_i:K_3<i\leq s\},\\
		S_2&=\{p_i:s-K_3<i\leq K_1\},
		&
		S_2'&=\{q_i:s-K_1<i\leq K_3\},\\
		S_3&=\{p_i:K_1<i\leq s\},
		&
		S_3'&=\{q_i:1\leq i\leq s-K_1\}.
	\end{aligned}
\end{equation}
Lemma \ref{lm:K_1+K_3>=s} will show that $ K_1+K_3\geq s$, so that
$$ S=S_1\sqcup S_2\sqcup S_3,
\quad
S'=S_3'\sqcup S_2'\sqcup S_1'. $$
We first determine the restrictions of $ \psi_s$  to $ S_1$ and $S_3$.

\begin{lemma}\label{lm:K1,K3 bunch}
	The map $\psi_s$ restricts to bijections
	$S_1\to S_1', \ p_i\mapsto q_{i+K_3},$
	and $ S_3 \to S_3', \ p_i\mapsto q_{i-K_1}$. 
	Moreover, $h$ is constant on each of $ S_1$ and $S_3$.
\end{lemma}
\begin{proof}
	For every $p_i\in S$ and $1\leq r\leq h(p_i)$, the iterate $T^{-(r-1)}(p_i)$ is defined, and $ \psi_d^{-1} \circ T^{-(r-1)}(p_i) =q_{i-rd} $.
	By the definition of $h(p_i)$, we therefore have
	\begin{equation}\label{eq:firsttoS'}
			q_{i-rd}\notin S', \
			1\leq r<h(p_i),\qquad
			\psi_s(p_i)=q_{i-h(p_i)d}\in S'.
	\end{equation}
	Since $\psi_s(p_1)=q_{1+K_3}$, we obtain
	\begin{equation}\label{eq:first equation for d}
		1+K_3+ h(p_1) d\equiv 1\pmod n,
	\end{equation}
	For $1\leq i\leq s-K_3$, this gives
	$ q_{i-h(p_1) d}=q_{i+K_3}\in S' $.
	Hence $h(p_i)\leq h(p_1)$.
	Suppose that $h(p_i)<h(p_1)$. Take $ q_r \in S'$ such that $  q_r= \psi_s(p_i) = q_{i-h(p_i)d} $, thus, $$ i-h(p_i)d\equiv r\pmod n, \quad 1 \leq r \leq s. $$
	If $r\geq i$, then
	$ 1-h(p_i)d\equiv r-i+1\pmod n $. Note that $ 1\leq r-i+1\leq s $, this contradicts the fact that $ q_{1-h(p_i)d}\notin S' $. Thus $r<i$, and we now obtain
	$$ 1-(h(p_1)-h(p_i))d \equiv1+K_3+i-r\pmod n. $$
	The integer on the right satisfies $ 1\leq1+K_3+i-r\leq K_3+i\leq s $.
	Therefore $ q_{1-(h(p_1)-h(p_i))d}\in S'$,
	contradicting \eqref{eq:firsttoS'} because $ 0<h(p_1)-h(p_i)<h(p_1) $. Consequently,
	$$ h(p_i)=h(p_1),\quad
	\psi_s(p_i)=q_{i+K_3}
	\quad(1\leq i\leq s-K_3). $$
	
	The assertion for $S_3$ follows by the same argument after reversing the index order, using $i\mapsto s+1-i$ modulo $n$. Thus
	$$ h(p_i)=h(p_s),\quad \psi_s(p_i)=q_{i-K_1}
	\quad(K_1<i\leq s). $$
	In particular, if $S_3\neq\varnothing$, then $\psi_s(p_s)=q_{s-K_1}$ gives
	\begin{equation}\label{eq:second equation for d}
		s-K_1+ h(p_s) d\equiv s\pmod n.
	\end{equation}
\end{proof}

\begin{lemma}\label{lm:K_1+K_3>=s}
	$K_1+K_3\geq s$.
\end{lemma}
\begin{proof}
	If $K_3=0$, then $K_1=s$ and the conclusion is immediate. Suppose that $K_3>0$ and $ K_1+K_3<s$. Choose an integer $j$ such that $ K_3<j\leq s-K_1$. By Lemma \ref{lm:K1,K3 bunch},
	$$ \psi_s(p_{j-K_3})=q_j=\psi_s(p_{j+K_1}). $$
	The two preimages are distinct, contradicting the injectivity of $\psi_s$. Therefore $K_1+K_3\geq s$.
\end{proof}

Since $\psi_s$ is a bijection and $\psi_s(S_1)=S_1'$ and $\psi_s(S_3)=S_3'$, we have $\psi_s(S_2)=S_2'$. The following proposition describes $\psi_s$ on all three subsets.

\begin{prop}\label{prop:psi_s structure}
	The map $\psi_s$ is given by $$\psi_s(p_i)=\begin{cases}
		q_{i+K_3},\quad &p_i\in S_1,\\
		q_{i-K_1+K_3},&p_i\in S_2,\\
		q_{i-K_1},&p_i\in S_3;
	\end{cases}$$
	Moreover, $ h$ is constant on each nonempty $S_i, \ i=1,2,3$.
\end{prop}
\begin{proof}
	The assertions for $S_1$ and $S_3$ follow from Lemma \ref{lm:K1,K3 bunch}. 
	The conclusion holds naturally when $ K_1 + K_3 = s $.
	Suppose $ K_1 + K_3 > s $, then $ S_2\neq\varnothing$. Let
	$$ H=\min\{h(p_j):p_j\in S_2\}, $$
	and choose $ p_i\in S_2$ with $h(p_i)=H$. Write $\psi_s(p_i)=q_l$. Then
	$$ s-K_3<i\leq K_1,\qquad s-K_1<l\leq K_3,\qquad i-Hd\equiv l\pmod n. $$
	For every $ p_j\in S_2$, the inequality $ h(p_j)\geq H$ guarantees that $ \psi_d^{-1} \circ T^{-(H-1)}(p_j) =q_{j-Hd} $ is defined. 
	
	Suppose first that $K_3-l<K_1-i$, and set $j=i+K_3-l+1$. Then $s-K_3<i<j\leq K_1$, so $p_j\in S_2$, and
	$$\psi_d^{-1} \circ T^{-(H-1)}(p_j) =q_{j-Hd} = q_{K_3+1}\in S', $$
	since $ j-Hd \equiv i+K_3-l+1 - Hd \equiv K_3+1 \pmod{n} $.
	It follows that
	$\psi_s(p_j)=q_{K_3+1}=\psi_s(p_1)$,
	contradicting injectivity, since $p_j\in S_2$ and $p_1\in S_1$.
	If $K_3-l>K_1-i$, set $j=i+s-K_1-l$. Then $s-K_3<j<i\leq K_1$, so $p_j\in S_2$, and
	$$\psi_d^{-1} \circ T^{-(H-1)}(p_j) =q_{j-Hd} = q_{s-K_1}\in S'. $$
	since $ j-Hd \equiv i+s-K_1-l - Hd \equiv s-K_1 \pmod{n} $. Hence $\psi_s(p_j)=q_{s-K_1}=\psi_s(p_s)$,
	again contradicting injectivity, since $p_s\in S_3$.
	Therefore $K_3-l=K_1-i$, or equivalently $ l-i=K_3-K_1 $.
	
	For every $p_j\in S_2$, the identity $l-i=K_3-K_1$ gives
	$$\psi_d^{-1} \circ T^{-(H-1)}(p_j) = q_{j-Hd} = q_{j-K_1+K_3}\in S_2'. $$
	By the observation above,
	$$ h(p_j)=H,\quad \psi_s(p_j)=q_{j-K_1+K_3} $$
	for every $p_j\in S_2$. In particular, $H=h(p_{s-K_3+1})$.
\end{proof}

On each $S_i$, the map $\psi_s$ is a translation of indices and therefore preserves adjacency. Geometrically, adjacent points in the same $S_i$ follow parallel orbit paths through $D_v$ and $D_t$.

\begin{mydef}\label{def:parameters of diagram}
	Let $ \mfd(a,b,c,d) $ be a standard (1,1) diagram and let $ S= \{p_1,\ldots,p_s\} $ be the subset of intersection points defined in \eqref{eq:S}. There is a partition of $S=S_1\sqcup S_2\sqcup S_3 $ as shown in \eqref{eq:S and S'}.
	We define the \textit{bunch parameters} $ \vec k=(k_1,k_2,k_3)$, the \textit{height parameters} $\vec h=(h_1,h_2,h_3)$, and the \textit{sign parameters} $\vec\delta=(\delta_1,\delta_2,\delta_3)$ as follows.
	For $ i=1,2,3$, set
	$$ k_i=\#S_i,\quad \delta_i=\sum_{p_j\in S_i}\delta(O_\psi(p_j)). $$
	If $ S_i\neq\varnothing$, set $ h_i=h(p_j) $ for any $ p_j\in S_i $; if $ S_2=\varnothing $ and $ S_3\neq\varnothing $, set $ h_2=h_1+h_3$; if $ S_2=S_3=\varnothing $, set $ h_2=h_3=0$. This is well-defined by Proposition \ref{prop:psi_s structure}.
	
	We call $ \mfd (a,b,c,d) $ \emph{isotropic} if $\psi_s(p_1)=q_{1} $ (or equivalently, $\psi_s(p_i)=q_{i}, \ 1 \leq i \leq s $). In this case, $ S_2=S_3 =\varnothing$, and
	$$\vec{k} = (2a+b, 0 ,0),\quad \vec{h} = (h_1, 0, 0), \quad \vec{\delta} = (\delta_1, 0 , 0).$$
\end{mydef}

\begin{remark}\label{rmk:h2=h1+h3}
	For a standard diagram, the parameters $ \vec{k} $ and $ K_1, K_3 $ are equivalent. Indeed,
	$$K_1=\# S_1+\# S_2=k_1+k_2,\quad K_3=\# S_2+\# S_3=k_2+k_3, \quad k_2=K_1+K_3-s.$$
	In particular, $k_2=0$ if and only if $K_1+K_3=s$.
\end{remark}

\begin{figure}[htbp]
	\centering
	\begin{tikzpicture}
		\def\y{2.5}
		
		\draw[draw = none, fill = green!10]
		(0.2*\y,0.6*\y) -- (2.2*\y,2.6*\y) -- (2.6*\y,2.6*\y) -- (0.6*\y,0.6*\y)
		(0.8*\y,0.6*\y) -- (3.6*\y,3.4*\y) -- (4.0*\y,3.4*\y) -- (1.2*\y,0.6*\y)
		(1.4*\y,0.6*\y) -- (2.6*\y,1.8*\y) -- (3.0*\y,1.8*\y) -- (1.8*\y,0.6*\y);
		
		\draw (3.8*\y,2.0*\y) circle(0.07) node[below] {$ w $};
		\draw (2.2*\y,2.8*\y) circle(0.07) node[below] {$ w $};
		\draw (4.2*\y,3.6*\y) circle(0.07) node[below] {$ w $};
		\draw[fill=black] (0.6*\y,0.4*\y) circle(0.07) node[above] {$ z $};
		
		\draw[thick, red, ->]
		(1.2*\y,1.8*\y) -- (\y,1.6*\y) node[above left]{$ \psi_s $} -- (0.8*\y,1.4*\y);
		\draw[very thick, red!60]
		(0.2*\y,0.6*\y) -- (2.2*\y,2.6*\y)
		(0.8*\y,0.6*\y) -- (3.6*\y,3.4*\y)
		(1.8*\y,0.6*\y) -- (3.0*\y,1.8*\y);
		\draw[very thick, blue] 
		(0.6*\y,0.6*\y) -- (2.6*\y,2.6*\y)
		(1.2*\y,0.6*\y) -- (4.0*\y,3.4*\y)
		(1.4*\y,0.6*\y) -- (2.6*\y,1.8*\y);
		\draw[thin, blue, opacity = 0.5]
		(0.3*\y,0.6*\y) -- (1.7*\y,2.0*\y)
		(0.4*\y,0.6*\y) -- (1.8*\y,2.0*\y)
		(0.5*\y,0.6*\y) -- (1.9*\y,2.0*\y)
		(0.9*\y,0.6*\y) -- (1.9*\y,1.6*\y)
		(1.0*\y,0.6*\y) -- (2.0*\y,1.6*\y)
		(1.1*\y,0.6*\y) -- (2.1*\y,1.6*\y)
		(1.5*\y,0.6*\y) -- (2.1*\y,1.2*\y)
		(1.6*\y,0.6*\y) -- (2.2*\y,1.2*\y)
		(1.7*\y,0.6*\y) -- (2.3*\y,1.2*\y)
		(2.1*\y,2.4*\y) -- (2.3*\y,2.6*\y)
		(2.2*\y,2.4*\y) -- (2.4*\y,2.6*\y)
		(2.3*\y,2.4*\y) -- (2.5*\y,2.6*\y)
		(2.3*\y,2.0*\y) -- (3.7*\y,3.4*\y)
		(2.4*\y,2.0*\y) -- (3.8*\y,3.4*\y)
		(2.5*\y,2.0*\y) -- (3.9*\y,3.4*\y)
		(2.5*\y,1.6*\y) -- (2.7*\y,1.8*\y)
		(2.6*\y,1.6*\y) -- (2.8*\y,1.8*\y)
		(2.7*\y,1.6*\y) -- (2.9*\y,1.8*\y);
		
		\draw[very thick, blue]
		(0.2*\y, 0.6*\y) -- (0.2*\y, 0.4*\y)
		(0.5*\y, 0.6*\y) -- (0.5*\y, 0.4*\y)
		(0.7*\y, 0.6*\y) -- (0.7*\y, 0.4*\y)
		(1.0*\y, 0.6*\y) -- (1.0*\y, 0.4*\y);
		\draw[thin, blue] 
		(0.3*\y, 0.6*\y) -- (0.3*\y, 0.4*\y)
		(0.4*\y, 0.6*\y) -- (0.4*\y, 0.4*\y)
		(0.8*\y, 0.6*\y) -- (0.8*\y, 0.4*\y)
		(0.9*\y, 0.6*\y) -- (0.9*\y, 0.4*\y);
		\draw [very thick, blue,domain=-180:0]
		plot ({0.6*\y + 0.4*\y*cos(\x)}, {0.4*\y + 0.4*\y*sin(\x)})
		plot ({0.6*\y + 0.1*\y*cos(\x)}, {0.4*\y + 0.1*\y*sin(\x)});
		\draw [thin, blue,domain=-180:0] 
		plot ({0.6*\y + 0.3*\y*cos(\x)}, {0.4*\y + 0.3*\y*sin(\x)})
		plot ({0.6*\y + 0.2*\y*cos(\x)}, {0.4*\y + 0.2*\y*sin(\x)});
		
		\draw[very thick, blue] 
		(3.4*\y, 1.8*\y) -- (3.4*\y, 2.0*\y)
		(3.7*\y, 1.8*\y) -- (3.7*\y, 2.0*\y)
		(3.9*\y, 1.8*\y) -- (3.9*\y, 2.0*\y)
		(4.2*\y, 1.8*\y) -- (4.2*\y, 2.0*\y)
		(1.8*\y, 2.6*\y) -- (1.8*\y, 2.8*\y)
		(2.1*\y, 2.6*\y) -- (2.1*\y, 2.8*\y)
		(2.3*\y, 2.6*\y) -- (2.3*\y, 2.8*\y)
		(2.6*\y, 2.6*\y) -- (2.6*\y, 2.8*\y)
		(3.8*\y, 3.4*\y) -- (3.8*\y, 3.6*\y)
		(4.1*\y, 3.4*\y) -- (4.1*\y, 3.6*\y)
		(4.3*\y, 3.4*\y) -- (4.3*\y, 3.6*\y)
		(4.6*\y, 3.4*\y) -- (4.6*\y, 3.6*\y);
		\draw[thin, blue] 
		(3.5*\y, 1.8*\y) -- (3.5*\y, 2.0*\y)
		(3.6*\y, 1.8*\y) -- (3.6*\y, 2.0*\y)
		(4.0*\y, 1.8*\y) -- (4.0*\y, 2.0*\y)
		(4.1*\y, 1.8*\y) -- (4.1*\y, 2.0*\y)
		(1.9*\y, 2.6*\y) -- (1.9*\y, 2.8*\y)
		(2.0*\y, 2.6*\y) -- (2.0*\y, 2.8*\y)
		(2.4*\y, 2.6*\y) -- (2.4*\y, 2.8*\y)
		(2.5*\y, 2.6*\y) -- (2.5*\y, 2.8*\y)
		(3.9*\y, 3.4*\y) -- (3.9*\y, 3.6*\y)
		(4.0*\y, 3.4*\y) -- (4.0*\y, 3.6*\y)
		(4.4*\y, 3.4*\y) -- (4.4*\y, 3.6*\y)
		(4.5*\y, 3.4*\y) -- (4.5*\y, 3.6*\y);
		\draw [very thick, blue, domain=180:0] 
		plot ({3.8*\y + 0.4*\y*cos(\x)}, {2.0*\y + 0.4*\y*sin(\x)})
		plot ({3.8*\y + 0.1*\y*cos(\x)}, {2.0*\y + 0.1*\y*sin(\x)})
		plot ({2.2*\y + 0.4*\y*cos(\x)}, {2.8*\y + 0.4*\y*sin(\x)})
		plot ({2.2*\y + 0.1*\y*cos(\x)}, {2.8*\y + 0.1*\y*sin(\x)})
		plot ({4.2*\y + 0.4*\y*cos(\x)}, {3.6*\y + 0.4*\y*sin(\x)})
		plot ({4.2*\y + 0.1*\y*cos(\x)}, {3.6*\y + 0.1*\y*sin(\x)});
		\draw [thin, blue, domain=180:0] 
		plot ({3.8*\y + 0.3*\y*cos(\x)}, {2.0*\y + 0.3*\y*sin(\x)})
		plot ({3.8*\y + 0.2*\y*cos(\x)}, {2.0*\y + 0.2*\y*sin(\x)})
		plot ({2.2*\y + 0.3*\y*cos(\x)}, {2.8*\y + 0.3*\y*sin(\x)})
		plot ({2.2*\y + 0.2*\y*cos(\x)}, {2.8*\y + 0.2*\y*sin(\x)})
		plot ({4.2*\y + 0.3*\y*cos(\x)}, {3.6*\y + 0.3*\y*sin(\x)})
		plot ({4.2*\y + 0.2*\y*cos(\x)}, {3.6*\y + 0.2*\y*sin(\x)});
		
		\draw[very thick,blue]
		(1.4*\y, 0) -- (1.8*\y, 0.6*\y)
		(1.0*\y, 0) -- (1.4*\y, 0.6*\y)
		(2.6*\y, 1.8*\y) -- (2.8*\y, 2.1*\y)
		(3.0*\y, 1.8*\y) -- (3.2*\y, 2.1*\y)
		(1.0*\y, 2.6*\y) -- (1.4*\y, 3.2*\y)
		(1.4*\y, 2.6*\y) -- (1.8*\y, 3.2*\y)
		(3.0*\y, 3.4*\y) -- (3.4*\y, 4.0*\y)
		(3.4*\y, 3.4*\y) -- (3.8*\y, 4.0*\y);
		\draw[thin,blue]
		(1.1*\y, 0) -- (1.5*\y, 0.6*\y)
		(1.2*\y, 0) -- (1.6*\y, 0.6*\y)
		(1.3*\y, 0) -- (1.7*\y, 0.6*\y)
		(2.7*\y, 1.8*\y) -- (2.9*\y, 2.1*\y)
		(2.8*\y, 1.8*\y) -- (3.0*\y, 2.1*\y)
		(2.9*\y, 1.8*\y) -- (3.1*\y, 2.1*\y)
		(1.1*\y, 2.6*\y) -- (1.5*\y, 3.2*\y)
		(1.2*\y, 2.6*\y) -- (1.6*\y, 3.2*\y)
		(1.3*\y, 2.6*\y) -- (1.7*\y, 3.2*\y)
		(3.1*\y, 3.4*\y) -- (3.5*\y, 4.0*\y)
		(3.2*\y, 3.4*\y) -- (3.6*\y, 4.0*\y)
		(3.3*\y, 3.4*\y) -- (3.7*\y, 4.0*\y);
		
		
		\draw[very thick] (0,0.6*\y) -- (2.0*\y,0.6*\y)
		(0.0*\y, 1.0*\y) -- (4.8*\y, 1.0*\y)
		(2.5*\y, 1.8*\y) -- (4.3*\y, 1.8*\y)
		(0.0*\y, 2.6*\y) -- (2.7*\y, 2.6*\y)
		(2.8*\y, 3.4*\y) -- (4.8*\y, 3.4*\y);
		
		\draw[dashed, red] (0.2*\y,0.6*\y) -- (0.2*\y,1.2*\y);
		\draw[dashed, red] (0.6*\y,1.2*\y) -- (0.6*\y,1.0*\y);
		\draw[dashed, red, <->] (0.25*\y,1.1*\y) -- (0.55*\y,1.1*\y);
		\draw[red] (0.4*\y, 1.1*\y) node[above] {$d$};
		\draw[draw = none, fill = white, opacity = 0.9]
		(0.6*\y,0.65*\y) rectangle (1.0*\y,0.78*\y)
		(1.7*\y,0.65*\y) rectangle (1.9*\y,0.78*\y)
		(2.0*\y,2.55*\y) rectangle (2.4*\y,2.42*\y)
		(3.4*\y,3.35*\y) rectangle (3.8*\y,3.22*\y)
		(2.9*\y,1.75*\y) rectangle (3.1*\y,1.62*\y);
		\draw[fill = red, red]
		(0.2*\y,0.6*\y) circle(0.05) node[above left] {$q_1$}
		(0.8*\y,0.6*\y) circle(0.05) node[above] {$q_{k_3+1}$}
		(1.8*\y,0.6*\y) circle(0.05) node[above] {$q_s$}
		(0.6*\y,1.0*\y) circle(0.05) 
		(2.2*\y,2.6*\y) circle(0.05) node[below] {$p_{K_1+1}$}
		(3.6*\y,3.4*\y) circle(0.05) node[below] {$p_{k_1+1}$}
		(3.0*\y,1.8*\y) circle(0.05) node[below] {$p_{k_1}$};
		
		\draw[dashed, <->] (0.1*\y,1.1*\y) -- (0.1*\y,2.5*\y);
		\draw[dashed, <->] (3.8*\y,1.1*\y) -- (3.8*\y,1.7*\y);
		\draw[dashed, <->] (4.6*\y,1.1*\y) -- (4.6*\y,3.3*\y);
		\draw
		(0.1*\y,1.8*\y) node[left] {$h_3$}
		(3.8*\y,1.4*\y) node[right] {$h_1$}
		(4.6*\y,2.2*\y) node[right] {$h_2$}
		(2.4*\y,1.4*\y) node {$S_1$}
		(2.2*\y,1.8*\y) node {$S_2$}
		(2.0*\y,2.2*\y) node {$S_3$};
		
	\end{tikzpicture}
	\caption{Orbit paths in the universal cover $ \bbr^2 $, illustrating the bunch and height parameters.}
\label{fig:parameters of diagram D}
\end{figure}
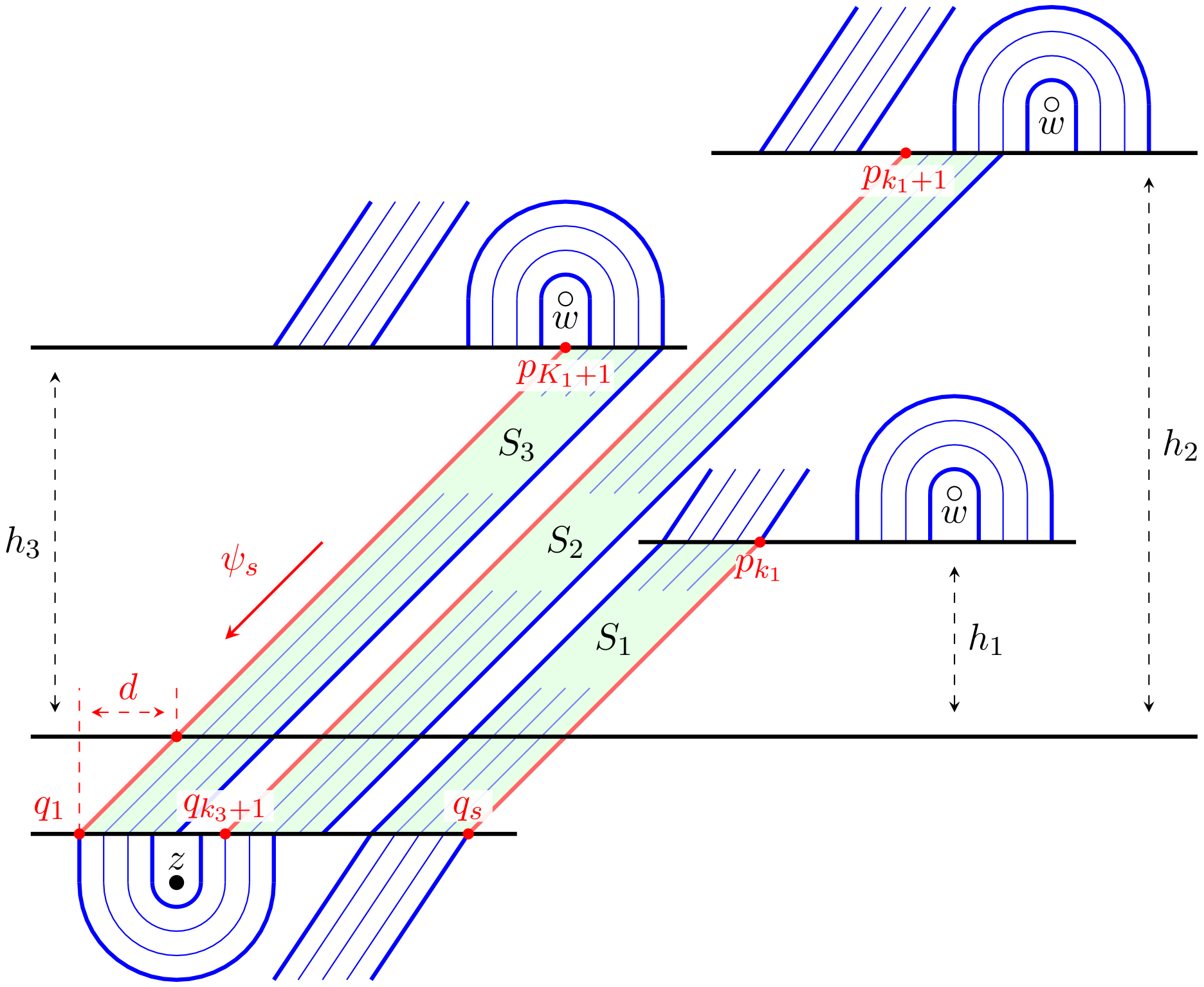

Figure \ref{fig:parameters of diagram D} illustrates the orbit paths in the universal cover $ \bbr^2 $, together with the bunch parameters $\vec k$ and the height parameters $\vec h$.

Let $ \mfd (a,b,c,d) $ be a standard $ (1,1) $ diagram representing a knot in $ L(p,q) $, where $ p>q\geq0$. Consider the curve shown in Figure \ref{fig:D_v and D_t}, oriented so that $\alpha\cdot\gamma=1 $. Then $ [\alpha]$ and $[\gamma] $ form a basis of $ H_1 ({T}^2, \bbz) $, and
\begin{equation}\label{eq:tau}
	[\beta] =(\beta\cdot\gamma)[\alpha]+(\alpha\cdot\beta)[\gamma]= \tau [\alpha] + p [\gamma] \in H_1 ({T}^2, \bbz)
\end{equation}
for some integer $ \tau $. With our convention for $ L(p,q) $, we have $q\equiv \tau\pmod{p}$. All intersections of $\beta$ with $\gamma$ occur in subdiagram $D_t$. Since $0\leq d<n$, precisely the arcs joining $q_i$ to $p_{i+d}$ with $n-d+1\leq i\leq n$ cross $\gamma$. With the orientation induced by $\beta$, each such arc contributes $\delta(p_{i+d})$ to the intersection number. Hence
$$\tau= \beta \cdot \gamma =\sum_{i=n-d+1}^n \delta(p_{i+d}) =\sum_{i=1}^d\delta(p_i).$$

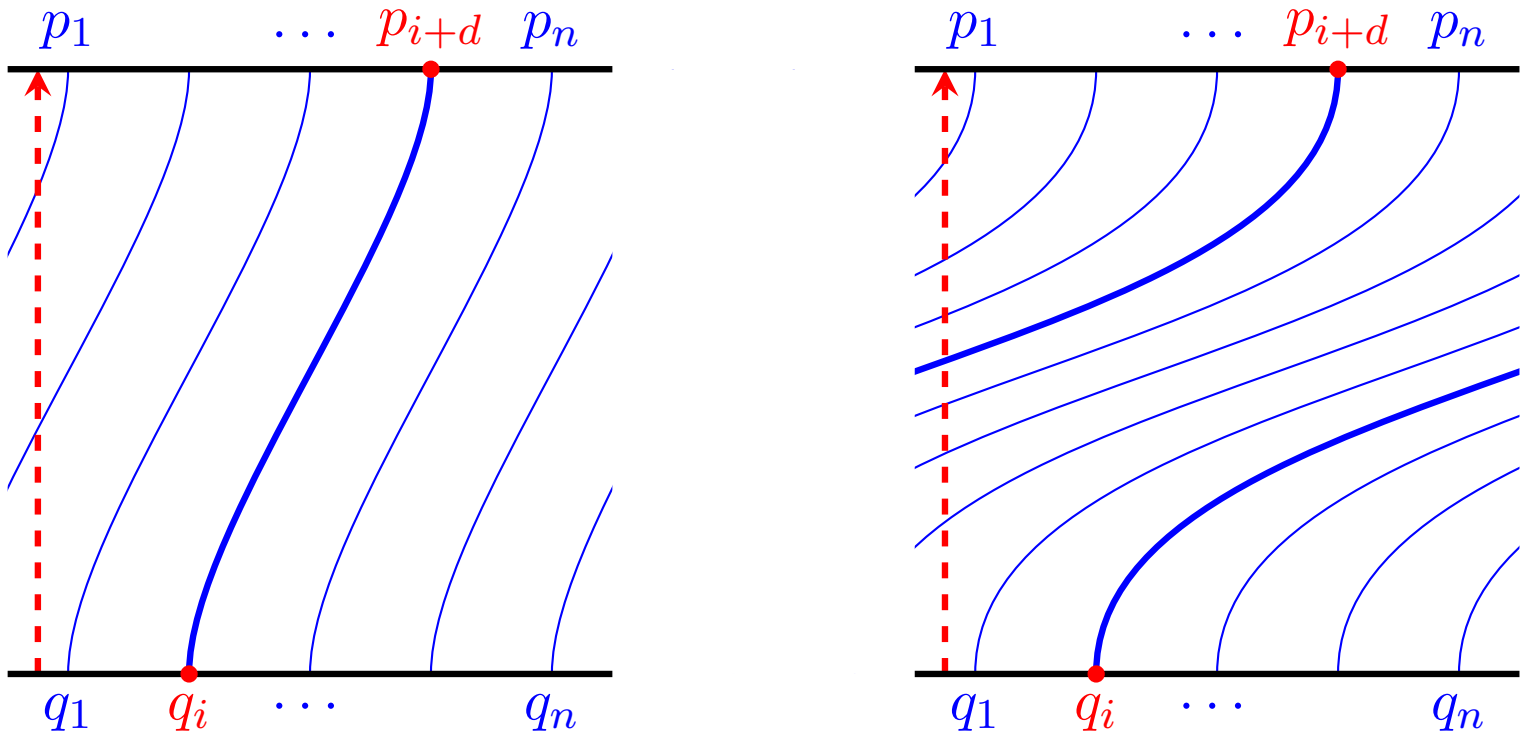
\begin{figure}[htbp]
	\centering
	\begin{tikzpicture}
		\def\y{2}
		\foreach \x in {0.4,0.8,1.2,2.0,2.4,2.8,3.2,4.0,4.4,4.8} {
			\draw[thin, blue]
			(\x*\y, 0*\y) .. controls (\x*\y,1.0*\y) and (\x*\y+2.8*\y,1.0*\y) .. (\x*\y+2.8*\y, 2.0*\y);
		}
		\draw[very thick, blue]
		(3.6*\y, 0*\y) .. controls (3.6*\y,1.0*\y) and (6.4*\y,1.0*\y) .. (6.4*\y, 2.0*\y);
		\draw[very thick, blue]
		(1.6*\y, 0*\y) .. controls (1.6*\y,1.0*\y) and (4.4*\y,1.0*\y) .. (4.4*\y, 2.0*\y);
		\draw[draw = none, fill = white]
		(0.2*\y,0*\y) -- (0.2*\y,2*\y) -- (3.0*\y,2*\y) -- (3.0*\y,0*\y)
		(5.0*\y,0*\y) -- (5.0*\y,2*\y) -- (7.8*\y,2*\y) -- (7.8*\y,0*\y);
		
		\foreach \x in {-0.6,-0.2,0.2} {
			\draw[thin, blue]
			(\x*\y, 0*\y) .. controls (\x*\y,0.5*\y) and (\x*\y+0.8*\y,1.5*\y) .. (\x*\y+0.8*\y, 2.0*\y);
		}
		\draw[very thick, blue]
		(0.6*\y, 0*\y) .. controls (0.6*\y,0.5*\y) and (1.4*\y,1.5*\y) .. (1.4*\y, 2.0*\y);
		\foreach \x in {1.0,1.4,1.8} {
			\draw[thin, blue]
			(\x*\y, 0*\y) .. controls (\x*\y,0.5*\y) and (\x*\y+0.8*\y,1.5*\y) .. (\x*\y+0.8*\y, 2.0*\y);
		}
		\draw[draw = none, fill = white]
		(2*\y,0*\y) -- (2*\y,2*\y) -- (2.8*\y,2*\y) -- (2.8*\y,0*\y)
		(-0.8*\y,0*\y) -- (-0.8*\y,2*\y) -- (0*\y,2*\y) -- (0*\y,0*\y);
		
		\draw[very thick, red, dashed, ->] (0.1*\y,0.0*\y) -- (0.1*\y,2.0*\y);
		\draw[very thick, red, dashed, ->] (3.1*\y,0.0*\y) -- (3.1*\y,2.0*\y);
		
		\draw[very thick]
		(0,0*\y) -- (2*\y,0*\y)
		(0,2*\y) -- (2*\y,2*\y)
		(3*\y,0*\y) -- (5*\y,0*\y)
		(3*\y,2*\y) -- (5*\y,2*\y);
		
		\draw[blue] (0.2*\y, 0.0*\y) node[below] {$ q_1 $}
		(1.0*\y, 0.0*\y) node[below] {$ \cdots $}
		(1.8*\y, 0.0*\y) node[below] {$ q_n $};
		
		\draw[blue] (0.2*\y, 2.0*\y) node[above] {$ p_1 $}
		(1.0*\y, 2.0*\y) node[above] {$ \cdots $}
		(1.8*\y, 2.0*\y) node[above] {$ p_n $};
		
		\draw[red, fill = red] 
		(0.6*\y, 0.0*\y) circle(0.05) node[below] {$q_i$}
		(1.4*\y, 2.0*\y) circle(0.05) node[above] {$p_{i+d}$};
		
		\draw[blue] (3.2*\y, 0.0*\y) node[below] {$ q_1 $}
		(4.0*\y, 0.0*\y) node[below] {$ \cdots $}
		(4.8*\y, 0.0*\y) node[below] {$ q_n $};
		
		\draw[blue] (3.2*\y, 2.0*\y) node[above] {$ p_1 $}
		(4.0*\y, 2.0*\y) node[above] {$ \cdots $}
		(4.8*\y, 2.0*\y) node[above] {$ p_n $};
		
		\draw[red, fill = red] 
		(3.6*\y, 0.0*\y) circle(0.05) node[below] {$q_i$}
		(4.4*\y, 2.0*\y) circle(0.05) node[above] {$p_{i+d}$};
		
	\end{tikzpicture}
	\caption{A full twist in $ D_t $, increasing the integer twist from $d$ to $d+n $.}
	\label{fig:universal twist D_t}
\end{figure}

The endpoint pairing in $D_t$ depends on $d$ only modulo $n$. Keeping $\alpha$ and $\gamma$ fixed, apply $m\in\bbz$ full twists in the direction shown in Figure \ref{fig:universal twist D_t} to $\beta$, and denote the resulting curve by $\beta_m$.
In the universal cover, the connecting arcs now run from $q_i$ to $p_{i+d+mn}$, so the endpoint pairing modulo $n$ is unchanged.
A single twist in the indicated direction adds one intersection with $\gamma$ to each connecting arc. The total signed contribution is $\sum_{i=1}^{n}\delta(p_i)=p$. Thus the corresponding integer twist and intersection number are
$$ d_m=d+mn,\quad \tau_m=\beta_m\cdot\gamma=\tau+mp. $$


\begin{mydef}\label{def:dj}
	Let $ \mfd(a,b,c,d) $ be a standard (1,1) diagram. Let
	$$ \tau=\sum_{i=1}^d\delta(p_i), \qquad \tilde{d} = \tau (2a+b+c) -pd. $$
	We call $ \tau $ and $ \tilde{d} $ the \emph{period parameter} and the \textit{universal twist parameter} of $ \mfd(a,b,c,d) $ respectively.
\end{mydef}


 
\subsection{Relations among the parameters}\label{subsec:relation of parameters}\hfill

We now establish relations among the parameters introduced above.

\begin{lemma}\label{lemma:khdelta}
	The parameters $\vec{k}$, $\vec{h}$ and $\vec{\delta}$ of a standard (1,1) diagram $ \mfd(a,b,c,d) $ satisfy 
\begin{enumerate}\label{lm:n=k*h}
	\item $\vec{k}\cdot\vec{h}= n=2a+b+c$.
	\item $\vec{\delta}\cdot\vec{h}= p $.
	\item If $ K_1,K_3>0 $, then $h_2=h_1+h_3$.
\end{enumerate}
\end{lemma}
\begin{proof}
	The first two equations follow from Lemma \ref{lm:delta condition}.
	For the third, if $k_2=0$, then $h_2=h_1+h_3$ by definition. Assume that $k_2>0$ in the following proof.
	
	Consider the left-most point $p_{k_1+1}$ in $S_2$ and the right-most point $ p_s $ in $ S_3$. Note that $q_{k_3+1}=\psi_s(p_{k_1+1})$, $q_{k_3}=\psi_s(p_s)$ and $ h_2 = h(p_{k_1+1}), \ h_3 = h(p_s) $, we have
	\begin{equation}\label{eq:h_2}
		k_3+1+h_2 d\equiv k_1+1\pmod n, \qquad k_3+h_3d \equiv s \pmod{n}.
	\end{equation}
	If $ h_2 < h_3 $, the first congruence gives $ p_{k_3+h_2d}=p_{k_1}\in S $, contradicting $ p_{k_3+rd}\notin S$ for $1\le r<h_3$. If $h_2=h_3$, the two congruences imply $k_1\equiv s\pmod n$, which is impossible since $0<k_1<s\le n$. Thus $h_2>h_3$. A similar argument gives $h_2 > h_1$.
	
	Set $t=h_2-h_3$. The two congruences give $p_{s+td}=p_{k_1}\in S$. Since $\psi_s(p_{k_1})=q_s$ and $h(p_{k_1})=h_1$, we have $p_{s+rd}\notin S$ for $1\le r<h_1$, and then, the equality $p_{s+td}=p_{k_1}\in S$ implies $t\ge h_1$. Therefore $h_2\ge h_1+h_3$.
	On the other hand, the fact that $ \psi_s (p_{k_1}) = q_s $ gives
	$$ s + h_1d \equiv k_1 \pmod{n}. $$
	Together with the second congruence in \eqref{eq:h_2}, we have $$p_{k_3+1+(h_1+h_3)d}=p_{k_1+1}\in S. $$
	It implies that $h_2\le h_1+h_3$, and hence $h_2=h_1+h_3$.
\end{proof}

\begin{cor}\label{cor:h1=h3=1,h2=2}
	If $ K_1,K_3>0 $ and $h_1=h_3$, then $h_1=h_3=1$ and $h_2=2$.
\end{cor}
\begin{proof}
	By Equation \eqref{eq:first equation for d} and \eqref{eq:second equation for d}, the equality $ h_1=h_3 $ implies
	$$ K_1\equiv h_3d=h_1d\equiv-K_3\pmod n. $$
	Since $ 0<K_1+K_3<2n $, we obtain $ K_1+K_3=n $. Lemma \ref{lemma:khdelta} now gives
	$$ n =k_1h_1+k_2(h_1+h_3)+k_3h_3 = h_1(K_1+K_3)=h_1n. $$
	Thus $ h_1=h_3=1 $, and $ h_2=2 $.
\end{proof}

\begin{cor}\label{lemma:isotropic}
	Suppose $ \mfd (a,b,c,d) $ is a normalized standard diagram, then $ \mfd $ is isotropic if and only if $\#\mathcal{O}_\psi(p_i)$ takes the same value for all $ 1 \leq i \leq s$, i.e., $h$ is constant on $S$.
\end{cor}
\begin{proof}
	For the isotropic diagram, $\psi_s(p_i)=q_{i}, \ 1 \leq i \leq s $. By Proposition \ref{prop:psi_s structure}, $\#\mathcal{O}_\psi(p_i) = \#\mathcal{O}_\psi(p_1)$ for all $ 1 \leq i \leq s$.
	
	Conversely, suppose that $h(p_i)=h_0$ for every $p_i\in S$. If $ \mfd $ is not isotropic, then $ h_1=h_3=h_0$, and Corollary \ref{cor:h1=h3=1,h2=2} gives $ h_0=1$. By Lemma \ref{lemma:khdelta},
	$$ n=\sum_{p_i\in S}h(p_i)=s, $$
	so $c=0$. Since the diagram is normalized, $ b\le c $, so $b=0$. The endpoints of each bottom rainbow have opposite intersection signs, and hence
	$$ \alpha\cdot\beta=\sum_{i=1}^{n}\delta(p_i)=0, $$
	contrary to $ p>0$. Thus $ \mfd (a,b,c,d) $ is isotropic.
\end{proof}

The identities in Lemma \ref{lemma:khdelta} motivate the following reduced parameters.

\begin{notation}\label{note:reduced parameters}
	Let $ \mfd(a,b,c,d) $ be a standard (1,1) diagram.
	Define the \textit{reduced height parameters} $ \vec{H} $, the \textit{reduced bunch parameters} $ \vec{K} $ and the \textit{reduced sign parameters} $ \vec{\Delta} $ of $ \mfd(a,b,c,d) $ by
	$$\vec{H}=(h_1,h_3), \quad \vec{K}=(K_1,K_3) = (k_1+k_2, k_2+k_3), \quad \vec{\Delta}=(\Delta_1,\Delta_3) = (\delta_1+\delta_2, \delta_2+\delta_3).$$
\end{notation}



The following proposition relates these parameters to the universal twist parameter.

\begin{prop}\label{prop:d,dj from k h delta}
	The universal twist parameter $ \tilde{d}$ satisfies
	$$\tilde{d}=\mtrx{v}{\Delta_1&\Delta_3\\K_1&K_3}.$$
	In particular, $ pd \equiv \tau n - \tilde{d}\equiv \mtrx{v}{K_1&K_3\\\Delta_1&\Delta_3}\pmod{n} $.
\end{prop}
\begin{proof}
	Suppose $K_1,K_3>0$. Recall the Equations \eqref{eq:first equation for d} and \eqref{eq:second equation for d} in Lemma \ref{lm:K1,K3 bunch}, which are
	$$	\begin{cases}
			K_3+h_1d\equiv 0&\pmod n,\\
			-K_1+h_3d\equiv 0&\pmod n.
		\end{cases} $$
	Thus there are integers $l_1, l_2, l_3$ such that 
	\begin{equation}\label{eq:equations for dj}
	\begin{cases}
	h_1d=l_1n-K_3,\\
	h_2d=l_2n-K_3+K_1,\\
	h_3d=l_3n+K_1.
	\end{cases}
	\end{equation}
	Here $l_2=l_1+l_3$, and the second equation comes from adding the first and the third ones.
	
	For $p_j\in S_i$, orient the path defining $\psi_s(p_j)$ from $\psi_s(p_j)$ to $p_j$. Equation \eqref{eq:equations for dj} shows that this path crosses $l_i$ boundaries between successive horizontal periods. Each such crossing corresponds to an intersection with $\gamma$. With the orientation inherited from $\beta$, the contribution of this path to $\beta\cdot\gamma$ is therefore $\delta(p_j)l_i$.
	Summing over all $p_j\in S$ gives
	\begin{equation}\label{eq:equations for tau}
		\tau =\sum_{i=1}^{3}\sum_{p_j\in S_i}\delta(p_j)l_i =\delta_1l_1+\delta_2l_2+\delta_3l_3 =\Delta_1l_1+\Delta_3l_3.
	\end{equation}
	Consequently,
	\begin{align*}
		pd=&(\Delta_1h_1+\Delta_3h_3)d=\Delta_1(l_1n-K_3)+\Delta_3(l_3n+K_1)\\
		=&(\Delta_1l_1+\Delta_3l_3)n+K_1\Delta_3-K_3\Delta_1=\tau n+\mtrx{v}{K_1&K_3\\\Delta_1&\Delta_3}.
	\end{align*}
	Thus
	$$\tilde{d}=\tau n-p d =\mtrx{v}{\Delta_1&\Delta_3\\K_1&K_3}. $$

	If $K_3=0$, then $K_1=s$ and $h_3=\Delta_3=0$. Similarly, let $l_1,l_2,l_3$ satisfy
	$$h_1d=l_1n,\qquad l_2=l_1,\qquad l_3 = 0. $$
	The same crossing argument gives $\tau=\Delta_1l_1$, while $p=\Delta_1h_1$. Hence
	$$\tilde{d}=\tau n-pd =l_1 \Delta_1 n - \Delta_1 h_1 d=0, $$
	which agrees with the stated determinant formula.
	
\end{proof}

Proposition \ref{prop:d,dj from k h delta} determines $pd$ modulo $n$. We now introduce length parameters to recover $d$ itself. The integers $ l_1, l_2, l_3 $ in Equation \eqref{eq:equations for dj} are helpful. 

\begin{mydef}\label{def:l parameter}
	Let $ \mfd(a,b,c,d) $ be a standard (1,1) diagram, with $ \vec{h} $ and $ \vec{K} $ as defined above. 
	Let
	$$l_1=\dfrac{h_1d+K_3}{n},\qquad 
	l_3=\begin{cases}0,& \text{ if } K_3=0,\\\dfrac{h_3d-K_1}{n},& \text{ if } K_1,K_3>0,\end{cases}\qquad 
	l_2=l_1+l_3.$$
	We call $\vec{l}=(l_1,l_2,l_3) \in \bbz^3 $ the \emph{length parameters} and $\vec{L}=(l_1,l_3) \in \bbz^2 $ the \emph{reduced length parameters} of the diagram $ \mfd(a,b,c,d) $.
\end{mydef}

If $K_3=0$, then $l_3=h_3=0$ and $l_1=h_1d/n$. Since $0\le d<n$, we have $0\le l_1<h_1 $.
If $K_3>0$, then $0<K_1,K_3<n$. The definitions give $0<l_1<h_1+1$ and $-1<l_3<h_3$. Since $l_1$ and $l_3$ are integers, it follows that
$$0<l_1\le h_1,\qquad 0\le l_3<h_3.$$


\begin{cor}\label{cor:l}
	The parameters $\vec{l} $, $\vec{k}$, $\vec{h}$ and $\vec{\delta}$ as well as their reduced versions satisfy the following identities:
	\begin{enumerate}
		\item $\vec{l}\cdot\vec{\delta}=\vec{L}\cdot\vec{\Delta}=\tau$,
		\item $\vec{l}\cdot\vec{k}=\vec{L}\cdot\vec{K}=d$,
		\item $ l_1h_3-l_3h_1 =\begin{cases}0,\quad & \text{ if }  K_3=0,\\1,& \text{ if }  K_1,K_3>0.\end{cases}$
	\end{enumerate}
\end{cor}
\begin{proof}
	The first statement is Equation \eqref{eq:equations for tau} in the proof of Proposition \ref{prop:d,dj from k h delta}. For the other two, if $K_3>0$, by definition we have
	\begin{align*}
		\vec{L}\cdot\vec{K} & =
		\dfrac{1}{n} \left( (h_1d+K_3)K_1 + (h_3d-K_1)K_3 \right) = \dfrac{d}{n} \left(h_1 K_1 + h_3 K_3 \right) = d, \\
		l_1h_3-l_3h_1 & = 
		\dfrac{1}{n}\left((h_1d+K_3)h_3 - (h_3d-K_1)h_1\right) = \dfrac{1}{n}(K_3h_3 + K_1h_1) = 1.
	\end{align*}
	If $ K_3=0$ , then $h_3=l_3=0$. The identities $h_1d=l_1n$ and $n=h_1K_1$ give
	
	$$ d=l_1K_1=\vec L\cdot\vec K,\quad l_1h_3-l_3h_1=0. $$
\end{proof}

We summarize the relations among these parameters in the following theorem.

\begin{thm}\label{thm:parameters}
	Let $ \mfd(a,b,c,d) $ be a standard (1,1) diagram which specifies a knot in the lens space $ L(p ,q) \ (p > q \geq 0) $, and $2a+b > 0 $. Orient the curves $ \alpha $ and $ \beta$ so that the intersection number $ \alpha \cdot \beta = p $. Let $ n = 2a+b+c $, and $ \tau $ be the period parameter. Then $ \tau \equiv q \pmod{p} $, and the reduced parameters $ \vec{K} $, $ \vec{\Delta} $, $ \vec{H} $ and $ \vec{L} $ satisfy
	\begin{equation}\label{eq:structure}
	\mtrx{p}{\Delta_1&\Delta_3\\K_1&K_3}\mtrx{p}{h_1&l_1\\h_3&l_3}=\mtrx{p}{p&\tau\\n&d},
	\end{equation}
	and
	$$ \det \mtrx{p}{\Delta_1&\Delta_3\\K_1&K_3} = \tau n - pd, \quad  \det \mtrx{p}{h_1&l_1\\h_3&l_3} = \begin{cases}0,\quad& \text{ if } K_3=0,\\-1,& \text{ if } K_1,K_3>0,\end{cases} $$
\end{thm}

As a corollary, we have
\begin{cor}\label{cor:delta=tau*h-l}
	If $K_1,K_3>0$, then
	$\Delta_1 = \tau h_3 - pl_3, \quad \Delta_3 = -\tau h_1 + pl_1 $.
\end{cor}
\begin{proof}
	By Theorem \ref{thm:parameters}, 
	\begin{align*}
		\mtrx{p}{\Delta_1&\Delta_3}=\mtrx{p}{p&\tau}\mtrx{p}{h_1&l_1\\h_3&l_3}^{-1}=-\mtrx{p}{p&\tau}\mtrx{p}{l_3&-l_1\\-h_3&h_1}=\mtrx{p}{\tau h_3-pl_3&-\tau h_1+pl_1}.
	\end{align*}
\end{proof}

\begin{example}	\label{eg:D(4,0,17,9)}
	The diagram $\mfd(4,0,17,9) $ in Figure \ref{fig:D(4,0,17,9)} specifies the $ 6 $-twisted positive Whitehead double of the right-handed trefoil $ D_+ (T_{2,3}, 6) $ (see \cite{HO05} and \cite[Example 4.5]{HWY23}).
	
	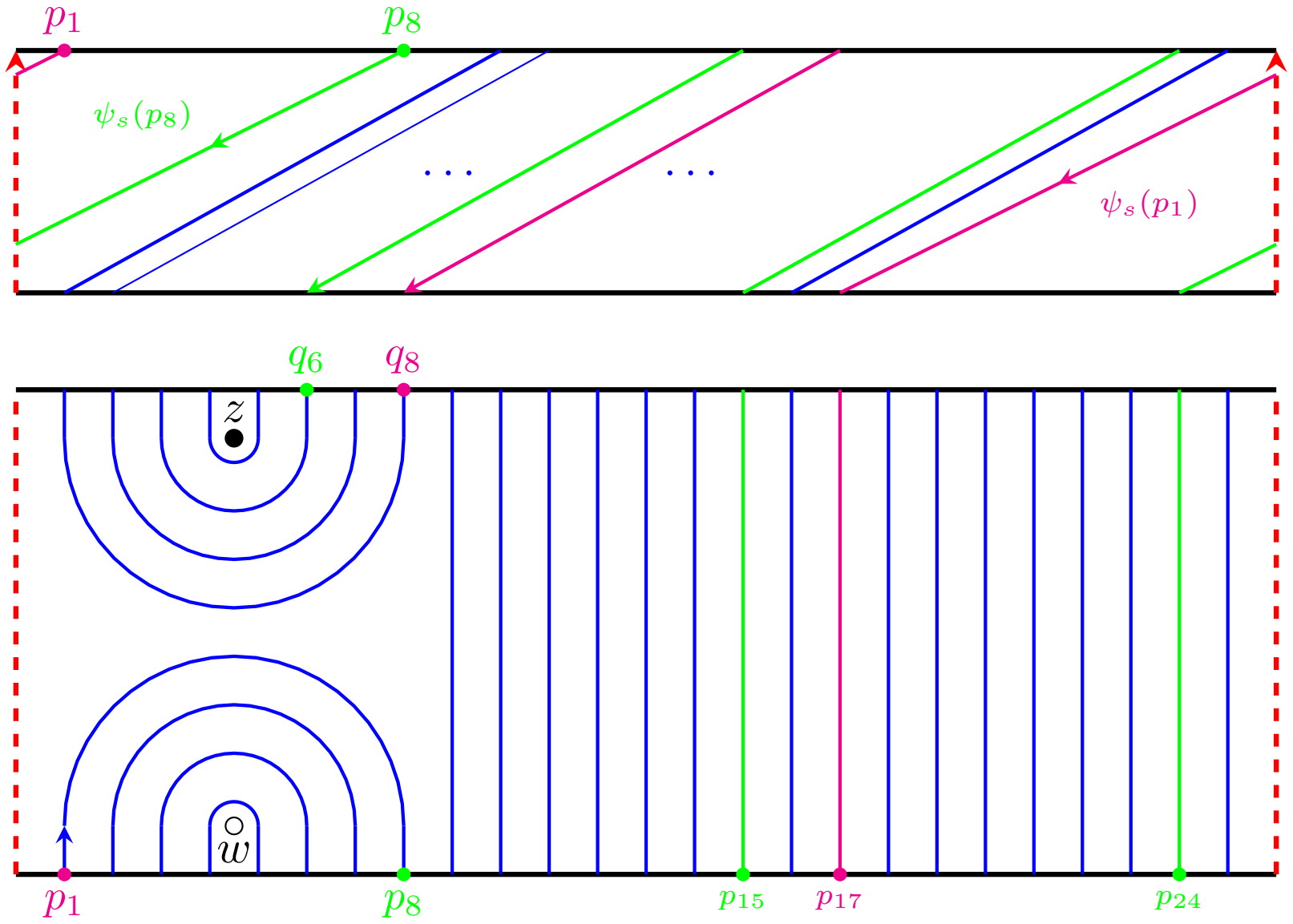
\begin{figure}[htbp]
	\centering
	\begin{tikzpicture}
		\def\y{4}
		\draw[very thick] (0.1*\y,0) -- (2.7*\y,0)
		(0.1*\y,\y) -- (2.7*\y,\y)
		(0.1*\y,1.2*\y) -- (2.7*\y,1.2*\y)
		(0.1*\y,1.7*\y) -- (2.7*\y,1.7*\y);
		\draw[very thick, dashed, red, ->] (0.1*\y,0) -- (0.1*\y,\y)
		(0.1*\y,1.2*\y) -- (0.1*\y,1.7*\y);
		\draw[very thick, dashed, red, ->] (2.7*\y,0) -- (2.7*\y,\y)
		(2.7*\y,1.2*\y) -- (2.7*\y,1.7*\y);
		\draw[thick, blue]
		(\y, 0) -- (\y, \y)
		(1.1*\y, 0) -- (1.1*\y, \y)
		(1.2*\y, 0) -- (1.2*\y, \y)
		(1.3*\y, 0) -- (1.3*\y, \y)
		(1.4*\y, 0) -- (1.4*\y, \y)
		(1.5*\y, 0) -- (1.5*\y, \y)
		(1.7*\y, 0) -- (1.7*\y, \y)
		(1.9*\y, 0) -- (1.9*\y, \y)
		(2*\y, 0) -- (2*\y, \y)
		(2.1*\y, 0) -- (2.1*\y, \y)
		(2.2*\y, 0) -- (2.2*\y, \y)
		(2.3*\y, 0) -- (2.3*\y, \y)
		(2.4*\y, 0) -- (2.4*\y, \y)
		(2.6*\y, 0) -- (2.6*\y, \y);
		\draw[thick, blue, ->] (0.2*\y, 0) -- (0.2*\y, 0.1*\y);
		\draw[thick, blue]
		(0.3*\y, 0) -- (0.3*\y, 0.1*\y)
		(0.4*\y, 0) -- (0.4*\y, 0.1*\y)
		(0.5*\y, 0) -- (0.5*\y, 0.1*\y)
		(0.6*\y, 0) -- (0.6*\y, 0.1*\y)
		(0.7*\y, 0) -- (0.7*\y, 0.1*\y)
		(0.8*\y, 0) -- (0.8*\y, 0.1*\y)
		(0.9*\y, 0) -- (0.9*\y, 0.1*\y);
		\draw [thick, blue,domain=0:180]
		plot ({0.55*\y + 0.35*\y*cos(\x)}, {0.1*\y + 0.35*\y*sin(\x)})
		plot ({0.55*\y + 0.25*\y*cos(\x)}, {0.1*\y + 0.25*\y*sin(\x)})
		plot ({0.55*\y + 0.15*\y*cos(\x)}, {0.1*\y + 0.15*\y*sin(\x)})
		plot ({0.55*\y + 0.05*\y*cos(\x)}, {0.1*\y + 0.05*\y*sin(\x)});
		\draw[thick, blue]
		(0.2*\y, \y) -- (0.2*\y, 0.9*\y)
		(0.3*\y, \y) -- (0.3*\y, 0.9*\y)
		(0.4*\y, \y) -- (0.4*\y, 0.9*\y)
		(0.5*\y, \y) -- (0.5*\y, 0.9*\y)
		(0.6*\y, \y) -- (0.6*\y, 0.9*\y)
		(0.7*\y, \y) -- (0.7*\y, 0.9*\y)
		(0.8*\y, \y) -- (0.8*\y, 0.9*\y)
		(0.9*\y, \y) -- (0.9*\y, 0.9*\y);
		\draw [thick, blue,domain=-180:0]
		plot ({0.55*\y + 0.35*\y*cos(\x)}, {0.9*\y + 0.35*\y*sin(\x)})
		plot ({0.55*\y + 0.25*\y*cos(\x)}, {0.9*\y + 0.25*\y*sin(\x)})
		plot ({0.55*\y + 0.15*\y*cos(\x)}, {0.9*\y + 0.15*\y*sin(\x)})
		plot ({0.55*\y + 0.05*\y*cos(\x)}, {0.9*\y + 0.05*\y*sin(\x)});
		\draw (0.55*\y,0.1*\y) circle(0.07) node[below] {$ w $};
		\draw[fill=black] (0.55*\y,0.9*\y) circle(0.07) node[above] {$ z $};
		
		\draw[thick, blue]
		(0.2*\y, 1.2*\y) -- (1.1*\y, 1.7*\y)
		(1.7*\y, 1.2*\y) -- (2.6*\y, 1.7*\y);
		\draw[thin, blue]
		(0.3*\y, 1.2*\y) -- (1.2*\y, 1.7*\y)
		(1.6*\y, 1.2*\y) -- (2.5*\y, 1.7*\y);
		\draw[blue] (\y,1.5*\y) node[below] {$ \cdots $};
		\draw[blue] (1.5*\y,1.5*\y) node[below] {$ \cdots $};
		
		
		\draw[magenta, fill=magenta] (0.2*\y, 0) circle(0.05) node[below] {\small $ p_1 $};
		\draw[magenta, fill=magenta] (0.2*\y, 1.7*\y) circle(0.05) node[above] {\small $ p_1 $};
		\draw[magenta, fill=magenta] (1.8*\y, 0) circle(0.05) node[below] {\tiny $ p_{17} $};
		\draw[magenta, fill=magenta] (0.9*\y, \y) circle(0.05) node[above] {\small $ q_8 $};
		\draw[thick, magenta, ->]
		(0.2*\y, 1.7*\y) -- (0.1*\y, 1.65*\y)
		(1.8*\y, \y) -- (1.8*\y, 0)
		(1.8*\y, 1.7*\y) -- (0.9*\y, 1.2*\y);
		\draw[thick,magenta, decoration={markings,mark=at position 0.5 with \arrow{>}}, postaction={decorate}] (2.7*\y, 1.65*\y) -- (2.3*\y, 1.45*\y) node[below right]{\tiny $ \psi_s(p_1) $} -- (1.8*\y, 1.2*\y);
		
		\draw[green, fill=green] (0.9*\y, 0) circle(0.05) node[below] {\small $ p_8 $};
		\draw[green, fill=green] (0.9*\y, 1.7*\y) circle(0.05) node[above] {\small $ p_8 $};
		\draw[green, fill=green] (2.5*\y, 0) circle(0.05) node[below] {\tiny $ p_{24} $};
		\draw[green, fill=green] (1.6*\y, 0) circle(0.05) node[below] {\tiny $ p_{15} $};
		\draw[green, fill=green] (0.7*\y, \y) circle(0.05) node[above] {\small $ q_6 $};
		\draw[thick, green, decoration={markings,mark=at position 0.5 with \arrow{>}}, postaction={decorate}] 
		(0.9*\y, 1.7*\y) -- (0.5*\y, 1.5*\y) node[above left]{\tiny $ \psi_s(p_8) $} -- (0.1*\y, 1.3*\y);
		\draw[thick, green, ->]
		(2.7*\y, 1.3*\y) -- (2.5*\y, 1.2*\y)
		(2.5*\y, \y) -- (2.5*\y, 0)
		(2.5*\y, 1.7*\y) -- (1.6*\y, 1.2*\y)
		(1.6*\y, \y) -- (1.6*\y, 0)
		(1.6*\y, 1.7*\y) -- (0.7*\y, 1.2*\y);

	\end{tikzpicture}
	\caption{The diagram $\mfd(4,0,17,9) $. The magenta and green curves trace the paths defining $\psi_s(p_1)$ and $\psi_s(p_8)$, respectively. The correspondingly colored $p$-points mark the orbits $\mathcal{O}_\psi(p_1)$ and $\mathcal{O}_\psi(p_8)$.}
	\label{fig:D(4,0,17,9)}
	\end{figure}
	
	Let $ n = 25 $ and $ s=8 $. Tracing the paths in Figure \ref{fig:D(4,0,17,9)} gives
	$$\psi_s(p_1) = \psi^{-1}_d \circ T^{-1}(p_1) =q_{8},\quad \psi_s(p_8)=\psi^{-1}_d \circ T^{-2} (p_8) = q_6.$$
	Thus $K_1=2, K_3=7$, and $ h_1 = 2, h_3 = 3 $. Similarly,
	$$ \psi_s(p_2)=\psi^{-1}_d \circ T^{-4} (p_2) = q_7, $$
	so $ h_2 = 5 = h_1 + h_3 $. The partition of $S$ is
	$$ S_1=\{p_1\},\qquad S_2=\{p_2\},\qquad S_3=\{p_3,\ldots,p_8\}. $$
	The length parameters are $ l_1 = \frac{h_1d+K_3}{n} = 1,\ l_3 = \frac{h_3d-K_1}{n} = 1$.
	Following the orientation of $\beta$ gives
	$$\begin{aligned}
		\delta(\mathcal{O}_\psi(p_1)) &=\delta(\mathcal{O}_\psi(p_2)) = \delta(\mathcal{O}_\psi(p_5))=\delta(\mathcal{O}_\psi(p_6))=1, \\
		\delta(\mathcal{O}_\psi(p_3)) &=\delta(\mathcal{O}_\psi(p_4)) = \delta(\mathcal{O}_\psi(p_7))=\delta(\mathcal{O}_\psi(p_8))=-1.
	\end{aligned}$$
	Therefore,
	$$ \delta_1 =\delta(\mathcal{O}_\psi(p_1)) = 1, \quad
	\delta_2 =\delta(\mathcal{O}_\psi(p_2))=1, \quad
	\delta_3 = \sum_{i = 3}^8 \delta(\mathcal{O}_\psi(p_i)) = -2. $$
	In conclusion, 
	$$\vec{k}=(1,1,6),\quad \vec{h}=(2,5,3),\quad \vec{\delta}=(1,1,-2), \quad \vec{l}=(1,2,1). $$
	In particular, $ p=\vec\delta\cdot\vec h=2+5-6=1 $. Since $ T^{-2} (p_2) = p_{9} $, one can obtain
	$$\tau=\sum_{i=1}^{9}\delta(p_i)=\delta(p_9) = \delta(p_2)=1, \quad \tilde{d}= \tau n-d= 16.$$
	It is easy to check that Equation \eqref{eq:structure} holds.
\end{example}

\subsection{Parameters for formal diagrams}\label{subsec:paraformal}\hfill

Let $D(a,b,c,d)$ be a formal $ (1,1)$ diagram with $ n=2a+b+c, \ s=2a+b>0 $. Orient $\alpha$ and each component of $ \bm{\beta}$, and set $ p= \sum_{\beta\in \bm{\beta}} \alpha \cdot\beta $.

The definitions of $\psi_s$, the orbits $O_\psi(p_i)$, and the parameter vectors $\vec k,\vec h,\vec\delta,\vec l$, together with their reduced versions, carry over unchanged from Sections \ref{subsec:defparameters} and \ref{subsec:relation of parameters} to formal $(1,1)$ diagrams, with an orientation chosen for each component of $\bm{\beta}$. Indeed, these constructions depend only on the arc connections in $D_v$ and $D_t$ and the local intersection signs, and do not require $\beta$ to be connected. The connectedness of $ \beta $ curve in standard diagram was used to obtain the decomposition 
$$ L=\bigsqcup_{i=1}^{s}\mathcal{O}_\psi(p_i). $$
For a formal diagram, some components of $\bm{\beta}$ may be disjoint from $S$. Such components consist entirely of vertical arcs in $D_v$ and arcs in $D_t$, and are not represented by any of the orbits $\mathcal{O}_\psi(p_i)$ with $p_i\in S$ (See the diagram $ D(1,1, 9, 6) $ for an example.). Thus, although the parameter definitions remain unchanged, the corresponding orbit sums account only for the components of $ \bm{\beta} $ that meet $ S $. We therefore set
$$ U=\bigsqcup_{i=1}^{s}\mathcal{O}_\psi(p_i),\quad
n'=\#U=\sum_{i=1}^{s}h(p_i). $$
Extend $T$ to the permutation of $L$ given by $T(p_i)=p_{i+d}$. Let $g=\gcd(n,d)$. Each application of the permutation $T$ adds $d$ to the index modulo $n$. If a residue class modulo $g$ is represented in $\{1,\ldots,s\}$, tracing from any point in that class until reaching $S$ places it in one of the orbits defining $U$. Otherwise, the class forms a closed component disjoint from $S$. Since $\{1,\ldots,s\}$ represents $\min\{s,g\}$ residue classes, each containing $n/g$ points, we obtain
$n'=\frac{n}{g}\min\{s,g\} $.
In particular, $ U = L $ if and only if $ s\ge\gcd(n,d) $ (see also Lemma \ref{lm:kh=n from sgcd}.).
To distinguish the contributions from $U$ from those of the entire diagram, define
$$p_S=\sum_{p_i\in U}\delta(p_i),\quad \tau_S=\sum_{\substack{1\le i\le d\\p_i\in U}}\delta(p_i).$$
These are the contributions to $p$ and $\tau$ from the components of $\bm{\beta}$ that meet $S$. Moreover, each residue class modulo $g$ contains exactly $d/g$ indices in $\{1,\ldots,d\}$. Hence
$$\#\bigl(U\cap\{p_1,\ldots,p_d\}\bigr)
=\frac{d}{g}\min\{s,g\}
=\frac{n'}{n}d.$$
The counting arguments of Section \ref{subsec:relation of parameters}, restricted to $U$, therefore give
$$\begin{pmatrix}
	\Delta_1&\Delta_3\\
	K_1&K_3
\end{pmatrix}
\begin{pmatrix}
	h_1&l_1\\
	h_3&l_3
\end{pmatrix}
= \begin{pmatrix}
	p_S&\tau_S\\
	n'&\dfrac{n'}{n}d
\end{pmatrix}.$$
When $s\ge\gcd(n,d)$, we have $U=L$, $n'=n$, $p_S=p$ and $\tau_S=\tau$, and the identity reduces to \eqref{eq:structure}.



\newpage


\section{Computing the new parameters from $ (a,b,c,d) $}\label{sec:d2K}\hfill

Given a standard (1,1) diagram $ \mfd(a,b,c,d) $, as compared to $ a, b, c, d $, the parameters $ \vec{k}, \vec{h} $ and $ \vec{\delta} $ give an explicit description of its combinatorial structure. 
In this section, we give a method to compute the parameters $ \vec{k}, \vec{h}, \vec{\delta} $, together with the length parameters and the period parameter $ \tau $ from the parameters $ a, b, c, d $. We follow the notation $ n = 2a+b+c$, $s = 2a+b $.

\subsection{Bunch, height, and length parameters}\hfill

In this subsection, we provide a method to compute the parameters $ \vec{k}, \vec{h} $ from the triple $ (n,d,s) $. 
Assume that $K_1,K_3>0$. Consider first the case $l_3=0$. The identity $l_1h_3-l_3h_1=1$ gives $l_1=h_3=1$. Hence $K_1=d$ and $n=dh_1+K_3$. This suggests applying successive division steps to reduce $l_3$ to zero.

\begin{lemma}\label{lm:relation of n/d and h/l}
	Suppose $K_1,K_3>0$ and $l_3>0 $. Write
	$$ \begin{aligned}
		h_1 & = m_1l_1-r_1, & \quad & 0<r_1\leq l_1; \\
		h_3 & = m_3l_3-r_3, &\quad & 0 \leq r_3<l_3; \\
		n & = m d - r, & \quad & 0\leq r<d.
	\end{aligned} $$
	Then $m=m_1=m_3$.
\end{lemma}
\begin{proof}
	By definition, we have
	\begin{align*}
		1=l_1h_3-l_3h_1=l_1(m_3l_3-r_3)-l_3(m_1l_1-r_1)=(m_3-m_1)l_1l_3+r_1l_3-r_3l_1.
	\end{align*}
	Notice that
	$$0\leq r_1l_3-1\leq l_1l_3-1<l_1l_3,\quad 0\leq r_3l_1\leq (l_3-1)l_1< l_1l_3.$$
	Thus
	$$|m_3-m_1|l_1l_3=|(r_1l_3-1)-r_3l_1|<l_1l_3. $$
	Therefore, $ m_1=m_3 $, and $$n=h_1K_1+h_3K_3=m_1(l_1K_1+l_3K_3)-(r_1K_1+r_3K_3).$$
	Note that it is also a division algorithm since
	$$0<r_1K_1+r_3K_3<l_1K_1+l_3K_3=d. $$
	Uniqueness of the quotient and remainder gives $m=m_1$.
\end{proof}

We introduce continued fraction to simplify the computation of parameters from $(a,b,c,d)$. 
Let $p$ and $q \ (>0)$ be two integers. According to division algorithm, there is a unique pair of integers $(a,r)$ such that
$$p=aq-r, \ 0\leq r<q. $$
Iterating this division gives the unique finite expansion
$$\dfrac{p}{q}=a_0-\dfrac{1}{a_1-\dfrac{1}{a_2-\dfrac{1}{\ddots-\dfrac{1}{a_{n-1}-\dfrac{1}{a_n}}}}}:=[a_0,a_1,a_2,\cdots,a_{n-1},a_n],$$
where $a_i\geq 2$ for $i\geq 1$. If $p/q$ is an integer, its expansion consists of the single term $[a_0]$.
We also allow a rational final entry. If $ x=[b_0,b_1,\ldots,b_t] $, 
we interpret
$$ [a_0,\ldots,a_{k-1},x] = [a_0,\ldots,a_{k-1},b_0,\ldots,b_t]. $$

Under the alternative division convention
$p=aq-r,\ 0<r\le q $, the process continues indefinitely. If $p/q=[a_0,\ldots,a_m]$ is the finite expansion above, this convention gives
$$ \dfrac{p}{q} =
[a_0,\ldots,a_{m-1},a_m+1,2,2,\ldots]. $$
The infinite expressions are interpreted as limits of their finite truncations. In particular,
$$ [2,2,2,\ldots]=1,\quad
[1,2,2,\ldots]=0. $$

\begin{thm}\label{thm:ramification number}
	Suppose $\mfd(a,b,c,d), \ d \neq 0 $ is a standard (1,1) diagram with reduced height parameters $\vec{H}$, reduced length parameters $\vec{L}$, and reduced bunch parameters $\vec{K}$ which satisfy $K_1,K_3>0$.
	Let $n=2a+b+c$, $s=2a+b$ and $\dfrac{n}{d}=[a_0,a_1,a_2,\cdots,a_m]$ be a continued fraction expression where $ a_k $ are integers and $  a_k \geq 2 $ for $k\geq 1$. Then there is an integer $0 \leq \rmfc\leq m$ and an integer $ a'_{\rmfc}$ such that
	$$\dfrac{h_3}{l_3}=\begin{cases}[a_0,a_1,\cdots,a_{\rmfc-1}],&\rmfc>0,\\\infty,&\rmfc=0,\end{cases} \quad
	\dfrac{h_1}{l_1}=[a_0,\cdots,a_{\rmfc-1},a_\rmfc-a'_\rmfc], \quad
	\dfrac{K_3}{K_1}=[a'_\rmfc,a_{\rmfc+1},a_{\rmfc+2},\cdots,a_m],$$
	where $\dfrac{h_3}{l_3}=\infty$ means that $h_3=1$ and $l_3=0$.
\end{thm}
\begin{proof}
	When $ l_3 = 0 $, in the beginning of this section, we have $ l_1 = h_3 = 1 $, and $ K_1 = d, dh_1 + K_3 = n $. Thus, $ \rmfc = 0 $ and $ a'_\rmfc = a_0 - h_1 $.
	 
	Suppose $ l_3 \neq 0 $ and $h_1=m_1l_1-r_1 \ (0<r_1\leq l_1)$ and $h_3=m_3l_3-r_3 \ (0\leq r_3<l_3)$. In the proof of Lemma \ref{lm:relation of n/d and h/l}, the condition $1=l_1h_3-l_3h_1$ leads to $m_1=m_3$. In addition, 
	$$r_1l_3-r_3l_1=(m_1l_1-h_1)l_3-(m_3l_3-h_3)l_1=l_1h_3-l_3h_1=1.$$
	Now for $j=1,3$, let $l_j^{(-1)}=h_j$, $l^{(0)}_j=l_j$ and 
	\begin{equation} \label{eq:l(i)}
		\begin{aligned}
			l_1^{(i-2)} & =m^{(i)}_1l_1^{(i-1)}-l_1^{(i)}, & \quad & 0<l_1^{(i)}\leq l_1^{(i-1)};\\
			l_3^{(i-2)} & =m^{(i)}_3l_3^{(i-1)}-l_3^{(i)}, & \quad & 0\leq l_3^{(i)}<l_3^{(i-1)}.
		\end{aligned}
	\end{equation}
	As long as $l_3^{(i-1)}\ne 0$, we have $m_1^{(i)}=m_3^{(i)}$ as well as $l_1^{(i)}l_3^{(i-1)}-l_3^{(i)}l_1^{(i-1)}=1$. 
	
	Set $d^{(-1)}=n$, $d^{(0)}=d$ and
	\begin{equation}\label{eq:d(i)}
		d^{(i-2)}=m^{(i)}d^{(i-1)}-d^{(i)}, \quad 0\leq d^{(i)} < d^{(i-1)}.
	\end{equation}
	We have $m^{(1)}=m_1^{(1)}=m_3^{(1)}$ and
	$$\begin{cases}d^{(-1)}=l_1^{(-1)}K_1+l_3^{(-1)}K_3,\\d^{(0)}=l_1^{(0)}K_1+l_3^{(0)}K_3.\end{cases}$$
	Suppose for all $k\leq i$ we have $m^{(k)}=m_1^{(k)}=m_3^{(k)}$ and $d^{(k)}=l_1^{(k)}K_1+l_3^{(k)}K_3, \ (l_3^{(i)} \neq 0) $, then
	\begin{align*}
		d^{(i+1)}=&m^{(i+1)}(l_1^{(i)}K_1+l_3^{(i)}K_3)-(l_1^{(i-1)}K_1+l_3^{(i-1)}K_3)\\
		=&(m^{(i+1)}l_1^{(i)}-l_1^{(i-1)})K_1+(m^{(i+1)}l_3^{(i)}-l_3^{(i-1)})K_3\\
		=&(m^{(i+1)}-m_1^{(i+1)})l_1^{(i)}K_1 + l_1^{(i+1)}K_1+ (m^{(i+1)}-m_3^{(i+1)})l_3^{(i)}K_3 + l_3^{(i+1)}K_3\\
		=&(m^{(i+1)}-m_1^{(i+1)})d^{(i)}+(l_1^{(i+1)}K_1+l_3^{(i+1)}K_3).
	\end{align*}
	Since $ 0 \leq d^{(i+1)} < d^{(i)} $ and 
	$$0 \leq l_1^{(i+1)}K_1+l_3^{(i+1)}K_3 < l_1^{(i)}K_1+l_3^{(i)}K_3 =d^{(i)},$$
	we obtain $m^{(i+1)}-m_1^{(i+1)}=0$ and
	$$d^{(i+1)}=l_1^{(i+1)}K_1+l_3^{(i+1)}K_3.$$
	In summary, assume that $l_3^{(\rmfc)}=0$ and $l_3^{(k)} \neq 0$ for all $k < \rmfc$, we have $m^{(k)}=m_1^{(k)}=m_3^{(k)}$ as well as
	$$d^{(k)}=l_1^{(k)}K_1+l_3^{(k)}K_3.$$
	
	Write $\dfrac{n}{d}=[a_0,a_1,\cdots,a_m]$. By Equation \eqref{eq:d(i)}, these $a_k$ are equal to $m^{(k+1)}$, and thus $m\geq \rmfc$.
	Stopping at $ \rmfc $ level, we have
	$$\dfrac{n}{d}=\left[a_0,a_1,\cdots,a_{\rmfc-1},\dfrac{d^{(\rmfc-1)}}{d^{(\rmfc)}}\right], \quad
	\dfrac{d^{(\rmfc-1)}}{d^{(\rmfc)}}=\left[a_{\rmfc},a_{\rmfc+1},\cdots,a_m\right].$$
	At $\rmfc$ level, with $l_3^{(\rmfc)}=0$, it holds that $ l_1^{(\rmfc)}=l_3^{(\rmfc-1)}=1 $ since $ l_1^{(\rmfc)}l_3^{(\rmfc-1)}-l_1^{(\rmfc-1)}l_3^{(\rmfc)}=1 $.
	So
	$$d^{(\rmfc)}=l_1^{(\rmfc)}K_1+l_3^{(\rmfc)}K_3=K_1, $$
	and 
	$$\dfrac{d^{(\rmfc-1)}}{d^{(\rmfc)}}=\dfrac{l_1^{(\rmfc-1)}K_1+l_3^{(\rmfc-1)}K_3}{l_1^{(\rmfc)}K_1+l_3^{(\rmfc)}K_3}=\dfrac{l_1^{(\rmfc-1)}K_1+K_3}{K_1}=l_1^{(\rmfc-1)}+\dfrac{K_3}{K_1}.$$
	Therefore, 
	$$\dfrac{K_3}{K_1}=[a_\rmfc-l_1^{(\rmfc-1)},a_{\rmfc+1},\cdots,a_{m}].$$
	The recurrences in Equation \eqref{eq:l(i)} also give
	$$ \frac{h_3}{l_3} =
	[a_0,\ldots,a_{\rmfc-1}], \quad 
	\frac{h_1}{l_1} =
	[a_0,\ldots,a_{r-1},l_1^{(\rmfc-1)}]. $$
	Setting $ a'_{\rmfc}:= a_\rmfc-l_1^{(\rmfc-1)} $ gives the stated form.
\end{proof}

\begin{mydef}\label{def:resolution of r-1 by r0}
	For $\{r_k\}_{-1\leq k \leq m}$ a finite sequence of integers with division algorithm
	$$r_{i-2}=a_ir_{i-1}-r_i, \quad 0\leq r_i<r_{i-1}, \quad 1 \leq i \leq m, $$
	where $r_0>0$ and the last item $r_m=0$, we call it a \textit{compact resolution of $r_{-1}$ by $r_{0}$}, written by $\rsln{c}{r_{-1},r_0}$, and call $m$ its length.
	For $\{r_k\}_{-1\leq k\leq m}$ a finite sequence satisfying $$r_{i-2}=a_ir_{i-1}-r_i, \quad 0<r_i\leq r_{i-1}, \quad 1 \leq i \leq m. $$
	If $m$ is the least non-negative index for which $r_m=r_{m-1}$, we call this sequence an \emph{open resolution of $r_{-1}$ by $r_0$}, denoted by $ \rsln{o}{r_{-1},r_0} $, and call $m$ its length.
\end{mydef}

In the proof of Theorem \ref{thm:ramification number}, we in fact obtain an extension of Equation \eqref{eq:structure}:
$$ \mtrx{p}{\Delta_1&\Delta_3\\K_1&K_3}
\mtrx{p}{h_1&l_1 & l_1^{(1)}, & \cdots  & l_1^{(\rmfc)} \\h_3&l_3  & l_3^{(1)}  & \cdots  & l_3^{(\rmfc)}}
=
\mtrx{p}{p&\tau  & *  & \cdots  & * \\n&d  & d^{(1)}  & \cdots  & d^{(\rmfc)}}. $$
Here both rows of the second factor are generated by the recurrences in Equation \eqref{eq:l(i)} up to the least index $ \rmfc \geq 0 $ for which $ l_3^{(\rmfc)}=0 $. If two consecutive terms in the first row agree before this index, their common value is repeated up to index $\rmfc$. When $ l_3=0 $, we take $ \rmfc = 0 $. The sequence
$$ n,d,d^{(1)},\ldots,d^{(\rmfc)} $$
is an initial segment of the compact resolution $ \rsln{c}{n,d}$.
Note that we have $ l_3^{(\rmfc)} = 0$, $ K_1=d^{(\rmfc)} $ and $ l_1^{(\rmfc)}=l_3^{(\rmfc-1)}=1 $; furthermore,
$$ d^{(\rmfc)} = K_1<s\leq K_1+K_3\leq l_1^{(\rmfc-1)}K_1+K_3=d^{(\rmfc-1)}. $$

\begin{mydef}\label{def:rmfc}
	Given a triple $ (n,d,s) $ with $ n, d, s \in \bbn, 0<d<n, 0<s\le n $. Let $ \{d^{(k)}\}_{-1\leq k\leq m}$ be a compact resolution of $d^{(-1)} = n $ by $d^{(0)} = d $. 
	The \emph{ramification number} of $ (n,d,s) $ is the unique integer $ \rmfc$ such that
	$$ d^{(\rmfc)} < s \leq d^{(\rmfc-1)}. $$
\end{mydef}

The inequalities obtained above identify the ramification number with the stopping index in the proof of Theorem \ref{thm:ramification number}.
The following corollary is immediately obtained.

\begin{cor}\label{cor:K1 from (n,d,s)}
	Suppose the triple $ (n,d,s) $ comes from a standard diagram with $ K_1,K_3>0 $. Let $\rsln{c}{n,d}=\{d^{(k)}\}_{-1\leq k\leq m}$ be a compact resolution of $d^{(-1)} = n $ by $d^{(0)} = d $. Then the ramification number $\rmfc$ and $K_1$ are determined by
	$$K_1=d^{(\rmfc)}<s\leq d^{(\rmfc-1)}. $$
\end{cor}

\begin{figure}[htbp]
	\centering
	\begin{tikzpicture}[xscale=-1]
		\def\y{2.5}
		\draw[very thick, decoration={markings, mark=at position 1 with {\arrow[scale=1.5]{>}}}, postaction={decorate}] (0,2*\y) -- (2*\y,2*\y)
		(0,0) -- (2*\y,0) node[left] {$ \alpha $};
		\draw[thick,dashed] (0,0) -- (0,2*\y)
		(2*\y, 0) -- (2*\y,2*\y);
		
		\draw[thick, green, decoration={markings, mark=at position 0.3 with \arrow{>}}, postaction={decorate}] (\y,0.3*\y) -- (0.5*\y,1.7*\y);
		\draw (\y,0.3*\y) circle(0.07) node[below] {$ w $};
		\draw[fill=black] (0.5*\y,1.7*\y) circle(0.07) node[above] {$ z $};
		\draw[green] (0.95*\y, 0.75*\y) node {$ t_{\alpha} $};
		
		\draw[very thick,blue](1.4*\y, 0) --  (1.4*\y, 2*\y)
		(1.8*\y, 0) --  (1.8*\y, 2*\y);
		\draw[thin,blue](1.5*\y, 0) --  (1.5*\y, 2*\y)
		(1.6*\y, 0) --  (1.6*\y, 2*\y)
		(1.7*\y, 0) --  (1.7*\y, 2*\y);
		\draw[blue] (1.9*\y, 1*\y) node {$ \beta $};
		\draw[very thick, blue] (0.2*\y, 2*\y) -- (0.2*\y, 1.7*\y)
		(0.8*\y, 2*\y) -- (0.8*\y, 1.7*\y)
		(0.4*\y, 2*\y) -- (0.4*\y, 1.7*\y)
		(0.6*\y, 2*\y) -- (0.6*\y, 1.7*\y);
		\draw[thin, blue] (0.3*\y, 2*\y) -- (0.3*\y, 1.7*\y)
		(0.7*\y, 2*\y) -- (0.7*\y, 1.7*\y);
		\draw [very thick, blue,domain=-180:0] plot ({0.5*\y + 0.3*\y*cos(\x)}, {1.7*\y + 0.3*\y*sin(\x)});
		\draw [thin, blue,domain=-180:0] plot ({0.5*\y + 0.2*\y*cos(\x)}, {1.7*\y + 0.2*\y*sin(\x)});
		\draw [very thick, blue,domain=-180:0] plot ({0.5*\y + 0.1*\y*cos(\x)}, {1.7*\y + 0.1*\y*sin(\x)});
		\draw[very thick, blue] (0.7*\y, 0) -- (0.7*\y, 0.3*\y)
		(1.3*\y, 0) -- (1.3*\y, 0.3*\y);
		\draw[thin, blue] (0.8*\y, 0) -- (0.8*\y, 0.3*\y)
		(1.2*\y, 0) -- (1.2*\y, 0.3*\y);
		\draw[very thick, blue] (0.9*\y, 0) -- (0.9*\y, 0.3*\y)
		(1.1*\y, 0) -- (1.1*\y, 0.3*\y);
		\draw [very thick, blue,domain=180:0] plot ({\y + 0.3*\y*cos(\x)}, {0.3*\y + 0.3*\y*sin(\x)});
		\draw [thin, blue,domain=180:0] plot ({\y + 0.2*\y*cos(\x)}, {0.3*\y + 0.2*\y*sin(\x)});
		\draw [very thick, blue,domain=180:0] plot ({\y + 0.1*\y*cos(\x)}, {0.3*\y + 0.1*\y*sin(\x)});
		\draw[very thick,blue](0.2*\y, 0) --  (\y, 2*\y)
		(0.5*\y, 0) --  (1.3*\y, 2*\y);
		\draw[thin,blue] (0.3*\y, 0) --  (1.1*\y, 2*\y)
		(0.4*\y, 0) --  (1.2*\y, 2*\y);
		
		\draw[blue] (0.3*\y, 2*\y) node[above] {$ a $}
		(1.15*\y, 2*\y) node[above] {$ b $}
		(1.6*\y, 2*\y) node[above] {$ c $};
		
		\draw[red, fill=red] (1.5*\y,0) circle(0.05); 
		\draw[red, fill=red] (0.7*\y,2*\y) circle(0.05); 
	\end{tikzpicture}
	\caption{The mirror diagram of Figure \ref{fig:HNF} is obtained by reflecting across the dashed line. Here the two red points that are identified are $ (n+1-i) $-th on the top and $ (n+1-i-d) $-th on the bottom.}
	\label{fig:mirrorHNF}
\end{figure}
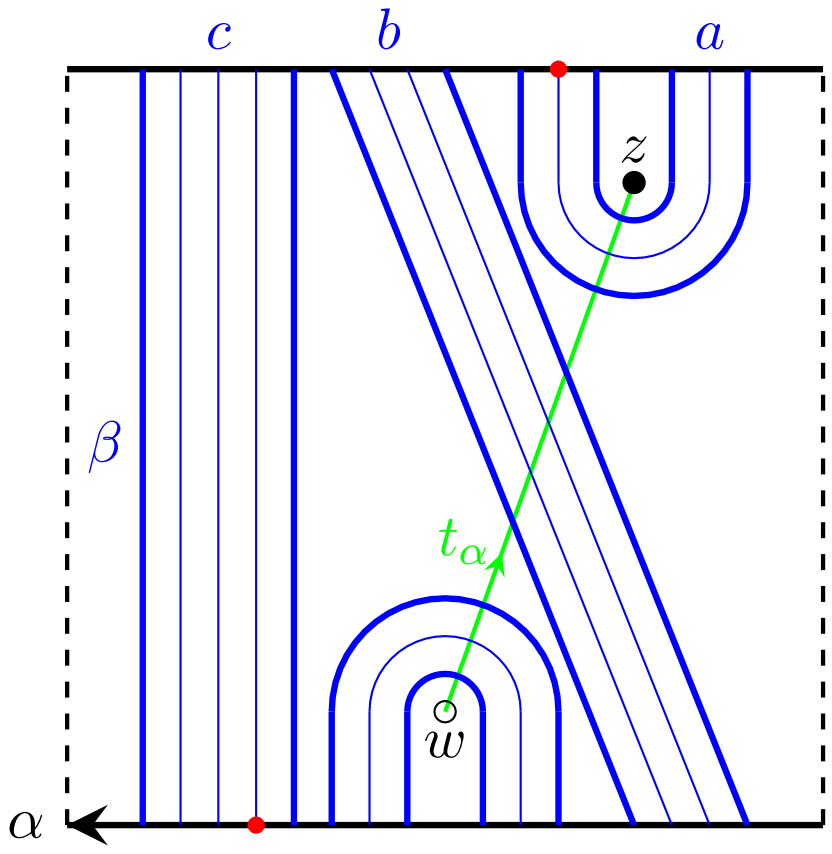

Consider the mirror diagram of a standard diagram $\mfd (a,b,c,d)$ with $K_1,K_3>0$, as shown in Figure \ref{fig:mirrorHNF}. 
We have mentioned in Remark \ref{remark:mirror} that our results also hold for the mirror diagram. With the conventions for mirror diagrams, its parameters $ \vec{k}', \vec{h}' $ and $ \vec{\delta}' $ satisfy
$$(h'_1, h'_2, h'_3) = (h_3, h_2, h_1), \quad (\delta'_1, \delta'_2, \delta'_3) = (\delta_3, \delta_2, \delta_1), \quad (k_1', k_2', k_3') = (k_3, k_2, k_1). $$
The values of $n$ and $s$ are unchanged, whereas the twist parameter becomes $n-d$.
Applying Corollary \ref{cor:K1 from (n,d,s)} to the mirror diagram therefore recovers $K_3$ from the compact resolution $\rsln{c}{n,n-d} $.

\begin{lemma}\label{lm:structrue of R(n,n-d)}
	Let $\rsln{c}{n,d}=\{d^{(k)}\}_{-1\leq k\leq m}$ be a compact resolution of $d^{(-1)} = n $ by $d^{(0)} = d < n $ with length $ m $, and let 
	$d^{(k-2)}=m^{(k)}d^{(k-1)}-d^{(k)}(0\leq d^{(k)} < d^{(k-1)}) $ be the division algorithm. The compact resolution $ \mathfrak{R}_c(n, n-d) $ is
	$$ \begin{aligned}
		\{ &n, n-d, n-2d, \cdots, n-(m^{(1)}-1)d=d-d^{(1)}, \\
		&d-2d^{(1)}, \cdots, d-(m^{(2)}-1)d^{(1)}=d^{(1)}-d^{(2)}, d^{(1)}-2d^{(2)},\cdots, \\
		&d^{(k-1)}-d^{(k)}, \cdots, d^{(k-1)}-(m^{(k+1)}-1)d^{(k)}= d^{(k)}-d^{(k+1)},\cdots, d^{(m-1)}, d^{(m)}=0 \}.
	\end{aligned}$$
	Here, common endpoints of consecutive blocks are listed only once, and empty blocks are omitted.
\end{lemma}
\begin{proof}
	Denote the terms of the displayed sequence by $r_i$. Within each block, consecutive terms have a common difference. At each common endpoint $r_{i-1} = d^{(k)}-d^{(k+1)} $, we have
	$$ d^{(k)}\equiv d^{(k+1)}\pmod{r_{i-1}}. $$
	Thus $ r_{i-2}+r_i \equiv 0 \pmod{r_{i-1}} $ and $ 0\leq r_i < r_{i-1} $. The result follows from Definition \ref{def:resolution of r-1 by r0}.
\end{proof}

\begin{cor}\label{cor:K3 from (n,d,s)}
	The assumptions are the same as in Corollary \ref{cor:K1 from (n,d,s)}. Then $K_3$ is determined by
	$$ K_3= d^{(\rmfc-1)}  - \left(\left\lfloor\dfrac{d^{(\rmfc-1)}-s}{d^{(\rmfc)}}\right\rfloor+1\right) d^{(\rmfc)}. $$
\end{cor}
\begin{proof}
	We have shown that $ K_3 = d^{(\rmfc-1)} - l_1^{(\rmfc-1)} d^{(\rmfc)} $ in the proof of Theorem \ref{thm:ramification number}, where $ l_1^{(\rmfc-1)} > 0 $.
	On the other hand, let $\rsln{c}{n,n-d}=\{r^{(i)}\}$, it holds that
	$$K_3=r^{(\rmfc')}<s\leq r^{(\rmfc'-1)},$$
	where $ \rmfc' $ is the ramification number of the triple $ (n, n-d, s) $.
	Note that each $ r^{(i)} $ forms like $ d^{(k-1)}-td^{(k)} $ by Lemma \ref{lm:structrue of R(n,n-d)}. If $ l_1^{(\rmfc-1)} > 1 $, we then have 
	$$K_3 = d^{(\rmfc-1)} - l_1^{(\rmfc-1)} d^{(\rmfc)} $$
	with $l_1^{(\rmfc-1)} $ the minimal positive integer $ t $ such that $d^{(\rmfc-1)}-td^{(\rmfc)}<s$,
	that is,
	$$ l_1^{(\rmfc-1)} = \left\lfloor\dfrac{d^{(\rmfc-1)}-s}{d^{(\rmfc)}}\right\rfloor+1. $$
	Thus
	$$ K_3= d^{(\rmfc-1)}  - \left(\left\lfloor\dfrac{d^{(\rmfc-1)}-s}{d^{(\rmfc)}}\right\rfloor+1\right) d^{(\rmfc)}. $$
	Otherwise $ l_1^{(\rmfc-1)} = 1 $ and $ K_3= d^{(\rmfc-1)} - d^{(\rmfc)} < s $. Combined with the fact that $ d^{(\rmfc)} < s \leq d^{(\rmfc-1)} $ gives $ \left\lfloor\dfrac{d^{(\rmfc-1)}-s}{d^{(\rmfc)}}\right\rfloor = 0 $, the equality also holds.	
\end{proof}

Combining Theorem \ref{thm:ramification number}, Corollary \ref{cor:K1 from (n,d,s)} and Corollary \ref{cor:K3 from (n,d,s)} gives an explicit procedure for computing the parameters $\vec{K}$, $\vec{H}$, $ \vec{L}$ from the triple $(n,d,s)$.
\begin{thm}\label{thm:Delta,h,k from dbar,n,s}
	Let $\mfd(a,b,c,d) $ be a standard (1,1) diagram with $ s=2a+b > 0 $, and set $n=2a+b+c $. Its bunch parameters $\vec{k}$, height parameters $\vec{h}$ and length parameters $\vec{l}$ as well as their reduced version $\vec{K}$, $\vec{H}$ and $\vec{L}$ can be determined as follows.
	\begin{enumerate}
		\item $s\mid\gcd(n,d)$ if and only if $K_3=0$. In this case,
		$$\vec{K}=(s,0), \quad \vec{H}=(\dfrac{n}{s},0),\quad \vec{L}=(\dfrac{d}{s},0).$$
		
		\item When $ s > \gcd(n,d) $. Let $\dfrac{n}{d}=[a_0,a_1,\cdots,a_m]$ be the continued fraction expression, $\rsln{c}{n,d}=\{d^{(k)}\}_{k\geq -1}$ be a compact resolution of $d^{(-1)}=n$ by $d^{(0)}=d$, and $\rmfc$ denote the ramification number. Then $\vec{K}$, $\vec{H}$ and $\vec{L}$ can be found in the following way:
		\begin{itemize}
			\item $K_1=d^{(\rmfc)}<s\leq d^{(\rmfc-1)}$ and $K_3=d^{(\rmfc-1)}  - \left(\left\lfloor\dfrac{d^{(\rmfc-1)}-s}{d^{(\rmfc)}}\right\rfloor+1\right) d^{(\rmfc)} $.
			\item $\dfrac{h_1}{l_1}=\left[a_0,a_1,\cdots,a_{\rmfc-1},a_\rmfc-\left\lceil\dfrac{K_3}{K_1}\right\rceil\right], \quad\dfrac{h_3}{l_3}=\begin{cases}[a_0,a_1,\cdots,a_{\rmfc-1}],\quad&\rmfc>0,\\\infty,&\rmfc=0.\end{cases}$
		\end{itemize}
		where $\dfrac{h_3}{l_3}=\infty$ means that $h_3=1$ and $l_3=0$.
	\end{enumerate}
\end{thm}

\begin{proof}
	If $K_3=0$, then $d=l_1s$ and $n=h_1s$. It follows that $s\mid\gcd(n,d)$. On the other hand, suppose $ 0 < K_1, K_3 < s $, from Equation \eqref{eq:structure} we have 
	$$\mtrx{p}{K_1 & K_3}=\mtrx{p}{n&d}\mtrx{p}{h_1&l_1\\h_3&l_3}^{-1} = -\mtrx{p}{n&d}\mtrx{p}{l_3&-l_1\\-h_3&h_1}=\mtrx{p}{-nl_3+d h_3 & nl_1 - dh_1}. $$
	In particular, $ \gcd(n,d) \mid K_1 $, so $ \gcd(n,d) \leq K_1< s $. Therefore, the conditions $K_3=0$, $s\mid\gcd(n,d)$ and $s \leq \gcd(n,d)$ are equivalent.
	
	For the case that $ K_1 = s, K_3 = 0 $, Equation \eqref{eq:structure} becomes
	$$ \mtrx{p}{\Delta_1 \\K_1}\mtrx{p}{h_1&l_1}=\mtrx{p}{p&\tau\\n&d}. $$
	As a consequence, once $ a,b,c,d$ are given, we can obtain
	$$ \vec{K}=(s, 0), \quad \vec{H}=(\dfrac{n}{s},0),\quad \vec{L}=(\dfrac{d}{s},0).$$
	
	In the case $K_1,K_3>0$, the statement follows from Corollary \ref{cor:K1 from (n,d,s)}, \ref{cor:K3 from (n,d,s)} and Theorem \ref{thm:ramification number}. Note that $ \left\lceil\dfrac{K_3}{K_1}\right\rceil $ equals the first term of the fraction expression of $ \dfrac{K_3}{K_1}$.
	
	The unreduced parameters are then recovered using the defining reduction conventions.
\end{proof}
\begin{remark}
	\begin{enumerate}
		\item The case $ s < \gcd(n,d) $ is not listed in Theorem \ref{thm:Delta,h,k from dbar,n,s} because it cannot occur for a standard (1,1) diagram. In particular, the condition $s|\gcd(n,d)$ can be replaced by $s=\gcd(n,d)$ in the first case. See Corollary \ref{cor:s=gcd(n,d)} below.
		
		\item When $ s>\gcd(n,d) $, we have $ K_1, K_3>0 $. In this case, $ l_1 h_3 - l_3 h_1 = 1 $ holds, and it follows that $\gcd(h_1,l_1)=\gcd(h_3,l_3)=1$.
		Hence the ratios $\dfrac{h_1}{l_1}$ and $ \dfrac{h_3}{l_3} $ uniquely determine the corresponding pairs of non-negative integers, with $ \dfrac{h_3}{l_3} =\infty $  interpreted as $(h_3,l_3)=(1,0) $.
		
		\item Theorem \ref{thm:Delta,h,k from dbar,n,s} itself does not a priori require $\mathfrak{D}(a,b,c,d)$ to be a  standard (1,1) diagram. That is, given a formal diagram $ D(a,b,c,d)$, we can apply the process to yield $ \vec{K} $, $ \vec{H} $ and $ \vec{L} $ as long as $ 2a+b \geq \gcd(2a+b+c, d) $. We can use this to check whether a formal diagram $ D(a,b,c,d) $ is geometric. See Section \ref{sec:criteriondiagram}.
	\end{enumerate}
\end{remark}

\begin{example}\label{eg:D(4,0,17,9)2}
	Consider the diagram $ \mfd(4, 0,17, 9) $ as an example again, where the period parameter $ \tau = 1 $. Denote $ n = 25$ and $ s = 8 $. One can compute that
	$$ \dfrac{n}{d} = \frac{25}{9} = [3,5,2], \quad \rsln{c}{n,d}=\{25, 9, 2, 1, 0\}. $$
	So the ramification number $ \rmfc = 1 $, and
	$$ K_1 = 2 < s \leq 9, \quad
	K_3 =  9 - \left(\left\lfloor\dfrac{9-8}{2}\right\rfloor+1\right) \cdot 2 = 7. $$
	Alternatively, one can find $ K_3 $ by consider the compact resolution
	$$ \rsln{c}{n,n-d}=\{25, 16, 7, 5, 3, 1, 0\}. $$
	Here the ramification number $ \rmfc' $ of $ (n, n-d, s) $ is 1, which also yields $ K_3 = 7 $. The fact that $\vec{H} = (2, 3)$ and $\vec{L} = (1,1) $ are directly obtained from
	$$\dfrac{h_1}{l_1}=\left[3,5-\left\lceil\dfrac{7}{2}\right\rceil\right]= 2,\quad \dfrac{h_3}{l_3}=[3]=3.$$ 
	All of them agree with those in Example \ref{eg:D(4,0,17,9)}.
	
	We note that for the triple $ (n,d,s) = (25,9, 8) $, there is another standard diagram $ \mfd(2,4,17,9) $ whose $ \vec{K}, \vec{H}, \vec{L} $ are the same as above. It specifies a knot in lens space $ L(13, 5) $ whose period parameter $ \tau = 5 $, and $ \vec{\Delta} = (2,3) $.
\end{example}

Theorem \ref{thm:Delta,h,k from dbar,n,s} together with Equation \eqref{eq:structure} shows that for a standard (1,1) diagram, the data $ (a,b,c,d)$ and $(a,b,\vec H,\vec K,\vec L)$ determine one another. Indeed, for a non-isotropic diagram, $ \vec L$ can be recovered from $\vec H$ alone. The following lemma gives this recovery explicitly.

\begin{lemma}\label{lm:l from h}
	Suppose $h_3>0$ and $\dfrac{h_1}{h_3}=[a_0,a_1,\cdots,a_m]$ be a continued fraction expression where $ a_k $ are integers and $  a_0 \geq 1 $ and $ a_k \geq 2 $ for $ 1 \leq k \leq m $, then 
	$$\dfrac{l_1}{l_3}=
	\begin{cases}
	[a_0,a_1,\cdots,a_{m-1}],\qquad &m>0\\
	\infty,&m=0.
	\end{cases}$$
	where $\dfrac{l_1}{l_3}=\infty$ means that $l_1=1$ and $l_3=0$.
\end{lemma}
\begin{proof} 
	Note that $h_3>0$ means that $K_1,K_3>0$, and then $ l_1h_3-l_3h_1=1$.
	
	If $ \dfrac{h_1}{h_3}= a_0 $, then $ h_3 \mid l_1h_3-l_3h_1 =1 $, so that $ h_3 = 1 $. It forces $l_3=0$ since $ 0 \leq l_3 <h_3 $ by definition. And then $l_1=1$. 
	
	Suppose $m>0$ and $ h_3 > 1 $. By definition of continued fraction used here,
	$$\mtrx{p}{h_1\\h_3}=\mtrx{p}{a_0&-1\\1&}\mtrx{p}{a_1&-1\\1&}\cdots\mtrx{p}{a_m&-1\\1&}\mtrx{p}{1\\0}.$$
	Let
	$$ A_i=\mtrx{p}{x_i&y_i\\z_i&w_i}=\mtrx{p}{a_0&-1\\1}\mtrx{p}{a_{1}&-1\\1}\cdots\mtrx{p}{a_{i}&-1\\1}, \ 0 \leq i \leq m. $$
	In particular, $ x_m = h_1, z_m  = h_3 $. Consider $ [a_0,a_1,\cdots,a_{m-1}] := \dfrac{u}{v} $, where $ \gcd(u, v) = 1 $, then
	$$ \mtrx{p}{u\\v}=A_{m-1}\mtrx{p}{1\\0} = \mtrx{p}{x_{m-1}\\z_{m-1}}, \quad \mtrx{p}{h_1\\h_3}=A_{m-1}\mtrx{p}{a_m&-1\\1&}\mtrx{p}{1\\0} = A_{m-1}\mtrx{p}{a_m \\1}, $$
	and
	$$\det \mtrx{p}{u&h_1\\ v&h_3} = \det A_{m-1} \cdot \det \mtrx{p}{1 & a_m\\ 0 &1}=1.$$
	On the other hand, $x_{0}+y_{0}=a_0-1 \geq 0$ and $ z_0 + w_0 = 1 $. In general, if $x_{i-1}+y_{i-1}\geq 0$ and $z_{i-1}+w_{i-1}\geq 0$, by the fact that $ A_{i}=A_{i-1}\mtrx{p}{a_{i}&-1\\1} $, one can get
	$$ \begin{aligned}
	x_{i} & = a_{i}x_{i-1}+y_{i-1} \geq x_{i-1}, \\
	z_{i} & = a_{i}z_{i-1}+w_{i-1} \geq z_{i-1}, \\
	x_{i}+y_{i} & = a_{i}x_{i-1}+y_{i-1}-x_{i-1}\geq x_{i-1}+y_{i-1}\geq 0, \\
	z_{i}+w_{i} & = a_{i}z_{i-1}+w_{i-1}-z_{i-1}\geq z_{i-1}+w_{i-1}\geq 0.
	\end{aligned} $$
	By induction, both $ x_i $ and $ z_i $ are non-decreasing. Especially,
	$$ u = x_{m-1}\leq x_m = h_1, \quad v = z_{m-1}\leq z_{m} = h_3. $$
	Assuming $ v = h_3 $, an argument similar to the above would yield $ h_3 = 1 $. Therefore, $0 < u \leq h_1$ and $ 0 \leq v < h_3 $. Note that the pair of integers $(a,b)$ such that $ah_3-bh_1=1$ and $0<a\leq h_1$, $0\leq b<h_3$ is unique. As a consequence, $(u,v) = (l_1,l_3)$, equivalently,
	$$\dfrac{l_1}{l_3}=[a_0,a_1,\cdots,a_{m-1}].$$
\end{proof}

\begin{cor}\label{cor:2paraareequiv}
	For a non-isotropic standard $(1,1)$ diagram, the quadruple $(a,b,c,d)$ and the data $(a,b,\vec H,\vec K)$ determine one another uniquely.
\end{cor}
\begin{proof}
	For a (1,1) diagram with the parameters $ (a,b,c,d) $, the parameters $ \vec{K} $ and $ \vec{H} $ can be computed by Theorem \ref{thm:Delta,h,k from dbar,n,s}.
	
	Conversely, suppose the parameters $ a,b, \vec{H},\vec{K} $ for a non-isotropic (1,1) diagram are given. $ c $ is determined by $ 2a+b+c = \vec{H} \cdot \vec{K} $. Lemma \ref{lm:l from h} gives a direct computation from $\vec{H}$ to the length parameters $\vec{L}$ if $ h_3 > 0 $, so that $ d $ is determined by $ d = \vec{K} \cdot \vec{L} $.
\end{proof}

The corresponding formulation in terms of $ (a,b,\vec h,\vec k)$ follows from the reduction conventions. We therefore also use
$$ \mfd (a,b,\vec H,\vec K)
\quad\text{and}\quad
\mfd (a,b,\vec h,\vec k) $$
for non-isotropic standard diagrams, and the corresponding notation with $ D (a,b,\vec H,\vec K) $ for formal diagrams with $K_3>0$.

The non-isotropic assumption in Corollary \ref{cor:2paraareequiv} is essential.
Distinct isotropic diagrams may share these parameters. For instance, the diagram $\mfd(1,1,12,3)$ specifies a knot in $L(5,1)$ and $\mfd(1,1,12,6)$ for a knot in $L(5,2)$. Both have the same $ (a, b, \vec{H}, \vec{K})  = (1,1, (5,0), (3,0)) $. In fact, isotropic diagrams are so special that we can find all of them. We will discuss the isotropic diagrams in Section \ref{subsec:isotropicdiagram}.

\subsection{Sign and period parameters}\label{sec: tau from a and b}\hfill

The bunch, height, and length parameters computed above depend on $a$ and $b$ only through $s=2a+b$. To determine the sign parameters and the period parameter, we now use $a$ and $b$ separately. Let
$$ \bm{\delta}=(\delta(p_1),\delta(p_2),\cdots,\delta(p_s)), \quad \bm{\delta}'=(\delta(q_1),\delta(q_2),\cdots,\delta(q_s)). $$
Here $ \delta(q_i) := \delta(\psi_d(q_i)) = \delta(p_{i+d}) $ for each $q_i\in L'$.
The rainbows and the slash lines in the diagram give
\begin{equation}\label{eq:delta1}
	\left\{ \begin{aligned}
		\delta(p_{i}) & =-\delta(p_{2a+2b+1-i}), & \quad & b<i\leq s, \\
		\delta(q_{i}) & =-\delta(q_{2a+1-i}), & \quad & 0<i\leq 2a, \\
		\delta(p_{i}) & =\delta(q_{2a+i}), & \quad & 0<i\leq b.
	\end{aligned} \right.
\end{equation}
Since the maps $\psi_d$ and $\psi_c$ preserve signs, a relation given by $\psi_s$ would be
\begin{equation}\label{eq:delta2}
	\bm{\delta}'=\bm{\delta}\mtrx{p}{&&I_{k_1}\\&I_{k_2}&\\I_{k_3}&&}.
\end{equation}
Define
\begin{equation}\label{eq:delta by psi}
	\Psi=\mtrx{p}{O_{b\times a}&I_b&O_{b\times a}\\I_a&&\\J_a&&}+\mtrx{p}{&&I_{k_1}\\&I_{k_2}&\\I_{k_3}&&}\mtrx{p}{&&I_a\\&&J_a\\O_{b\times a}&-I_b&O_{b\times a}},
\end{equation}
where $J_a=\mtrx{p}{&&1\\&\iddots&\\1&&} \in M_{a\times a}(\bbz) $ and $O_{b\times a}$ is the zero matrix in $ M_{b\times a}(\bbz) $. 
Combining Equations \eqref{eq:delta1} and \eqref{eq:delta2}, $ \bm{\delta} $ satisfies
$$\bm{\delta}\Psi=\bm{0}.$$

\begin{lemma}\label{lm:rank of Psi}
	The solutions of $ \bm{x} \Psi = 0 $ over $ \bbr $ are $ k \bm{\delta} \ (k \in \bbr )$. In particular, $\rk(\Psi)=s-1$.
\end{lemma}
\begin{proof}
	The discussion above means $ \bm{\delta} $ is a nontrivial solution of equation $ \bm{x} \Psi = 0 $ when $\mathfrak{D}(a,b,c,d)$ is a standard (1,1) diagram, so $\rk(\Psi) \leq s-1$.
	
	Let $ \bm{x} = (x_1, \cdots, x_s) $ and $ \bm{x}' = (x'_1, \cdots, x'_s) = \bm{x} \mtrx{p}{&&I_{k_1}\\&I_{k_2}&\\I_{k_3}&&} $, then $ \bm{x} \Psi = \bm{0} $ says that
	\begin{equation}\label{eq:xPhi}
		\begin{aligned}
			(&x_{b+1}+x_s,~ x_{b+2} +x_{s-1},~\cdots,~x_{b+a-1} +x_{b+a+2},~x_{b+a} +x_{b+a+1}, \\
			&x_1 - x'_{2a+1},~x_2 - x'_{2a+2},~\cdots,~x_{b-1} - x'_{s-1},~x_b - x'_s, \\
			&x_1'+x'_{2a},~x_2'+x'_{2a-1},~\cdots,~x'_{a-1}+x'_{a+2},~x'_a+x'_{a+1}) = \bm{0}.
		\end{aligned}
	\end{equation}
	Assign each point $ p_i $ the value $ x_i $, each item in Equation \eqref{eq:xPhi} corresponds to two points which are assigned these two numbers. For the first $ a $ terms in Equation \eqref{eq:xPhi}, from the construction of $ \Psi $, the two points assigned by $ x_{b+i} $ and $ x_{s-i+1} $ are connected by a bottom rainbow in the diagram. For the middle $ b $ terms, the two points are connected by a slash line and a vertical line with a certain height. For the last $ a $ terms, the two points are connected by a vertical line, a top rainbow and then a vertical line.
	For this reason, take $ x_1 = 0 $ at $ p_1 $, and the value of the next point of $ p_1 $ in the above sense must be zero, then the value of the next point being also zero, and so on. Since $\beta$ is connected and contains all the points $p_1,\ldots,p_s$, these relations propagate the value zero to every $x_i$.
	This means that every entry of a nonzero solution of $ \bm{x} \Psi = 0 $ is nonzero. In particular, provided $ \bm{x} $ is a nonzero solution, then $ \bm{\delta} - \frac{\delta(p_1)}{x_1} \bm{x} = 0 $ since it is also a solution whose first term is zero. That is, all solutions are of the form $ k \bm{\delta} $ for some $ k \in \bbr $, from which we obtain $\rk(\Psi)=s-1$.
\end{proof}

By Lemma \ref{lm:rank of Psi}, the left kernel of $\Psi$ is one-dimensional and spanned by $\delta$. Hence the only two vectors in $\{\pm1\}^s$ satisfying $ \bm{x} \Psi = \bm{0} $ are $\delta$ and $-\delta$.
Let
$$ \bm{h} = (h_1, \cdots, h_1, h_2, \cdots, h_2, h_3, \cdots, h_3), $$
where the number of $ h_i $ are $ k_i, i=1,2,3 $ respectively. Then $ \bm{\delta} \cdot \bm{h} = \vec{\delta}\cdot\vec{h} = p>0$,
which helps us to choose the correct one. This leads to the following result. 

\begin{thm}\label{thm:tau from a,b}
	Let $\mathfrak{D}(a,b,c,d)$ be a standard (1,1) diagram. Suppose the parameters $\vec{k}$, $\vec{h}$ and $\vec{l}$ are given by Theorem \ref{thm:Delta,h,k from dbar,n,s}. Let $ s = 2a+b $, $ \bm{h} = (h_1, \cdots, h_1, h_2, \cdots, $ $ h_2, h_3, \cdots, h_3) $, with $k_i$ copies of $h_i$, for $i=1,2,3$. Then $\bm{\delta}=(\delta(p_1),\delta(p_2),\cdots,\delta(p_s)), \ \delta(p_i) \in \{ \pm 1 \} $ is uniquely determined by
	\begin{equation}\label{eq:bmdelta}
		\left\{ \begin{aligned}
			\bm{\delta} \Psi & = 0, \\
			\bm{\delta} \cdot \bm{h} & > 0.
		\end{aligned} \right.
	\end{equation}
	Where $\Psi$ is defined in Equation \eqref{eq:delta by psi}.
	Moreover, the sign parameters $\vec{\delta}$ and the period parameter $\tau$ are determined by
	\begin{itemize}
		\item $\displaystyle{
			\delta_1 = \sum_{i=1}^{k_1}\delta(p_i), \quad
			\delta_2=\sum_{i=k_1+1}^{k_1+k_2}\delta(p_i), \quad
			\delta_3=\sum_{i=s-k_3+1}^{s} \delta(p_i)		}$,
		\item $\tau=\delta_1l_1+\delta_2l_2+\delta_3l_3$.
	\end{itemize}
	In particular, let $ p = \bm{\delta} \cdot \bm{h}$, then $ \mfd(a, b,c, d) $ specifies a knot in the lens space $ L(p, q)$, where $0\le q<p$ and $q\equiv\tau\pmod p$.
\end{thm}

Once $ \bm{\delta} $ has been determined, the period parameter can be read directly from $ \tau=\sum\limits_{i=1}^{d}\delta(p_i) $ when $ d\leq s$. In general, it requires $ \vec{\delta} $ to be computed first. Theorem \ref{thm:Delta,h,k from dbar,n,s} together with Theorem \ref{thm:tau from a,b} provides a way to compute $\tau $ from $(a,b,c,d)$.

\begin{example}
	In Example \ref{eg:D(4,0,17,9)2}, we figure out the parameters of $\mathfrak{D}(2,4,17,9)$ specifying a knot in $ L(13,5)$, which are
	$$\vec{k}=(1,1,6),\qquad \vec{h}=(2,5,3), \qquad \vec{l}=(1,2,1). $$
	It follows that
	\begin{align*}
		\Psi=&\mtrx{p}{O_{4\times 2}&I_4&O_{4\times 2}\\I_2&&\\J_2&&} + \mtrx{p}{ & &1 \\ & 1 & \\ I_{6} & &} \mtrx{p}{&&I_2\\&&J_2\\O_{4\times 2}&-I_4&O_{4\times 2}} \\
		= & \mtrx{p}{
			&&1&&&-1&&\\
			&&&1&-1&&&\\
			&&&&1&&1&\\
			&&&&&1&&1\\
			1&&&&&&&1\\
			&1&&&&&1&\\
			&1&-1&&&&&\\
			1&&&-1&&&&}.
	\end{align*}
	So $ \bm{\delta} \Psi = 0 $ and $ \bm{\delta} \cdot (2,5,3,3,3,3,3,3) = p>0 $ give $ \bm{\delta}= (1,1,1,1,-1,-1,1,1)$ and $p=13$.
	Therefore,
	$$\delta_1= \delta(p_1)=1, \qquad
	\delta_2= \delta(p_2)=1, \qquad
	\delta_3= \sum_{i=3}^{8}\delta(p_i)=2, $$
	and $$ \tau=\delta_1l_1+\delta_2l_2+\delta_3l_3=5.$$
\end{example}

\newpage



\section{An algebraic criterion for geometric diagrams}\label{sec:criteriondiagram}\hfill

The parameters introduced above yield an algebraic criterion for a formal (1,1) diagram to be geometric. Recall that a formal diagram is geometric precisely when its $\bm{\beta} $ curve is connected and $[\alpha]\cdot[\beta]\ne0 $. We first establish necessary arithmetic conditions and classify the isotropic standard diagrams.

Throughout this section, let $ a,b,c,d\in\mathbb Z_{\ge0}$, and put $ s=2a+b,\ n=2a+b+c, \ 0\le d<n $. We restrict attention to lens spaces $L(p,q)$ with $p>0$.
If $s=0$, then $a=b=0$, and the components of $\bm{\beta} $ correspond to the cycles of the translation $ i\mapsto i+d\pmod c$. Hence $ D(0,0,c,d)$ is geometric if and only if $\gcd(c,d)=1$. In the remainder of this section, assume that $s>0$.


Recall we have two bijections:
\begin{align*}
	&&&&&&\qquad&\psi_c:&L\setminus S&\to L'\setminus S',&p_i\mapsto& q_i,&&&&&\qquad&\\
	&&&&&&\qquad&\psi_d:&L'&\to L,&q_i\mapsto& p_{i+d}.&&&&&\qquad&
\end{align*}
in Section \ref{sec:newparameters}, where $L=\{p_i\,|\,1\leq i\leq n\}, \ L'=\{q_i\,|\,1\leq i\leq n\}, \ S=\{p_i\,|\,1\leq i\leq s\},\ S'=\{q_i\,|\,1\leq i\leq s\} $.
Similarly, the rainbows and the slash lines give maps over subsets of $L\cup L'$. Let $$S_a=\{p_i|b<i\leq s\},\quad S_b=\{p_i|0<i\leq b\},\quad S'_a=\{q_i|0<i\leq 2a\},\quad S'_b=\{q_i|2a<i\leq s\}$$
and define
\begin{align*}
	&\psi_a:&&&(S_a\cup S'_a)&\to(S_a\cup S'_a);&\qquad &p_i\mapsto p_{2a+2b+1-i},\quad q_j\mapsto q_{2a+1-j},&\\
	&\psi_b:&&&S_b&\to S'_b;&\qquad &p_i\mapsto q_{i+2a}.&
\end{align*}
From these maps, we have the following relationship of $a,b,c,d$.
\begin{prop}\label{cor:gcd(a,b,c,K_1,K_3)=1}
	Let $\mathfrak{D}(a,b,c,d)$ be a standard (1,1) diagram. Then
	$$ \gcd(2a,b,c,d)=1.$$
\end{prop}
\begin{proof}
	Let $m=\gcd(2a,b,c,d)$. By definition, $\psi_b, \psi_c$ and $\psi_d$ preserve the index modulo $m$, whereas $\psi_a$ sends $i$ to $1-i$ modulo $m$.
	Since all points in $L\cup L'$ are connected by these arcs to form a single closed curve, $m$ can only be $1$ or $2$.
	Assume that $m=2$, and in particular, $n=2a+b+c$ is even. Tracing the diagram from $p_1$, consider the parity of the coordinates of points. For any pair of two successive points, the parity of their coordinates changes exactly when the arc connecting them is a rainbow, which is just the condition that they have opposite signs. Therefore, 
	$$\delta(p_i)=\begin{cases}\delta(p_1),\quad &i\equiv 1\pmod{2},\\ -\delta(p_1),&i\equiv 0\pmod{2}.\end{cases}$$
	It follows that 
	$$p=\sum_{i=1}^n\delta(p_i)=0,$$
	which is a contradiction. So $m=1$, i.e., $\gcd(2a,b,c,d)=1$.
\end{proof}

For the special case that $ a = 0 $, it is immediate that $D(0,b,c,d)$ is a standard (1,1) diagram if and only if $ \gcd (b+c, d) = 1 $.
Suppose now that $ d = 0 $ and $ s > 0 $, it is clear that $ \bm{\beta} $ has more than one component if $ c \neq 0 $.
By Proposition \ref{cor:gcd(a,b,c,K_1,K_3)=1}, 
a necessary condition for $ D(a,b,0,0)$ to be geometric is that $ \gcd(2a,b)=1 $. Indeed, this condition is also sufficient, since $ D(a,b,0,0)$ represents the two-bridge knot $ \mathfrak{b}(2a+b, a) $ in $S^3$ whenever $ \gcd(2a,b) = 1 $. Here $ \mathfrak{b}(u, v) $ is the \textit{Schubert normal form} for the two-bridge knots, where $ u $ is odd, $ v \in \bbz $, and $ \gcd (u, v) = 1 $. See \cite{Ras02, Ye23} for the identification with the two-bridge knot $\mathfrak{b}(2a+b,a)$. An alternative proof of geometricity is given in Proposition \ref{prop:2bridge}.
\begin{cor}\label{cor:2-bridgeknot}
	The formal (1,1) diagram $ D(a,b,c,0) $ with $ 2a+b > 0 $ is geometric if and only if $ c = 0 $, $ \gcd(2a,b) = 1 $. In particular, if $ a> 0 $, $ D (a,b,0,0) $ specifies the two-bridge knot $ \mathfrak{b}(2a+b, a) $ in $S^3$. 
\end{cor}

\subsection{Isotropic diagrams}\label{subsec:isotropicdiagram} \hfill

As an application, we can find all the isotropic diagrams.
Consider two standard diagrams $ \mfd(1,1,6,3) $ and $ \mfd(1,1,3,3) $, their parameters are $ K^{(1,1,6,3)}_3 = K^{(1,1,3,3)}_3 = 0 $ \footnote{Here we use the labels in the upper right corner to distinguish the parameters of different diagrams.}. One can find that their $\beta$ curves are very similar though the heights are different. In general, for an isotropic diagram, we can reduce its height to get another one which is also isotropic. In this example, after reducing the height to one, we would get $ \mfd(1,1,0,0) $, which has the same bunch and sign parameters as $ \mfd(1,1,6,3) $ and $ \mfd(1,1,3,3) $.

\begin{thm}\label{thm:tau for K_3=0}
	Suppose the standard (1,1) diagram $\mathfrak{D}(a,b,c,d)$ is isotropic. Then its reduced sign parameters $\vec{\Delta} $ and the period parameter $\tau$ satisfy
	$$ \vec{\Delta}=(1,0), \quad \tau =\dfrac{d}{2a+b}. $$
\end{thm}
\begin{proof}
	Let $s = 2a+b$. Suppose $\mathfrak{D}(a,b,c,d)$ is isotropic, i.e., $\Delta_3 = K_3=0$, $ K_1 = s $
	and $\psi_s(p_i)=q_i$ for all $p_i\in S$.
	By Equation \eqref{eq:structure},
	$$ p=h_1\Delta_1, \quad \tau = \Delta_1 l_1 = \dfrac{\Delta_1 d}{K_1} = \dfrac{\Delta_1 d}{s}. $$
	In particular, $ \Delta_1>0 $. It is sufficient to show $ \Delta_1 = 1 $.
	
	For each $1\le i\le s$, consider the orbit chain of height $h_1$ joining $q_i$ to $p_i$. Since $\psi_s(p_i)=q_i$, replacing each such chain by a direct connecting arc preserves the endpoint pairings of the remaining rainbow and slash arcs. The resulting diagram is therefore $ D(a,b,0,0) $. 
	Moreover, the replacement preserves the connectedness of $\beta$ and changes its algebraic intersection number with $\alpha$ from $h_1\Delta_1$ to $\Delta_1>0$.
	Hence $ D(a,b,0,0) $ is geometric. If $ a=0 $, then $b=1$ by Corollary \ref{cor:2-bridgeknot}, and hence $ \Delta_1=1 $. If $ a>0$, Corollary \ref{cor:2-bridgeknot} implies that $  D(a,b,0,0) $ specifies a knot in $S^3$, so again $\Delta_1=1$. Therefore,
	$$ \vec\Delta=(1,0),\quad \tau=\frac{d}{2a+b}. $$
\end{proof}

From the proof, we have the following corollaries.

\begin{cor}
	Let $\mathfrak{D}(a,b,c,d)$ be an isotropic standard (1,1) diagram. 
	Set $ s = 2a+b, \ n = 2a+b+c $, then $s=\gcd(n,d)$, so that $ c = (p-1)s, \ d = qs $ for some integers $ p ,q $ satisfying $ 0 \leq q < p $.
	Moreover, the height parameter $ h_1 = p $, and this diagram specifies a knot in $L(p,q) $.
\end{cor}
\begin{proof}
	Suppose the isotropic diagram $\mathfrak{D}(a,b,c,d)$ specifies a knot in $L(p', q')$. By Theorem \ref{thm:tau for K_3=0} we have
	$$ \mtrx{p}{p'&\tau\\n&d} = \mtrx{p}{\Delta_1 \\K_1}\mtrx{p}{h_1&l_1} = \mtrx{p}{1 \\s}\mtrx{p}{h_1&l_1}=\mtrx{p}{h_1&l_1\\sh_1&sl_1}. $$
	Thus, $ p' = h_1$ and $ n = sh_1 $, so that we can take $ p = h_1 = p' $ and then $ c=(p-1)s $.
	Note that $ \tau = \frac{d}{s} $. Take $ q = \tau $, we have $ d = qs $, and $ 0\leq q<p $ since $ 0\leq d<n $. Hence, the diagram specifies a knot in $ L(p', \tau) = L(p,q) $. Furthermore, we can obtain
	$$\gcd(n,d) = \gcd(s h_1, s l_1)=s\gcd(h_1,l_1) = s\gcd(p,\tau)=s\gcd(p,q)=s.$$
\end{proof}

For the isotropic standard diagram $ \mfd(a, b, (p-1)(2a+b), q(2a+b)), 0 \leq q < p $, it is obvious that $ \gcd(p, q) = 1 $. We note that this condition together with $\gcd(2a, b) = 1$ are sufficient for a formal diagram to be an isotropic standard diagram. In fact, the isotropic diagram $ \mfd (a,b, (p-1)(2a+b), q(2a+b)) $ specifies a \emph{constrained knot} in $ L(p, q) $, which is the knot $ C(p, q^{-1}, 1, 2a+b, a) $ following the notation in \cite{Ye23}, where $ q^{-1} $ is the inverse of $ q $ in $ \bbz/p\bbz$.

\begin{cor}\label{cor:s=gcd(n,d)}
	All of the isotropic diagrams are
	$$ \{ \mfd(a,b,(p-1)(2a+b), q(2a+b)) \,|\, 0 \leq q < p, \ \gcd(2a, b) = \gcd(p, q) = 1 \}. $$
	Each of these specifies a knot in $ L(p, q) $.
\end{cor}

\begin{cor}\label{cor:gcd(K_1,K_3)=gcd(n,d)}
	Let $\mathfrak{D}(a,b,c,d)$ be a standard (1,1) diagram. Set $ s = 2a+b > 0, n = 2a+b+c $.
	Then $ s \geq \gcd (n, d) $, and the bunch parameter $\vec{k}$ and the reduced bunch parameter $\vec{K}$ satisfy
	$$\gcd(K_1,K_3)=\gcd(n,d),\quad \gcd(k_1,k_2,k_3)=\gcd(n,d,s). $$ 
\end{cor}

\begin{proof}
	In the proof of Theorem \ref{thm:Delta,h,k from dbar,n,s}, we saw that if $ \mathfrak{D}(a,b,c,d) $ is not isotropic, then $ s > \gcd (n, d) $. Conversely, when the diagram is isotropic, $ s = \gcd (n, d) $ by Corollary \ref{cor:s=gcd(n,d)}. Therefore $ s \geq \gcd(n,d) $ always holds.
	
	If $\mathfrak{D}(a,b,c,d)$ is isotropic, by Corollary \ref{cor:s=gcd(n,d)} we have 
	$$\gcd(n,d)=s=K_1=\gcd(K_1,K_3).$$
	Otherwise, $K_1,K_3>0$, we have
	$$\mtrx{p}{K_1&K_3}\mtrx{p}{l_1&h_1\\l_3&h_3}=\mtrx{p}{d&n}.$$
	Since $l_1h_3-l_3h_1=1$, we can obtain $\gcd(n,d)=\gcd(K_1,K_3)$ and
	\begin{align*}
		\gcd(k_1,k_2,k_3) & =\gcd(K_1,k_2,K_3)=\gcd(K_1,K_3,s)\\
		& =\gcd(\gcd(K_1,K_3),s)=\gcd(\gcd(n,d),s)=\gcd(n,d,s).
	\end{align*}
\end{proof}

\subsection{A criterion for geometric formal diagrams}\label{sec:criterion for a,b,c,d geometric}\hfill

By Proposition \ref{cor:gcd(a,b,c,K_1,K_3)=1} and Corollary \ref{cor:gcd(K_1,K_3)=gcd(n,d)}, a necessary condition for a formal diagram $ D(a,b,c,d)$ to be geometric is
$$ \gcd(2a,b,c,d)=1,\quad
\gcd(2a+b+c,d)\leq 2a+b. $$
Let 
$$ 	\mcn=\{(a,b,c,d)\in\bbn^4 \,|\, d<2a+b+c, \ \gcd(2a+b+c,d) \leq 2a+b, \ \gcd(2a,b,c,d)=1 \}. $$
We restrict our attention to formal (1,1) diagrams $ D(a,b,c,d)$ with $ (a,b,c,d) \in \mcn $. In this case, the process of computing $ \vec{k} $ and $ \vec{h} $ in Theorem \ref{thm:Delta,h,k from dbar,n,s} can always be carried out. Thus the matrix $ \Psi $ in Equation \eqref{eq:delta by psi} can be obtained. It helps determine whether $ \bm{\beta} $ is connected and has nonzero algebraic intersection with $\alpha$. 
Since $\Psi$ only records information from the orbits intersecting $S$, we first show that these orbits contain all intersection points of the diagram.

\begin{lemma}\label{lm:kh=n from sgcd}
	Let $ {D}(a,b,c,d) $ be a formal (1,1) diagram with $ (a,b,c,d) \in \mcn $. Then its bunch and height parameters $ \vec{k} $ and $ \vec{h} $ can be computed as in Theorem \ref{thm:Delta,h,k from dbar,n,s}, and satisfy $\vec{k}\cdot\vec{h}=2a+b+c$.
\end{lemma}
\begin{proof}
	Follow the notation in Section \ref{sec:newparameters}, and denote $ n = 2a+b+c$ and $s= 2a+b $.
	The condition $ \gcd(n, d) \leq s $ ensures that the procedure in Theorem \ref{thm:Delta,h,k from dbar,n,s} can always be carried out.
	
	Denote $ r = \gcd(n,d) $. The orbits of the translation $ i\mapsto i+d\pmod n$ are precisely the residue classes modulo $r$. Since $r\leq s$, every orbit contains an index in $\{1,\ldots,s\}$. Thus $ \bigcup\limits_{i=1}^s\mathcal{O}_\psi(p_i) $ occupies all $ n $ intersection points. That is, all intersection points are accounted for by the bunch and height parameters, and hence
	$\vec k\cdot\vec h=n=2a+b+c $.
	
\end{proof}


\begin{thm}\label{thm:(a,b,c,d) geometric}
	Let $ {D}(a,b,c,d) $ be a formal (1,1) diagram with $ (a,b,c,d) \in \mcn $. Let $ \vec{k} $,$ \vec{h} $ be its bunch parameters and the height parameters, and $\Psi \in M_s(\bbz) $ be the matrix defined in Equation \eqref{eq:delta by psi}, where $ s = 2a+b$. Define $ \bm{h} = (h_1, \cdots, h_1, h_2, \cdots, h_2, h_3, \cdots, h_3) $ with $k_i$ copies of $h_i$, for $i=1,2,3$. The diagram $ {D}(a,b,c,d) $ is geometric if and only if the following two conditions are satisfied.
	\begin{enumerate}
		\item $\rk(\Psi)=s-1$.
		\item There exists a unique $ \delta\in\{\pm1\}^s $ satisfying
		$$ \bm{\delta} \Psi  = 0, \quad \bm{\delta} \cdot \bm{h}  > 0. $$
	\end{enumerate}
\end{thm}
\begin{proof}
	It is clear that the parameters of a standard (1,1) diagram satisfy those conditions.
	
	Suppose the parameters of $ D(a,b,c,d) $ satisfy the conditions, and the curves $ \alpha $ and $ \bm{\beta} $ of  $ D(a,b,c,d) $ are oriented. 
	Denote $ s = 2a+b, n=  2a+b+c $. By Lemma \ref{lm:kh=n from sgcd}, all points in $ L\setminus S $ are connected to some $ p_i\in S $.
	Pick one component $ \beta_1 $ in $\bm{\beta}$ and assume $ \{ p_{i_1}, p_{i_2}, \cdots, p_{i_t} \} = \{ p_i \in \beta_1 \cap \alpha \} \cap S $ are the intersection points of $ \beta_1$ and $ \alpha $ located in $ S $. If $\bm{\beta}$ has more than one component, then $ t < s $.
	Let $ \bm{\delta}_1 \in \bbz^s $ be the vector taking $ \delta(p_{i_j})$ as its $i_j$-th element for $1\leq j\leq t$ and zero elsewhere.
	Following the previous argument of Lemma \ref{lm:rank of Psi}, one can find that both $ \bm{\delta} = (\delta(p_1),\delta(p_2),\cdots,\delta(p_s)) $ and $ \bm{\delta}_1 $ are nonzero solutions of $ \bm{x} \Psi = \bm{0} $, and they are linearly independent by definition, which contradicts the assumption that $\rk{(\Psi)}=s-1$. Therefore, $\bm{\beta} $ is a single curve.
	Let $\bm{\eta}$ be the sign vector induced by either orientation of this curve. Since $\eta\Psi=0$ and the left kernel of $\Psi$ is one-dimensional, the vector $\bm{\delta}$ in the second condition is either $\bm{\eta}$ or $-\bm{\eta}$. Thus
	$$ |\alpha\cdot\bm{\beta}|=\bm{\delta}\cdot \bm{h}>0, $$
	and $D(a,b,c,d)$ is geometric.
\end{proof}

As an application, we show that $\gcd(2a,b)=1$ is a sufficient condition for the formal diagram $D(a,b,0,0)$ to be geometric. Applying Proposition \ref{prop:b<=c} twice, we see that $D(a,b,0,0)$, $D(a,0,b,b)$ and $D(a,0,b,2a)$ are geometric simultaneously. Thus, it suffices to consider $D(a,0,b,2a)$.

\begin{prop}\label{prop:2bridge}
	Suppose $\gcd(2a,b)=1$. Then $D(a,0,b,2a)$ is geometric and specifies a knot in $S^3$.
\end{prop}

\begin{proof}
	If $a=0$, then $b=1$, and the conclusion is immediate. Assume $a>0$. Set $s=2a$, $ n = 2a+b $ and write $ b = ms-r, \ 0<r<s $. Since $\gcd(s,b)=1$ and $s=2a$, the integer $r$ is odd. Moreover,
	$$ \dfrac{n}{d} = [m+1, \cdots ], \quad \rsln{c}{n,d}=\{2a+b, 2a, r,  \cdots \}. $$
	Applying Theorem \ref{thm:Delta,h,k from dbar,n,s}, we can yield that $ \rmfc = 1, \ K_1 = r, \ K_3= 2a-r $ as well as $ \dfrac{h_3}{l_3} = m+1 $, i.e., $ l_3 = 1, h_3 = m+1 $.
	On the other hand, $ \vec{L} \cdot \vec{K} = 2a $ and $ l_1 h_3 - l_3 h_1 = 1 $, it follows that $ l_1 = 1 $ and $ h_1 = m $. In conclusion,
	$$\vec{K}=(r,2a-r),\quad \vec{H}=(m,m+1),\quad \vec{L} =(1,1).$$
	In particular, $ \vec k=(r,0,s-r) $. It follows that
	$$  \Psi=
		\begin{pmatrix}
			I_a&O\\
			J_a&O
		\end{pmatrix}
		+
		\begin{pmatrix}
			O_{r\times(s-r)}&I_r\\
			I_{s-r}&O_{(s-r)\times r}
		\end{pmatrix}
		\begin{pmatrix}
			O&I_a\\
			O&J_a
		\end{pmatrix}. $$
	Then $\bm{x}\Psi=0$ is equivalent to
	$$ x_i=-x_{s+1-i},\quad
	x_{i+r}=-x_{s+1-i+r}, \quad 1\le i\le a. $$
	Here indices are taken modulo $s$. These relations imply $ x_i=x_{i+2r} $\footnote{By the geometric interpretation of $\Psi$, the equation $\bm{x}\Psi=0$ implies that the values at the endpoints of each rainbow are opposite. Following two successive rainbow pairings gives this equation.}.
	Since $ \gcd(s,2r)=2 $, the entries of $x$ are constant on odd and even indices, respectively; and the rainbow pairing $x_i=-x_{s+1-i}$ shows that these two constants are opposite. Thus all solutions are of the form
	$$ k(1,-1,1,-1,\cdots,1,-1), \quad k\in\mathbb R. $$
	Therefore, $ \rk (\Psi)=s-1 $.
	Now let 
	$ \bm{h} = (m, \cdots, m, m+1, \cdots, m+1) $, where the number of $ m $ is $ r $, the number of $ m+1 $ is $2a-r$. Thus $ \bm{\delta}=(-1,1,-1,1,\ldots,-1,1) $
	is the unique element of $\{\pm1\}^s$ satisfying
	$$ \bm{\delta}\Psi=0,\quad \delta\cdot\bm{h} = 1 >0. $$
	Hence, by Theorem \ref{thm:(a,b,c,d) geometric}, $D(a,0,b,2a)$ is geometric.

	Finally, we have $\tau =\sum_{i=1}^{d} \delta(p_i)=0$. Since $\gcd(p,\tau)=1$, it follows that $p=1$. Thus $ \vec{\Delta}=(-1,1) $ by Corollary \ref{cor:delta=tau*h-l}. Consequently, $D(a,0,b,2a)$ specifies a knot in $S^3$.
\end{proof}

The following examples show that the two conditions in Theorem \ref{thm:(a,b,c,d) geometric} are independent of each other.

\begin{example}\label{eg:D(1,1,3,4)}
	Consider the quadruple $(1,1,3,4) \in \mathcal{N}$ with $n=6$ and $s=3    $.
	Note that $3>\gcd(6,4)$, by Theorem \ref{thm:Delta,h,k from dbar,n,s}, consider the continued fraction expression and the compact resolution
	$$\dfrac{n}{d}=\dfrac{6}{4}=[2,2],\quad \rsln{c}{n,d}=\{6,4,2,0\}, $$
	we obtain $\rmfc=1$, $ \vec{K}=(2,2) $ and $ \vec{H}=(1,2) $, i.e., $ \vec{k}=(1,1,1) $ and $ \vec{h}=(1,3,2) $.
	A direct calculation yields
	$$\Psi=\mtrx{p}{&1&0\\1&&\\1&&}+\mtrx{p}{&&1\\&1&\\1&&}\mtrx{p}{&&1\\&&1\\0&-1&}=\mtrx{p}{0&0&0\\1&0&1\\1&0&1}$$
	and $\rk(\Psi)=1<s-1=2$. Note that the solutions of $ \bm{\delta} \Psi = 0 $ are $ (x,y,-y), \ x,y \in \bbr $. Set $ {\bm h} = (1,3,2) $. 
	The unique solution $ \bm{\delta} \in\{\pm1\}^3 $ satisfying $ \bm{\delta} \cdot \bm{h} > 0 $ is $\bm{\delta} = (1,1,-1)$.
	In fact, the formal diagram $ D(1,1,3,4) $ has two components of $\bm{\beta} $.
\end{example}

\begin{example}\label{eg:D(1,3,3,7)}
	Consider the quadruple $(1,3,3,7) \in \mathcal{N} $. Let $n=8$ and $s=5$. In that $5>\gcd(8,7)$, the continued fraction expression and the compact resolution are
	$$\dfrac{n}{d}=\dfrac{8}{7}=[2,2,2,2,2,2,2],\quad \rsln{c}{n,d}=\{8,7,6,5,4,3,2,1,0\}. $$
	We obtain $\rmfc=3$, $ \vec{K}=(4,1) $ and $ \vec{H}=(1,4) $, i.e., $ \vec{k}=(4,0,1), \ \vec{h}=(1,5,4) $.
	It follows that
	\begin{align*}
		\Psi=&
		\mtrx{p}{&1&&&0\\&&1&&0\\&&&1&0\\1&&&&\\1&&&&}+
		\mtrx{p}{&1&&&\\&&1&&\\&&&1&\\&&&&1\\1&&&&}\mtrx{p}{&&&&1\\&&&&1\\0&-1&&&\\0&&-1&&\\0&&&-1&}\\
		=&\mtrx{p}{&1&&&1\\&-1&1&&\\&&-1&1&\\1&&&-1&\\1&&&&1}.
	\end{align*}
	A direct calculation gives $\rk(\Psi)=4=s-1$. As a consequence, the solutions of $ \bm{\delta} \Psi = 0 $ are $ k (1,1,1,1,-1), k \in \bbr $. Take $ {\bm h} = (1,1,1,1,4) $, both of $ {\bm\delta}_{\pm} := \pm(1,1,1,1,-1) $ satisfy $\bm{\delta}_{\pm} \cdot {\bm h} =0 $.
	For $\bm{\delta}_+$ we have $p=0$ and $\tau=4-3=1$. Thus
	$$ [\beta]=[\alpha]\ne0, $$
	although $\alpha\cdot\beta=0$.
	
\end{example}


\newpage

\section{Reconstructing diagrams from $(2,1)$-presentations}\label{sec:presentation2K}\hfill 

As described in Section \ref{sec:preliminaries}, a genus one Heegaard diagram for a $(1,1)$ knot $ K $ in a lens space $ L(p,q), \ (0\leq q<p) $, yields a (2,1)-presentation $ \pi $ of the fundamental group of the knot complement. The knot Floer homology $ \widehat{HFK}(L(p,q), K) $ can be computed directly from the presentation $ \pi $ using \cite[Algorithm 5.4]{HWY23}. 
This algorithm is based on the fact that some special bigons (\emph{primitive bigons}) are in one-to-one correspondence to some subwords (\emph{primitive disk words}) of the relator $ R(X,Y) $, and that the number of basepoints $ z $ and $ w$ contained in these bigons can be calculated inductively.

Although reconstructing the curve $\beta$ from such a $(2,1)$-presentation is not straightforward, the possibilities are highly restricted.
In this section, we will show that the normalized standard diagram is uniquely determined by its presentation, except in the isotropic case, where all possible diagrams can be enumerated. 

\subsection{Reconstruction of standard diagrams} \hfill

Suppose that $ \pi = \mff(\mathfrak{D}(a,b,c,d)) $ is a \emph{geometric (2,1)-presentation} induced by a standard (1,1) diagram $ \mfd(a,b,c,d) $. Throughout this section, we assume that $a>0$ and that the standard diagram is normalized, i.e., $b\leq c$.
\begin{equation}\label{eq:pre_hnf}
	\pre{ X, Y \,|\, R(X, Y) = X^{\nu_1} Y^{\epsilon_1} X^{\nu_2} Y^{\epsilon_2} \cdots X^{\nu_s} Y^{\epsilon_s}},
     \end{equation}
where $\nu_i\neq 0$ and $ \epsilon_i \in \{\pm 1\}$ for $ \ 1 \leq i \leq s $, and the relator $ R(X, Y) $ is cyclically reduced and contains no subword of the form $ XYX $ or $ \Xm \Ym \Xm $. We assume $ R(X,Y) $ is non-empty. Let
$$ n =  \sum_{i=1}^s |\nu_i|, \quad p = \sum_{i=1}^s \nu_i > 0. $$
As shown in Figure \ref{fig:HNF}, the parameters $ a, b$ and $ c $ count the bottom (resp. top) rainbows, slash lines, and vertical lines of the standard diagram, respectively. These arcs correspond bijectively to the three types of subwords $ (X Y \Xm)^{\pm}$, $(X \Ym X)^{\pm}$ and $(X^2)^{\pm}$ respectively. Hence, the parameters $a$, $b$, and $c$ can be determined directly from the relator $R(X,Y)$. Specifically,
\begin{equation}\label{eq:abc'}
	\begin{aligned}
		a & = \# \{ (X Y \Xm)^{\pm} \subseteq R(X,Y)\}, \\
		b & = \# \{ (X \Ym X)^{\pm} \subseteq R(X,Y)\}, \\
		c & = \# \{ (X^2)^{\pm} \subseteq R(X,Y)\}.
	\end{aligned}
\end{equation}
They satisfy $ 2a+b = s$ and $2a+b+c = n $.
It remains to determine the twist parameter $d$. Although $ d $ cannot be read directly from the relator $R(X,Y)$, we may instead recover the parameters $\vec{h}$ and $ \vec{k} $. The values $|\nu_i|$ in $ R(X,Y) $ give the lengths of the corresponding orbits and thereby constrain the height parameters $\vec{h}$.
The key point is to determine the set of intersection points and its partition $S=S_1\sqcup S_2\sqcup S_3 $ from the relator $R(X,Y)$.


Let $ \mfd (a,b,c,d) $ be a standard diagram and $ S=\{p_i\,|\,1\leq i\leq s\} $ be the subset of intersection points defined in \eqref{eq:S}, as illustrated in Figure \ref{fig:D_v and D_t}. We associate subwords of $ R(X,Y) $ with points or arcs in the diagram. 
Specifically, each $X$-letter ($X$ or $ \Xm $) in $ R(X,Y)$ corresponds to an intersection point of the curves $\alpha$ and $\beta$.
Label the $X$-letters in $R(X,Y)$ from $1$ to $n$, and denote the point corresponding to the $j$-th $X$-letter by $p(X_j)$. 
If there is no $Y$-letter between $X_j$ and $X_{j+1}$, then the intervening segment of $\beta$ consists of a vertical arc in the subdiagram $D_v$ and an arc in $D_t$. Hence $p(X_j)$ and $p(X_{j+1})$ belong to the same orbit. 
Therefore, each subword $X^{\nu_i}$ in \eqref{eq:pre_hnf} is in one-to-one correspondence to an orbit $\mathcal{O}_\psi(p_j)$ for some $p_j\in S$, alternatively, in one-to-one correspondence to $p_j\in S$. We write $\mathcal{O}_\psi(X^{\nu_i})$ for the orbit $\mathcal{O}_\psi(p_j)$ corresponding to $X^{\nu_i}$. 
As a consequence, we can identify the set $ S $ with the following set of subwords of $ R(X,Y) $:
$$  \{ Y^{\epsilon_s} X^{\nu_1} Y^{\epsilon_1},~Y^{\epsilon_1} X^{\nu_2} Y^{\epsilon_2},~\cdots,~Y^{\epsilon_{s-1}} X^{\nu_s} Y^{\epsilon_s}\}. $$
Repeated occurrences are distinguished by their indices. To determine the partition, we sometimes use the following longer subwords, using only the adjacent $X^{\pm1}$ on either side in a five-letter pattern.
$$ \{ X^{\nu_s} Y^{\epsilon_s} X^{\nu_1} Y^{\epsilon_1} X^{\nu_2},~X^{\nu_1} Y^{\epsilon_1} X^{\nu_2} Y^{\epsilon_2} X^{\nu_3},~\cdots,~X^{\nu_{s-1}} Y^{\epsilon_{s-1}} X^{\nu_s} Y^{\epsilon_s} X^{\nu_1}\}. $$
It remains to determine the partition $S=S_1\sqcup S_2\sqcup S_3 $. To this end, we consider the height parameter $ \vec{h} $.
Notice that the length of the orbit $\mathcal{O}_\psi(X^{\nu_i})$ is exactly $|\nu_i|$, that is,
$$\#\mathcal{O}_\psi(X^{\nu_i})=|\nu_i|, \ 1\leq i\leq s.$$
Since every orbit has one of the heights $ h_1,h_2,h_3 $, we have
$ \{|\nu_i| \,|\, 1\le i\le s\} \subseteq \{h_1,h_2,h_3\} $. In particular, the set $ \{|\nu_i| \,|\, 1\le i\le s\} $ contains at most three distinct values.

In Section \ref{subsec:isotropicdiagram}, we discussed the special properties of the parameters of isotropic diagrams.
By Corollary \ref{lemma:isotropic}, when $ b \leq c $, a standard diagram is isotropic if and only if $|\nu_i|$ has the same value for all $ 1\leq i\leq s $.
Such a diagram specifies a knot in $ L(p,q) $, where $ p=h_1$ and $ q = \tau =\frac{d}{s}$. Its parameters are 
$$\vec{H}=(p,0),\quad\vec{L}=(\dfrac{d}{s},0),\quad\vec{K}=(s,0),\quad\vec{\Delta}=(1,0), $$
with $s=\gcd(n,d)$. In general, the twist parameter $d$ is not uniquely determined by the presentation. Nevertheless, all possible diagrams can be enumerated, as stated in the following theorem.
\begin{thm}\label{thm:alldiagramwhenK_3=0}
	Suppose that $ \pi = \mff (\mfd(a,b,c,d)) $ is a normalized $(2,1)$-presentation of the form \eqref{eq:pre_hnf}.
	The diagram is isotropic if and only if $ |\nu_i| = p \geq 2$ for $1\leq i\leq s$. In this case, the integers $a,b,c$ can be recovered from $R(X,Y)$ using Equation \eqref{eq:abc'}, and the set of normalized standard (1,1) diagrams inducing the presentation $ \pi $ is
	\begin{equation}\label{set:samepre}
		\mff^{-1}(\pi) = \{ \mfd(a,b,c, sq) \,|\, \gcd (p,q) =1, \ 0 < q < p \}.
	\end{equation}
	Each diagram $\mfd(a,b,c, sq)$ specifies a knot in $ L(p, q) $.
\end{thm}
\begin{proof}
	Suppose that $ \mfd(a,b,c,d) $ is a standard (1,1) diagram with $b\le c$ whose induced presentation has the form \eqref{eq:pre_hnf}.
	By Corollary \ref{lemma:isotropic}, the condition $ |\nu_i| = p \geq 2$ for $1\leq i\leq s$ is equivalent to $K_3=0$. 
	By Theorem \ref{thm:tau for K_3=0} and Corollary \ref{cor:s=gcd(n,d)}, the diagram specifies a knot in $ L(p, \tau) $, where $ \tau $ is the period parameter, and $ s=\gcd(n,d) =\frac{d}{\tau}, \ n=2a+b+c$. Thus $ \mathfrak{D}(a,b,c,d) $ belongs to the set on the right-hand side of \eqref{set:samepre}.
	
	Write $d=sq$ and let $ \mfd (a,b,c,sq') $ be any other element on the right-hand side of \eqref{set:samepre}. 
	Since
	$$ \gcd(sq, n) = s \gcd(q, p) = s = \gcd(sq', n), $$
	the two diagrams have the same parameters $ \vec{K} $ and $ \vec{H} $ by Theorem \ref{thm:Delta,h,k from dbar,n,s}, and hence the same matrix $\Psi$ by definition. The criterion in Theorem \ref{thm:(a,b,c,d) geometric} therefore implies that they are either both geometric or both non-geometric. Since one of them is geometric by assumption, every diagram in \eqref{set:samepre} is geometric.
	
	We next show that these diagrams induce the same relator. By the definitions of $ \vec{K} $ and $ \vec{H} $, each point $q_i \in S'$, $ 1\leq i\leq s$, in $ \mfd (a,b,c,sq)$ is connected through $p-1$ vertical lines to the point
	$$ T^{p-1}\circ\psi_d(q_i)=p_{i+pd}. $$
	Similarly, in $\mfd (a,b,c,sq') $, $q_i$ is connected to $p_{i+pd'}$, where $ d'=sq' $.
	Since
	$$ pd-pd' = ps(q-q') = n(q-q') \equiv 0 \pmod{n}, $$
	both endpoints coincide with the point $p_i$ in $ {T}^2 $, although the paths may pass through different intermediate points. Thus, in both diagrams, each $q_i$ is connected to the same $p_i$ through $p-1$ vertical lines. Since the connections determined by the slash lines and rainbows are also identical, the resulting relators coincide.
\end{proof}

The set \eqref{set:samepre} contains exactly one element when $ p = 2 $. In general, the diagrams in \eqref{set:samepre} have the different period parameters and may specify different knots in different spaces. For example, $\mathfrak{D}(1,1,12,3)$ specifies a knot in $L(5,1)$, while $\mathfrak{D}(1,1,12,6)$ specifies a knot in $L(5,2)$. Both diagrams yield the same relator $R(X,Y)=X^5\Ym X^5Y\Xm^5Y$. Nevertheless, all diagrams can be enumerated since \eqref{set:samepre} is a finite set.

We now consider the case $ K_3 > 0 $, in which $ \{|\nu_i| \,|\,1\leq i\leq s\} $ contains two or three distinct values.

\begin{lemma}\label{lemma:S1,3}
	Suppose $ \pi $ is a normalized geometric $(2,1)$-presentation of the form \eqref{eq:pre_hnf}.
	\begin{enumerate}
		\item There is no subword in $S_1$ of the form $ (YX^{h_1}Y)^{\pm} $.
		\item If $ S_3 $ contains no subword of the form $ (YX^{h_3}Y)^{\pm} $, then every arc in $ S_1 $ is of the form $ (\Ym X^{h_1}\Ym)^{\pm} $.
	\end{enumerate}
\end{lemma}
\begin{proof}
	Suppose $ S_1 $ contains a subword of the form $ (YX^{h_1}Y)^{\pm} $. It corresponds to an arc from a point $p_i\in S$ to $q_j\in S'$, where $p_i$ is the right endpoint of a bottom rainbow and the point $q_j$ is the left endpoint of a top rainbow. Note that $q_j = \psi_s(p_i)=q_{i+K_3} $, we have
	$$a+b<i=j-K_3 \leq a-K_3,$$
	a contradiction to $ b, K_3 \geq 0 $.
	
	Suppose that $ S_3 $ contains no subword of the form $ (YX^{h_3}Y)^{\pm} $. Consider $\psi_s(p_{K_1+1})=q_1$. Since $q_1$ is the left endpoint of a top rainbow, the assumption implies that $p_{K_1+1}$ cannot be the right endpoint of a bottom rainbow. Hence
	$$K_1+1\leq a+b, \quad \text{i.e.,} \quad a+ 1\leq k_3.$$
	It follows that $q_{a}\in S_3'$, which is also the left endpoint of a top rainbow. Since $\psi_s(p_{K_1+a})=q_a$, the point $p_{K_1+a}$ cannot be the right endpoint of a bottom rainbow. Therefore,
	$$ K_1+a\leq a+b. $$
	In particular, $ k_1\leq K_1\leq b $. This means that every point $p_i\in S_1$ is the bottom endpoint of a slash line and every $q_j\in S_1'$ is the top endpoint of another one, that is, all subwords in $ S_1 $ are of the form $ (\Ym X^{h_1} \Ym)^{\pm} $.
\end{proof}

Using the subword types identified in Lemma \ref{lemma:S1,3}, we can determine the partition $S=S_1\sqcup S_2\sqcup S_3$, as follows.

\begin{cor}\label{lm:X^nu_i belongs when h_2>0}
	Let $ \pi $ be a normalized geometric $(2,1)$-presentation of the form
	\eqref{eq:pre_hnf}.
	Then the height parameter $h_2$ can be determined as follows:
	\begin{itemize}
		\item If $\{|\nu_i| \,|\,1\leq i\leq s\} $ has three distinct elements $ u < v < w $, then $ h_2 = w$.
		\item If $ \{|\nu_i|\,|\,1\leq i\leq s\}$ has two different elements $ u < v $ with $ 2 < v $, then $ k_2 = 0 $, and we set $ h_2 =u+v$.
	\end{itemize}
	In both cases, the sets $ S_i $ for $ i=1,2,3 $ can be determined as follows:
	\begin{enumerate}
		\item $ S_2 = \{ Y^{\epsilon_{i-1}}X^{\nu_i}Y^{\epsilon_i} \,|\, |\nu_i| = h_2 \} $.
		
		\item If $ R(X,Y) $ contains a subword of the form $ (Y X^l Y)^{\pm}$, where $ 0 < l < h_2 $, then $ h_3 = l $ and
		$$ S_3 = \{ Y^{\epsilon_{i-1}}X^{\nu_i}Y^{\epsilon_i} \,|\, |\nu_i| = l \}. $$
		Otherwise, $ R(X,Y) $ must contain a subword of the form $ (\Ym X^{l'} Y)^{\pm}$, where $ 0 < l' < h_2 $. In this case, $ h_3 = l' $ and
		$$ S_3 = \{ Y^{\epsilon_{i-1}}X^{\nu_i}Y^{\epsilon_i} \,|\, |\nu_i| = l' \}. $$
		
		\item The remaining set is $ S_1 = S - (S_3 \sqcup S_2) $, and $ h_1 = |\nu_i| $ for any subword $ Y^{\epsilon_{i-1}}X^{\nu_i}Y^{\epsilon_i} $ in $ S_1 $.
	\end{enumerate}
\end{cor}
\begin{proof}
	Note that $h_1 \ne h_3$ in both cases. Both $ h_2 $ and $ S_2 $ can be determined as stated since $ h_2 = h_1+h_3 $.
	
	By requiring $ l, l'< h_2 $, the corresponding subwords $ (Y X^l Y)^{\pm} $ and $ (\Ym X^{l'} Y)^{\pm} $ belong to $S_1$ or $S_3$.
	If a subword of the form $ (Y X^l Y)^{\pm} $ exists, then it belongs to $ S_3 $ by Lemma \ref{lemma:S1,3}.
	Otherwise, note that the arc containing $p_s$ corresponds to a subword of the form  $ (Y^{\epsilon_i} X^{l'} Y)^{\pm}, \ (l'> 0)$, which must therefore be of the form $ (\overline YX^{l'}Y)^\pm $.
	By Lemma \ref{lemma:S1,3}, $S_1$ contains no such subword in this case. Hence, $ h_3 $ can be determined as claimed in both cases.
\end{proof}

\begin{remark}
	When determining $S_3$, subwords of the forms $(YX^lY)^\pm$ and $(\Ym X^{l'} Y)^\pm $ may occur simultaneously. In this case, one should check for $(YX^lY)^\pm$ first.
\end{remark}

When $\{|\nu_i|\,|\, 1\leq i\leq s\}=\{1,2\}$, the situation is more complicated because $h_1 $ may equal $ h_3$. Nevertheless, the sets $S_i$, for $i=1,2,3$, can still be distinguished by considering longer subwords, as follows.

\begin{lemma}\label{lm:X^nu_i belongs when h_1=h_3}
	Let $ \pi $ be a normalized geometric $(2,1)$-presentation of the form \eqref{eq:pre_hnf} with $\{|\nu_i| \,|\, 1\leq i\leq s\}=\{1,2\}$. 
	\begin{enumerate}
		\item If $ R(X, Y)$ contains subwords of both forms $ (YXY)^{\pm} $ and $ (YX^2Y)^{\pm} $, then $ \vec{h} = (1,2,1) $, and
		$$ S_2 = \{ Y^{\epsilon_{i-1}}X^{\nu_i}Y^{\epsilon_i} \,|\, |\nu_i| = 2 \}, \quad S_3 = \{ Y^{\epsilon_{i-1}}X^{\nu_i}Y^{\epsilon_i} \text{ of the form } (YXY)^{\pm} \}. $$
		The remaining set is $ S_1 = S - (S_2 \sqcup S_3) $.
		
		\item If only $ (YXY)^{\pm} $ occurs in $ R(X, Y)$, then $ h_3 = 1 $, and
		$$ S_3 = \{ X^{\nu_{i-1}}Y^{\epsilon_{i-1}}X^{\nu_i}Y^{\epsilon_i} X^{\nu_{i+1}} \text{ of the form } (\Xm YXY\Xm)^{\pm},\text{ or } (\Xm\Ym XY\Xm)^{\pm},\text{ or } (\Xm YX\Ym\Xm)^{\pm} \}. $$
		Let $ \tilde{S} = \{ X^{\nu_{i-1}}Y^{\epsilon_{i-1}}X^{\nu_i}Y^{\epsilon_i} X^{\nu_{i+1}} \,|\, |\nu_i| = 1 \} $.
		\begin{enumerate}
			\item If $ S_3 = \tilde{S} $, then $ \vec{h} = (2,3,1) $ and $ k_2 = 0 $, 
			$$ S_1 = \{ Y^{\epsilon_{i-1}}X^{\nu_i}Y^{\epsilon_i} \,|\, |\nu_i| = 2 \}. $$
			\item Otherwise, $ S_1 = \tilde{S} - S_3 $. In this case, $ \vec{h} = (1,2,1) $,
			$$ S_2 = \{ Y^{\epsilon_{i-1}}X^{\nu_i}Y^{\epsilon_i} \,|\, |\nu_i| = 2 \}. $$
		\end{enumerate}
		
		\item If only $ (YX^2Y)^{\pm} $ occurs in $ R(X, Y)$, then $ k_2 = 0 $ and $ \vec{h} = (1,3,2) $,
		$$ S_1 = \{ Y^{\epsilon_{i-1}}X^{\nu_i}Y^{\epsilon_i} \,|\, |\nu_i| = 1 \}, \quad S_3 = \{ Y^{\epsilon_{i-1}}X^{\nu_i}Y^{\epsilon_i} \,|\, |\nu_i| = 2 \}. $$
		
		\item If neither $ (YXY)^{\pm} $ nor $ (YX^2Y)^{\pm} $ occurs, then $ k_2= 0 $, and $ R(X,Y) $ contains a subword of the form $ (\Ym X^l Y)^{\pm} $ for some $ l\in \{1,2\}$. In this case, $ h_3 = l $ and
		$$ S_3 = \{ Y^{\epsilon_{i-1}}X^{\nu_i}Y^{\epsilon_i} \,|\, |\nu_i| = l \}. $$
	\end{enumerate}
\end{lemma}
\begin{proof}\hfill
	\begin{enumerate}
		\item By Lemma \ref{lemma:S1,3}, neither $ (YXY)^{\pm} $ nor $ (YX^2Y)^{\pm} $ can occur in $S_1$. Since $S_3$ has constant height, $S_2$ is nonempty. Hence $\vec h=(1,2,1)$, and the two types belong to $S_3$ and $S_2$, respectively.
		Moreover, from the diagram, there exists a point $p_i\in S_2$ and $q_{i+K_3-K_1}=\psi_s(p_i)$ such that
		$$\begin{cases}
			a+b<i\leq K_1,\\
			k_3<i+K_3-K_1\leq a.
		  \end{cases} $$
		These inequalities imply $ k_3<a $. Consequently, every $q_i\in S_3'$ is the left endpoint of a top rainbow, and every $p_i\in S_3$ is the right endpoint of a bottom rainbow.
		Hence all subwords in $ S_3 $ are of the form $ (YXY)^{\pm} $.
		
		\item If $ (YXY)^{\pm} $ occurs but $ (YX^2Y)^{\pm} $ does not, then $ h_3 = 1 $. Moreover, from the diagram, there exists a point $p_i\in S_3$ such that
		$$\begin{cases}
			i>a+b,\\
			i-K_1 \leq a.
		  \end{cases}$$
		It follows that $K_1>b$ and $k_3<2a$. Thus every arc in $S_3$ has both endpoints on rainbows. For each $p_i\in S_3$, either $ i>a+b$ or
		$$ i-K_1\le a+b-K_1<a. $$
		Hence every occurrence in $S_3$ has one of the following three forms
		$$ (\Xm YXY\Xm)^{\pm}, \quad (\Xm\Ym XY\Xm)^{\pm}, \quad (\Xm YX\Ym\Xm)^{\pm}. $$
		It remains to show that arcs of these forms cannot belong to $S_1$. Such an overlap is possible only when $ h_1 = 1 $ and $ S_2 \neq \varnothing$.
		If $ S_1 $ contains such a subword, then there exists a point $p_i\in S_1$ with $q_{i+K_3}=\psi_s(p_i)\in S_1'$ such that either $p_i$ is the right endpoint of a bottom rainbow or $q_{i+K_3}$ is the left endpoint of a top one. Thus
		$$\begin{cases}
			i>a+b,\\
			i+K_3\leq 2a.
		  \end{cases}
			\quad \text{or} \quad
		\begin{cases}
			i>b,\\
			i+K_3\leq a.
		\end{cases}$$
		Both cases imply $K_3<a$. On the other hand, since $S_2\ne\varnothing$, we have $ p_{K_1}\in S_2 $. Moreover,
		$$ K_1=s-k_3>a+b, \quad  \psi_s(p_{K_1})=q_{K_3}. $$
		This gives a subword of the form $ (YX^2Y)^\pm $, contradicting our assumption.
		Therefore,
		\begin{align*}
			S_3 = \{& X^{\nu_{i-1}}Y^{\epsilon_{i-1}}X^{\nu_i}Y^{\epsilon_i} X^{\nu_{i+1}} \text{ of the form }\\ & (\Xm YXY\Xm)^{\pm}, (\Xm\Ym XY\Xm)^{\pm}\text{ or } (\Xm YX\Ym\Xm)^{\pm} \}.
		\end{align*}
		
		\item[(3) \& (4)] When $R(X,Y)$ contains no subword of the form $ (YXY)^{\pm} $, we claim that $ S_2 = \varnothing $. Consequently, $ S_3$ can be determined as in Corollary \ref{lm:X^nu_i belongs when h_2>0}.
		
		Suppose that $S_2\ne\varnothing$, then $ \vec{h} = (1,2,1) $ and $k_2=c$. Consider $q_{k_3}=\psi_s(p_s)\in S_3'$, where $p_s$ is the right endpoint of a bottom rainbow. Since $R(X,Y)$ contains no subword of the form $ (YXY)^{\pm} $, the point $q_{k_3}$ cannot be the left endpoint of a top rainbow. Thus $k_3>a$. Consider $q_{a}=\psi_s(p_{a+K_1})\in S_3'$. By the same argument, we can obtain $a+K_1 \leq a+b $. It follows that $ K_1 \leq b \leq c= k_2 < K_1 $, a contradiction.
	\end{enumerate}
\end{proof}

Corollary \ref{lm:X^nu_i belongs when h_2>0} and Lemma \ref{lm:X^nu_i belongs when h_1=h_3} allow us to compute the parameters of the underlying standard diagram directly from a normalized geometric presentation when $K_1,K_3>0$. The twist parameter $d$ can then be determined from the relations among these parameters. In summary, we have
the following theorem.

\begin{thm}\label{thm:d from relator}
	Let $ \pi = \mff (\mfd(a,b,c,d)) $ be a normalized $(2,1)$-presentation of the form
	$$ \pre{ X, Y \,|\, R(X, Y) = X^{\nu_1} Y^{\epsilon_1} X^{\nu_2} Y^{\epsilon_2} \cdots X^{\nu_s} Y^{\epsilon_s} }. $$
	Suppose $a > 0 $ and the diagram $\mathfrak{D}(a,b,c,d) $ specifies a knot in the lens space $ L(p,q)$.
	\begin{enumerate}
		\item If $ \# \{|\nu_i|\,|\, 1\leq i\leq s\}= 1 $, i.e., $\pi$ is isotropic, then $ p = |\nu_i|$ for all $ 1 \leq i \leq s $, and the parameters $a,b,c$ can be obtained from $R(X,Y)$. Moreover, every diagram in the set
		$$ \{ \mfd(a,b,c, sq') \,|\, \gcd (p,q') =1, \ 0 < q' < p \} $$
		is a standard diagram that specifies a knot in $ L(p, q') $ and induces the presentation $\pi$. 
		
		\item Otherwise, the underlying geometric quadruple $(a,b,c,d)$ and the integers $p, q$ can be computed directly from the relator $R(X,Y)$.
	\end{enumerate}
\end{thm}
\begin{proof}
	The first assertion follows directly from Theorem \ref{thm:alldiagramwhenK_3=0}. For the second assertion, the parameters $a,b,c$ are given by Equation \eqref{eq:abc'}. 
	By Corollary \ref{lm:X^nu_i belongs when h_2>0} and Lemma \ref{lm:X^nu_i belongs when h_1=h_3}, we can figure out the partition $S=S_1\sqcup S_2\sqcup S_3 $, together with the parameters $\vec{h}$ and $\vec{k}$. The sign parameters $\vec{\delta}$ are then given by
	$$ \delta_j =\sum_{ Y^{\epsilon_{i-1}}X^{\nu_i}Y^{\epsilon_i} \in S_j} \sgn(\nu_i) = \sum_{ X^{\nu_{i-1}}Y^{\epsilon_{i-1}}X^{\nu_i}Y^{\epsilon_i} X^{\nu_{i+1}} \in S_j} \sgn(\nu_i), \ j = 1,2,3. $$
	By Lemma \ref{lm:l from h}, the length parameters $\vec{l}$ can be derived from $\vec{h}$. Therefore, the twist parameter $ d $ and the period parameter $ \tau $ are obtained by 
	$$d=l_1K_1+l_3K_3,\quad \tau=l_1\Delta_1+l_3\Delta_3.$$
	Finally, $ p = \sum\limits_{i=1}^s \nu_i $ and $ q \equiv \tau \pmod{p} $ determine the lens space which this knot lies in, where $ 0 \leq q < p$.
\end{proof}

\begin{remark}
	When $p=1$, i.e., for knots in $S^3$, Proposition \ref{prop:d,dj from k h delta} provides a direct approach for computing the universal twist parameter $\tilde{d}$, from which $d$ and $\tau$ follow. This method may fail when $p\ne 1$, since the congruence equation in Proposition \ref{prop:d,dj from k h delta} may have multiple solutions, see Example \ref{eg:D(2,0,6,9)}.
\end{remark}

\subsection{Candidate formal diagrams for admissible presentations} \hfill

The reconstruction procedure in the proof of Theorem \ref{thm:d from relator} relies mainly on the existence of certain subwords of $ R(X,Y)$. Thus, we may apply the same procedure to a presentation of the form \eqref{eq:pre_hnf} without assuming a priori that it is geometric.

For a normalized non-isotropic geometric presentation with $a>0$, both signs occur among the $\nu_i$ by Equation \eqref{eq:abc'}. Moreover, since $S_1$ and $S_3$ are nonempty, both $h_1$ and $h_3$ occur among the $|\nu_i|$, and the only possible additional value is $h_2=h_1+h_3$. By Corollary \ref{cor:l}, we have $ l_1h_3-l_3h_1=1$. Consequently,
$$ \gcd(|\nu_1|,\ldots,|\nu_s|)
=\gcd(h_1,h_3)=1. $$
We summarize these necessary conditions, together with those obtained in Corollary \ref{lm:X^nu_i belongs when h_2>0} and Lemma \ref{lm:X^nu_i belongs when h_1=h_3}, in the following definition.

\begin{mydef}\label{def:admissible}
	A $(2,1)$-presentation $\pi$ is called \emph{admissible} if it has a representative of the form
	$$ \pre{X,Y\,|\,R(X,Y)=X^{\nu_1}Y^{\epsilon_1}X^{\nu_2}Y^{\epsilon_2}\cdots X^{\nu_s}Y^{\epsilon_s}} $$
	satisfying the following conditions:
	\begin{enumerate}
		\item $\nu_i\neq 0$, $\epsilon_{i}\in\{\pm 1\}$ for $1\leq i\leq s$ and $\displaystyle{\sum_{i=1}^s\nu_i=p>0}$. Both signs occur among the $\nu_i$.
		
		\item\label{con:coprime} $\gcd(|\nu_1|,\ldots,|\nu_s|)=1$.
		
		\item $R(X,Y)$ has no subword of the form $(XYX)^\pm$.
		
		\item $\#\{(X \Ym X)^\pm\subseteq R(X,Y)\}\leq\#\{(X^2)^\pm\subseteq R(X,Y)\}$.
		
		\item The set $\{|\nu_i|\,|\,1\leq i\leq s\}$ has two or three distinct elements. If it has three distinct elements $ u < v < w $, then $ w = u + v $. (Lemma \ref{lemma:khdelta})
		\begin{enumerate}
			\item If $ \max \{|\nu_i|\,|\,1\leq i\leq s\} > 2 $, let $u<v$ be the two smallest distinct values of $|\nu_i|$. Then $R(X,Y)$ contains a subword of the form $(YX^lY)^\pm $ or $ (\Ym X^lY)^\pm$ for some $0 < l < u+v $. (Corollary \ref{lm:X^nu_i belongs when h_2>0})
			
			\item If $\{|\nu_i|\,|\,1\leq i\leq s\}=\{1,2\}$ and $R(X,Y)$ contains neither $(YXY)^\pm $ nor $ (YX^2Y)^\pm$, then exactly one of the two subword types $(\Ym XY)^\pm, \ (\Ym X^2Y)^\pm$ occurs in $R(X,Y)$. (Lemma \ref{lm:X^nu_i belongs when h_1=h_3}) 
		\end{enumerate}	
		
		\item\label{con:test} The rules in Corollary \ref{lm:X^nu_i belongs when h_2>0} and Lemma \ref{lm:X^nu_i belongs when h_1=h_3}, as applicable, uniquely determine a partition
		$ S=S_1\sqcup S_2\sqcup S_3$ and a height parameter $ \vec h=(h_1,h_2,h_3) $ satisfying
		$$ S_1\ne\varnothing,\quad S_3\ne\varnothing,\quad h_2=h_1+h_3, $$
		and $ |\nu_i|=h_j $ whenever $ 
		Y^{\epsilon_{i-1}}X^{\nu_i}Y^{\epsilon_i}\in S_j, \ j=1,2,3 $.
	\end{enumerate}
\end{mydef}

We now show that the parameters obtained from an admissible presentation indeed determine a unique formal diagram. Note that the condition \eqref{con:test} cannot be omitted, see Example \ref{eg:test}.

\begin{prop}\label{prop:test}
	Every admissible $(2,1)$-presentation $\pi$ determines a unique formal diagram $\mathfrak D(a,b,c,d)$ with the parameters $a,b,c$ given by \eqref{eq:abc'} and the bunch and height parameters $\vec k,\vec h$ prescribed by condition \eqref{con:test} of Definition \ref{def:admissible}.
\end{prop}

\begin{proof}
	In the cyclic sequence of the exponents $\nu_i $, there are equally many sign changes from positive to negative and from negative to positive. By condition (3), the remaining adjacencies contribute to $ b $ in Equation \eqref{eq:abc'}. Hence
	$$ s=2a+b,\quad c=\sum_{i=1}^{s}(|\nu_i|-1)=n-s. $$
	Set $k_j=|S_j|$ for $j=1,2,3$, $K_1=k_1+k_2$ and $K_3=k_2+k_3$. By conditions \eqref{con:coprime} and \eqref{con:test}, we have
	$$ n=h_1K_1+h_3K_3,\quad \gcd(h_1,h_3)=1. $$
	Choose the unique integers $l_1,l_3$ satisfying
	$$ l_1h_3-l_3h_1=1,\quad 0<l_1\le h_1,\quad 0\le l_3<h_3. $$
	Set $d=l_1K_1+l_3K_3$. Then $0<d<n$ and
	$$ \gcd(n,d)=\gcd(K_1,K_3)<s. $$
	Moreover, 
	$$ h_1d=l_1n-K_3,\quad h_3d=l_3n+K_1. $$
	Since $h_2=h_1+h_3$, it follows that
	$$ \left\{
	\begin{aligned}
		i-h_1d &\equiv i+K_3\pmod n,   &&1\le i\le k_1,\\
		i-h_2d &\equiv i+K_3-K_1\pmod n, &&k_1<i\le K_1,\\
		i-h_3d &\equiv i-K_1\pmod n,   &&K_1<i\le s.
	\end{aligned} \right.  $$
	Each index on the right-hand side belongs to $\{1,\ldots,s\}$. Thus $h(p_i)\le h_j$ on the corresponding interval. On the other hand, by Section \ref{subsec:paraformal},
	$$ \sum_{i=1}^{s}h(p_i)=n=\vec k\cdot\vec h. $$ 
	Hence equality holds for every $i$. In particular,
	$$ \psi_s(p_1)=q_{1+K_3},\quad \psi_s(p_s)=q_{s-K_1}. $$
	Therefore, $\mathfrak D(a,b,c,d)$ has the prescribed bunch and height parameters.

	Finally, by Equations \eqref{eq:first equation for d} and \eqref{eq:second equation for d}, any other twist parameter $d'$ giving the same parameters satisfies
	$$ h_1(d'-d)\equiv h_3(d'-d)\equiv0\pmod n. $$
	Since $\gcd(h_1,h_3)=1$, we obtain $d'=d$.
\end{proof}

We call the formal diagram determined by Proposition \ref{prop:test} the \emph{candidate formal diagram} associated with $\pi$. However, even if the candidate formal diagram is standard, it may fail to induce $\pi$ (see Example \ref{eg:Y2Ym}). In the following sections, we provide an algebraic criterion for determining whether $\pi$ is geometric.

We conclude this section with several examples.

\subsection{Examples}
\begin{example}
	The fundamental group of the complement of the knot $ 5_2 $ in $ S^3 $ admits the following presentation:
	$$\pi = \langle X,Y\,|\,X_1\Ym\Xm_2\Ym X^2_{3,4}\Ym \Xm_5\Ym X_6Y \Xm_7 Y \rangle. $$
	The parameters $a=3$, $b=0 $, $c=1$ and $ n = 7 $ follow directly from Equation \eqref{eq:abc'}. Note that $\{|\nu_i| \,|\, 1\leq i\leq s\}=\{1,2\}$, and $ R(X,Y) $ contains a subword $ \Ym \Xm_2 \Ym $ but none of the form $ (YX^2Y)^{\pm} $, which is the second case in Lemma \ref{lm:X^nu_i belongs when h_1=h_3}. Thus we have $ \vec{h} = (1,2,1) $ and 
	$$ S_2 = \{ \Xm_2\Ym X^2_{3,4}\Ym \Xm_5 \}, \quad S_3 = \{ \Xm_7 Y X_1\Ym\Xm_2,\ X_1\Ym\Xm_2\Ym X_3, \ X_4\Ym \Xm_5\Ym X_6,\ \Xm_5\Ym X_6Y \Xm_7 \}. $$ 
	The remaining subword $ X_6Y \Xm_7 Y X_1 $ constitutes $ S_1 $. Therefore,
	$$ (h_1, h_2, h_3) = (1, 2, 1), \quad (k_1, k_2, k_3) = (1, 1, 4), \quad (\delta_1, \delta_2, \delta_3) = (-1, 1, 0). $$
	By Proposition \ref{prop:d,dj from k h delta}, we have
	$$d \equiv \mtrx{v}{K_1&K_3\\ \Delta_1&\Delta_3}\equiv\mtrx{v}{2&5\\0&1}\equiv 2 \pmod{7}.$$
	A direct check shows that $\mff (\mfd(3,0,1,2)) = \pi $.
\end{example}

\begin{example}\label{eg:Y2Ym}
	As shown in Example \ref{eg:D(4,0,17,9)}, the standard diagram $ \mfd (4,0,17,9) $ for the
	knot $ D_+(T_{2,3},6)$ in $ S^3 $ induces the following geometric presentation (see \cite[Example 4.5]{HWY23}):
	$$ \langle X, Y \,|\, X^5 \Ym \Xm^3 Y X^3 Y \Xm^3 \Ym X^2 \Ym \Xm^3 Y X^3 Y \Xm^3 \Ym \rangle. $$
	From the presentation, the following parameters can be found:
	$$ a = 4, \quad b = 0, \quad c = 17, \quad n = 25. $$
	Since $ \{|\nu_i|\}$ has three distinct values, we have $ h_2 = \max\{ |\nu_i|\} = 5 $ and $\{h_1,h_3\}=\{2,3\}$. Notice that there is a subword $ YX^3Y $, Corollary \ref{lm:X^nu_i belongs when h_2>0} gives $h_3=3$ and $h_1=2$. Thus,
	$$ (h_1, h_2, h_3) = (2, 5, 3). $$
	The partition $S=S_1\sqcup S_2\sqcup S_3 $ is then determined, yielding $ \vec{k} = (1, 1, 6) $ and $ \vec{\delta} = (1, 1, -2)$. Hence,
	$$ d \equiv \mtrx{v}{K_1&K_3\\\Delta_1&\Delta_3} \equiv\mtrx{v}{2&7\\2&-1} \equiv 9 \pmod{25}, $$
	This agrees with the given diagram $ \mfd (4, 0, 17, 9) $. 
	
	Following \cite[Example 6.6]{HWY23}, applying the transformation $Y\mapsto XY$ yields another presentation of $ \pi_1(S^3 \setminus D_+(T_{2,3},6) ) $:
	\begin{equation}\label{eq:pre_knotD6_bad}
		\langle X, Y \,|\, R(X,Y) = X^4 \Ym \Xm^{3} Y X^4 Y \Xm^{3} \Ym X \Ym \Xm^{3} Y X^4 Y \Xm^{3} \Ym \rangle,
	\end{equation}
	This presentation is admissible but is not induced by a standard (1,1) diagram. To see this, the reconstruction procedure in Theorem \ref{thm:d from relator} yields $ a=4, \, b=0, \, c = 17, \, n=25 $, and
	$$\vec{h}=(1,4,3),\quad\vec{k}=(1,3,4),\quad\vec{\delta}=(1,3,-4).$$
	As a result, $ d \equiv 18 \pmod{25} $. However, the diagram $ \mathfrak{D}(4,0,17,18) $ gives the presentation
	$$ \langle X, Y \,|\, R'(X,Y) = X^4 \Ym \Xm^{3} \textcolor{blue}{\Ym} X^4 \textcolor{blue}{\Ym} \Xm^{3} \Ym X \Ym \Xm^{3} \textcolor{blue}{\Ym} X^4 \textcolor{blue}{\Ym} \Xm^{3} \Ym \rangle. $$
	The relators $R'(X,Y)$ and $R(X,Y)$ are not equivalent under the prescribed equivalence relation, as indicated by the letters marked in blue. Hence the presentation \eqref{eq:pre_knotD6_bad} is not geometric. Indeed, the diagram $ \mfd (4,0,17,18) $ is coherent and hence represents an L-space knot (see \cite{GLV18}), whereas the knot $ D_+(T_{2,3},6)$ is not an L-space knot. Alternatively, an argument analogous to that in the proof of Lemma \ref{lemma:S1,3} shows that the two specified subword types $ Y X^{h_2} Y $ and $ \Ym X^{h_2} \Ym $ cannot occur simultaneously in a geometric presentation, whereas both occur in \eqref{eq:pre_knotD6_bad}. Indeed, writing $\psi_s(p_i)=q_j$, the two subword types require $j-i<-b$ and $j-i>-b$, respectively. This is impossible since $j-i=K_3-K_1$ is constant on $S_2$.
\end{example}

\begin{example}\label{eg:D(2,0,6,9)}
	The presentation
	$$ \pi = \langle X,Y\,|\,X^7Y_1\Xm\Ym_2X\Ym_3\Xm Y_4\rangle$$
	is normalized and geometric. We obtain $a=2$, $b=0$ and $c=6$.
	Since $\{h_1,h_3\}=\{1,7\}$ and $R(X,Y)$ contains the subword $ Y_4X^7Y_1 $, we have $h_1=1$ and $h_3=7$. Then we have
	$$\vec{h}=(1,8,7),\quad \vec{k}=(3,0,1),\quad \vec{\delta}=(-1,0,1).$$
	Since $\dfrac{h_1}{h_3}=\dfrac{1}{7}=[1,2,2,2,2,2,2]$. Lemma \ref{lm:l from h} gives
	$$\dfrac{l_1}{l_3}=[1,2,2,2,2,2].$$
	It follows that $ (l_1,l_3)=(1,6) $. Thus
	$$d=l_1K_1+l_3K_3=9, \quad \tau=l_1\Delta_1+l_3\Delta_3=5.$$
	Therefore, $ \pi = \mff (\mfd(2,0,6,9)) $, where $\mathfrak{D}(2,0,6,9)$ describes a knot in $L(6,5)$.
	
	Note that the equation $$ 6d\equiv\mtrx{v}{K_1&K_3\\\Delta_1&\Delta_3}=\mtrx{v}{3&1\\-1&1}=4\pmod{10}$$
	has two solutions: $d \equiv 4$ or $9 \pmod{10}$. This congruence does not determine $ d$ uniquely. Using Proposition \ref{cor:gcd(a,b,c,K_1,K_3)=1}, we can verify that $D(2,0,6,4)$ is not geometric.
\end{example}

\begin{example}\label{ex:torus_bad}
	The following presentation of $ \pi_1(S^3 \setminus T_{2,7}) $, given in \cite[Example 6.5]{HWY23}, is not induced by a (1,1) Heegaard diagram but can still be used to compute $ \widehat{HFK} $ via \cite[Algorithm 4.1]{HWY23}:
	$$ \langle X, Y \,|\, X^2 Y \Xm Y X^2 Y \Xm^2 Y \rangle. $$
	For this presentation, we obtain $ a = 2, \ b = 0, \ c = 3 $. Notice that $\{|\nu_i| \,|\, 1\leq i\leq s\}=\{1,2\}$, and $ R(X,Y) $ contains a subword $ YX^2Y $ but no one of the form $ (YXY)^{\pm} $, the third case of Lemma \ref{lm:X^nu_i belongs when h_1=h_3} applies. Thus we have
	$$ \vec{h} = (1,3,2), \quad \vec{k} = (1, 0, 3), \quad \vec{\delta} = (-1, 0, 1). $$ 
	Consequently, $ d \equiv 4 \pmod{7} $. 
	Since $ \mfd (2,0,3,4) $ is reduced but not coherent, it cannot represent the L-space knot $T_{2,7}$ by \cite[Theorem 1.2]{GLV18}.
	The diagram $ \mfd(2,0,3,4) $ gives the presentation
	$$ \langle X, Y \,|\, X^2 Y \Xm Y X^2 \textcolor{blue}{\Ym} \Xm^2 \textcolor{blue}{\Ym} \rangle, $$
	The differing letters in the two relators are marked in blue.
\end{example}

\begin{example}\label{eg:test}
	Applying the transformation $ Y\mapsto \Ym $ to the presentation of $ \pi_1(S^3\setminus T_{2,7}) $  in Example \ref{ex:torus_bad}, we obtain
	$$ \pi=\langle X,Y \,|\,
	X^2 \Ym \Xm \Ym X^2 \Ym \Xm^2\Ym \rangle. $$
	It is easy to check that $\pi$ satisfies conditions (1)–(5) of Definition \ref{def:admissible}, with the same parameters
	$ a=2,\ b=0,\ c=3 $. However, since both $(YXY)^\pm$ and $(YX^2Y)^\pm$ occur in the relator, applying the rule in Lemma \ref{lm:X^nu_i belongs when h_1=h_3} gives
	$$ \vec h=(1,2,1),\qquad \vec k=(0,3,1). $$
	In particular, $k_1=0$, contradicting the requirement that $S_1\ne\varnothing$. Thus $\pi$ fails to satisfy condition \eqref{con:test}.
\end{example}

\newpage

\section{Transition Matrices}\label{sec:transitionmatrix}\hfill

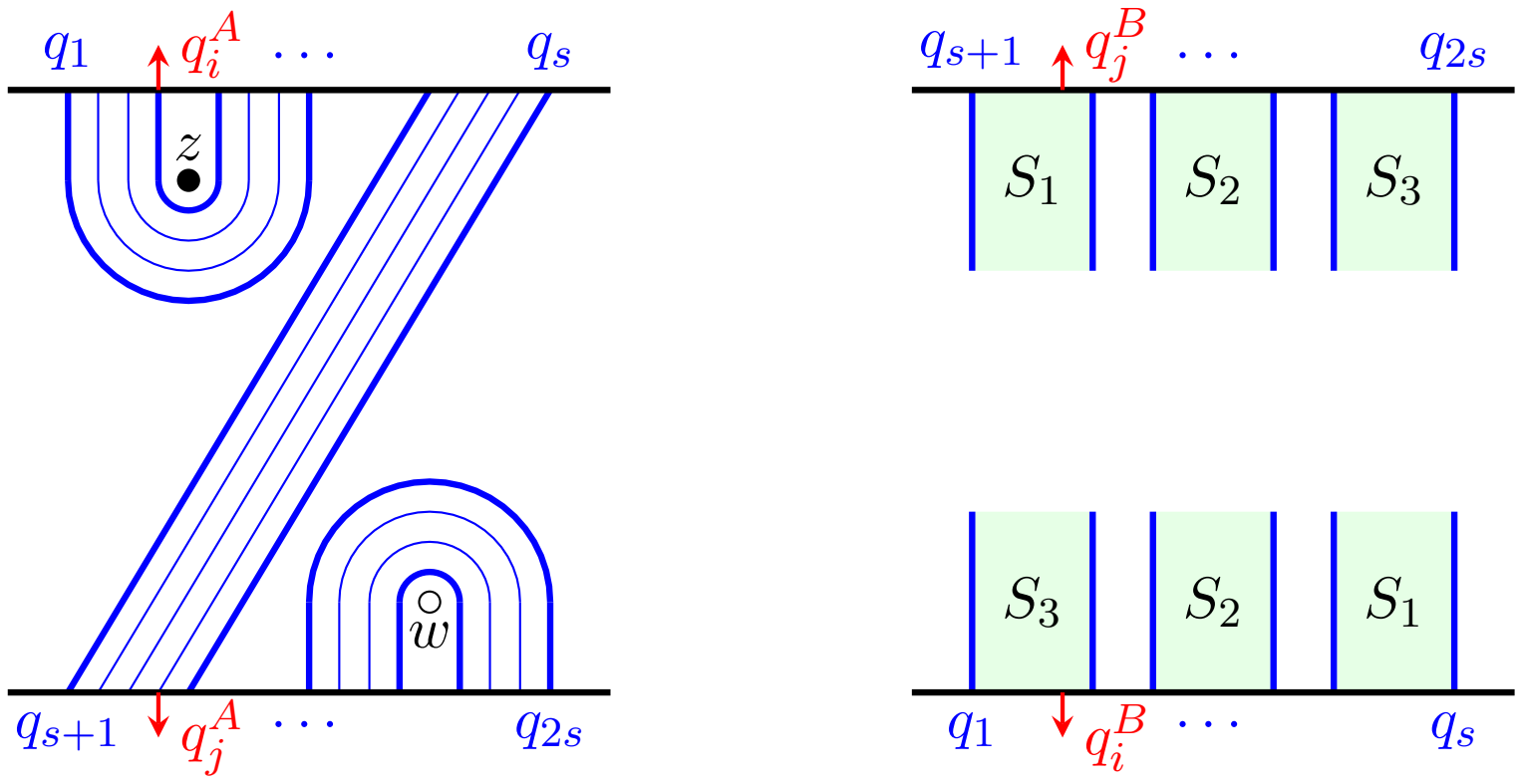
\begin{figure}[htbp]
	\centering
	\begin{tikzpicture}
		\def\y{2}
		
		\draw (1.4*\y,0.3*\y) circle(0.07) node[below] {$ w $};
		\draw[fill=black] (0.6*\y,1.7*\y) circle(0.07) node[above] {$ z $};
		
		\draw[draw = none, fill = green!10]
		(3.2*\y,0) -- (3.2*\y,0.6*\y)  -- (3.6*\y,0.6*\y) -- (3.6*\y,0);
		\draw[draw = none, fill = green!10]
		(3.8*\y,0) -- (3.8*\y,0.6*\y)  -- (4.2*\y,0.6*\y) -- (4.2*\y,0);
		\draw[draw = none, fill = green!10]
		(4.4*\y,0) -- (4.4*\y,0.6*\y)  -- (4.8*\y,0.6*\y) -- (4.8*\y,0);
		\draw[draw = none, fill = green!10]
		(3.2*\y,1.4*\y) -- (3.2*\y,2*\y)  -- (3.6*\y,2*\y) -- (3.6*\y,1.4*\y);
		\draw[draw = none, fill = green!10]
		(3.8*\y,1.4*\y) -- (3.8*\y,2*\y)  -- (4.2*\y,2*\y) -- (4.2*\y,1.4*\y);
		\draw[draw = none, fill = green!10]
		(4.4*\y,1.4*\y) -- (4.4*\y,2*\y)  -- (4.8*\y,2*\y) -- (4.8*\y,1.4*\y);
		\draw[very thick,blue](3.2*\y,0) --  (3.2*\y,0.6*\y)
		(3.6*\y,0) -- (3.6*\y,0.6*\y)
		(3.8*\y,0) -- (3.8*\y,0.6*\y)  (4.2*\y,0) --  (4.2*\y,0.6*\y)
		(4.4*\y,0) -- (4.4*\y,0.6*\y)  (4.8*\y,0) --  (4.8*\y,0.6*\y)
		(3.2*\y,1.4*\y) -- (3.2*\y,2*\y)  
		(3.6*\y,1.4*\y) -- (3.6*\y,2*\y)
		(3.8*\y,1.4*\y) -- (3.8*\y,2*\y)  
		(4.2*\y,1.4*\y) -- (4.2*\y,2*\y)
		(4.4*\y,1.4*\y) -- (4.4*\y,2*\y)  
		(4.8*\y,1.4*\y) -- (4.8*\y,2*\y);
		\draw (3.4*\y, 0.3*\y) node {$ S_3 $};
		\draw (4.0*\y, 0.3*\y) node {$ S_2 $};
		\draw (4.6*\y, 0.3*\y) node {$ S_1 $};
		\draw (3.4*\y, 1.7*\y) node {$ S_1 $};
		\draw (4.0*\y, 1.7*\y) node {$ S_2 $};
		\draw (4.6*\y, 1.7*\y) node {$ S_3 $};
		\draw[very thick, blue] (0.2*\y, 2*\y) -- (0.2*\y, 1.7*\y)
		(1.0*\y, 2*\y) -- (1.0*\y, 1.7*\y)
		(0.5*\y, 2*\y) -- (0.5*\y, 1.7*\y)
		(0.7*\y, 2*\y) -- (0.7*\y, 1.7*\y);
		\draw[thin, blue] (0.3*\y, 2*\y) -- (0.3*\y, 1.7*\y)
		(0.4*\y, 2*\y) -- (0.4*\y, 1.7*\y)
		(0.8*\y, 2*\y) -- (0.8*\y, 1.7*\y)
		(0.9*\y, 2*\y) -- (0.9*\y, 1.7*\y);
		\draw [very thick, blue,domain=-180:0] plot ({0.6*\y + 0.4*\y*cos(\x)}, {1.7*\y + 0.4*\y*sin(\x)});
		\draw [thin, blue,domain=-180:0] plot ({0.6*\y + 0.3*\y*cos(\x)}, {1.7*\y + 0.3*\y*sin(\x)});
		\draw [thin, blue,domain=-180:0] plot ({0.6*\y + 0.2*\y*cos(\x)}, {1.7*\y + 0.2*\y*sin(\x)});
		\draw [very thick, blue,domain=-180:0] plot ({0.6*\y + 0.1*\y*cos(\x)}, {1.7*\y + 0.1*\y*sin(\x)});
		\draw[very thick, blue] (1.0*\y, 0) -- (1.0*\y, 0.3*\y)
		(1.3*\y, 0) -- (1.3*\y, 0.3*\y)
		(1.5*\y, 0) -- (1.5*\y, 0.3*\y)
		(1.8*\y, 0) -- (1.8*\y, 0.3*\y);
		\draw[thin, blue] (1.1*\y, 0) -- (1.1*\y, 0.3*\y)
		(1.2*\y, 0) -- (1.2*\y, 0.3*\y)
		(1.6*\y, 0) -- (1.6*\y, 0.3*\y)
		(1.7*\y, 0) -- (1.7*\y, 0.3*\y);
		\draw [very thick, blue,domain=180:0] plot ({1.4*\y + 0.4*\y*cos(\x)}, {0.3*\y + 0.4*\y*sin(\x)});
		\draw [thin, blue,domain=180:0] plot ({1.4*\y + 0.3*\y*cos(\x)}, {0.3*\y + 0.3*\y*sin(\x)});
		\draw [thin, blue,domain=180:0] plot ({1.4*\y + 0.2*\y*cos(\x)}, {0.3*\y + 0.2*\y*sin(\x)});
		\draw [very thick, blue,domain=180:0] plot ({1.4*\y + 0.1*\y*cos(\x)}, {0.3*\y + 0.1*\y*sin(\x)});
		\draw[very thick,blue](0.2*\y, 0) --  (1.4*\y, 2*\y)
		(0.6*\y, 0) --  (1.8*\y, 2*\y);
		\draw[thin,blue] (0.3*\y, 0) --  (1.5*\y, 2*\y)
		(0.4*\y, 0) --  (1.6*\y, 2*\y) (0.5*\y, 0) --  (1.7*\y, 2*\y);
		
		\draw[very thick] (0,2*\y) -- (2*\y,2*\y)
		(0,0) -- (2*\y,0)    (3*\y,2*\y) -- (5*\y,2*\y)    
		(3*\y,0) -- (5*\y,0);
		
		\draw[blue] (0.2*\y, 0) node[below] {$ q_{s+1} $}
		(1.0*\y, 0) node[below] {$ \cdots $}
		(1.8*\y, 0) node[below] {$ q_{2s} $}
		(3.2*\y, 0) node[below] {$ q_{1} $}
		(4.0*\y, 0) node[below] {$ \cdots $}
		(4.8*\y, 0) node[below] {$ q_{s} $};
		
		\draw[blue] (0.2*\y, 2*\y) node[above] {$ q_1 $}
		(1.0*\y, 2*\y) node[above] {$ \cdots $}
		(1.8*\y, 2*\y) node[above] {$ q_{s} $}
		(3.2*\y, 2*\y) node[above] {$ q_{s+1} $}
		(4.0*\y, 2*\y) node[above] {$ \cdots $}
		(4.8*\y, 2*\y) node[above] {$ q_{2s} $};
		
		\draw[red, thick, ->] (0.5*\y, 2*\y) -- (0.5*\y, 2.15*\y) node[right]{$ q_i^A $};
		\draw[red, thick, ->] (0.5*\y, 0) -- (0.5*\y, -0.15*\y) node[right]{$ q_j^A $};
		
		\draw[red, thick, ->] (3.5*\y,0) -- (3.5*\y, -0.15*\y) node[right]{$ q_i^B $};
		\draw[red, thick, ->] (3.5*\y,2*\y) -- (3.5*\y, 2.15*\y) node[right]{$ q_j^B $};
	\end{tikzpicture}
	\caption{The subdiagram $ D_A $ (left) and $ D_B $ (right). The endpoints labeled by $ q_1, \cdots q_{2s} $ are marked in blue. The point $ q_i $ with the outward-pointing direction relative to $ D_A $ (resp. $D_B$) is denoted by $ q_i^A $ (resp. $ q_i^B $) and marked in red. Tracing $q_1$ along the outermost rainbow arc in $D_A$ leads to $q_{2a}$, and the direction at $q_{2a}$ is opposite to that at $q_1$. Accounting for directions, we define $ \sigma_A(q_1^A)=q_{2a}^B $. Similarly, tracing the arc from $q_1^B$ in $D_B$ leads to $q_{2s-k_3+1}^A$, so $\sigma_B(q_1^B)=q_{2s-k_3+1}^A$. }
	\label{fig:two parts of HNF}
\end{figure}

Given a formal diagram $ D(a,b,\vec{h},\vec{k}) $ derived from an admissible presentation as described in Section \ref{sec:presentation2K}, we introduce a matrix-based method that replaces the construction of the diagram with computations involving the parameters $a, b, \vec{h}, \vec{k}$. The resulting matrices provide a convenient way to recover the corresponding presentation. To this end,
we decompose the formal diagram (see Figure \ref{fig:parameters of diagram D}) into two subdiagrams $ D_A $ and $ D_B$, as illustrated in Figure \ref{fig:two parts of HNF}. 
Set $ s = 2a+b $ and $ n = \vec{h} \cdot \vec{k} $. Label the endpoints of the arcs by $ q_1, \cdots q_{2s} $, and let $ q_i^A $ (resp. $ q_i^B $) denote the point $ q_i $ with the outward-pointing direction relative to the subdiagram $ D_A $ (resp. $ D_B $). Thus $ q_i^A $ and $ q_i^B $ have opposite directions. When tracing an arc, we proceed in the direction opposite to the outward-pointing arrow at its initial endpoint. Let 
$$T_A=\{ q_1^A, \cdots, q_{2s}^A \},\qquad T_B=\{ q_1^B, \cdots, q_{2s}^B \}. $$
The arc connections in the two subdiagrams follow the rules illustrated in Figure \ref{fig:parameters of diagram D}.
Tracing these arcs defines bijections $ \sigma_A:T_A\to T_B$ and $\sigma_B:T_B\to T_A$, represented by the permutation matrices $A$ and $B$, respectively, as defined below.
$$ \sigma_A: T_A \to T_B, \quad (q_1^A, \cdots, q_{2s}^A) \mapsto (q_1^B, \cdots, q_{2s}^B) A, $$
where
$$ A = \mtrx{p}{
	J_{2a}&&&\\&&I_b&\\&I_b&&\\&&&J_{2a}}_{2s\times 2s},
\qquad J_{2a} = \begin{pmatrix}
	&  & 1 \\
	& \iddots & \\
	1 & &
\end{pmatrix}_{2a};  $$
and 
$$ \sigma_B: T_B \to T_A, \quad (q_1^B, \cdots, q_{2s}^B) \mapsto (q_1^A, \cdots, q_{2s}^A) B,$$
where 
$$ B=\mtrx{p}{&&&&&I_{k_3}\\&&&&I_{k_2}&\\&&&I_{k_1}&&\\&&I_{k_1}&&&\\&I_{k_2}&&&&\\I_{k_3}&&&&&}_{2s\times 2s}. $$
Assign $\sigma_C=\sigma_A\circ\sigma_B$ and the permutation matrix $C=BA$.
We also use $ \sigma_A(i) $ (resp. $ \sigma_B(i) $) to denote the index of the point $ \sigma_A(q^A_i) $ (resp. $ \sigma_B(q^B_i) $).
For each $q_i^B\in T_B$, the orbit under $\sigma_C$ records successive intersections of the corresponding component of $\bm{\beta}$ with $t_\alpha$. Thus, if this component intersects $t_\alpha$ exactly $m$ times, then $m$ is the smallest positive integer such that
$$ \sigma_C^m(q_i^B)=q_i^B. $$

The following proposition provides an alternative criterion for the connectedness of $\beta$ in terms of the matrix $C$.

\begin{prop}\label{thm:connected}
	Let $ D(a,b,\vec{h},\vec{k}) $ be a formal diagram whose orbit chains cover all intersection points, let $C$ be the associated matrix as defined above, then $ \bm{\beta} $ is connected if and only if $ {\ord}(C)=2a+b $.
\end{prop}

Consequently, the condition $ \rk (\Psi)=s-1$ in Theorem \ref{thm:(a,b,c,d) geometric} can be replaced by $ \ord (C)=s $.

Two components of $\bm{\beta}$ are said to be \emph{parallel} if they cobound an annulus containing neither $z$ nor $w$.
\begin{lemma}\label{lm:beta2class}
	The components of $ \bm{\beta} $ in a formal diagram consist of at most two parallel classes.
\end{lemma}
\begin{proof}
	Suppose that $ \beta_1 $ is a null-homologous component of $ \bm{\beta} $, then it bounds a disk $ D_{\beta_1} $ in $ T^2 $. We first show that $ D_{\beta_1} $ contains both basepoints $ z $ and $ w $.
	
	The regions of $ T^2 \setminus (\alpha \cup \bm{\beta}) $ are bigons, rectangles, hexagons and octagons (when $bc = 0$). 
	The only regions with positive Euler measure are the two bigons containing $z$ and $w$, each of Euler measure $\frac{1}{2}$. All other regions have non-positive Euler measure (see \cite{Lip06}). Since $D_{\beta_1}$ is a union of these regions, each occurring with multiplicity one, and $ e(D_{\beta_1})=1 $, the disk must contain both bigons, and hence both basepoints.
	Consequently, any two null-homologous components of $\beta$ are parallel, since their bounding disks both contain $z$ and $w$.
	
	Now consider the essential components of $\bm{\beta} $. Any two disjoint essential simple closed curves on $T^2$ are isotopic, since cutting $T^2$ along one of them yields an annulus in which the other is essential and hence isotopic to a boundary component. Thus, they cobound two annuli in $T^2$. If two essential components $\beta_1$ and $\beta_2$ are not parallel, each of these annuli must contain one basepoint. Any other essential component $\beta_3$ lies in one of these annuli and divides it into two annuli, at least one of which contains no basepoint. Hence $\beta_3$ is parallel to either $\beta_1$ or $\beta_2$.
	Furthermore, if $\bm{\beta} $ contains a null-homologous component, its bounding disk contains both basepoints. Thus, any two essential components cobound an annulus containing neither basepoint, and hence are parallel. Therefore, the components of $\bm{\beta} $ form at most two parallel classes.
\end{proof}

\begin{proof}[Proof of Proposition \ref{thm:connected}]
	If $ \bm{\beta} $ is connected, tracing it in the two opposite directions gives two orbits of $\sigma_C$, each of length $s$. Hence $ {\ord}(C) = s = 2a+b $.
	
	Conversely, suppose that $ {\ord}(C) = s $. By Lemma \ref{lm:beta2class}, the components of $ \bm{\beta} $ form at most two parallel classes, say $ \{ \beta_1, \cdots, \beta_p \} $ and $ \{ \beta'_1, \cdots, \beta'_q \} $, with $p, (p\ge1) $ and $q$ components, respectively. Moreover, parallel components have the same number of intersections with $t_\alpha$, and hence the same order under $\sigma_C$, say $ m_1 $ and $ m_2 $, respectively. Choose an annulus between the two parallel components containing neither basepoint. If an arc of $t_\alpha$ returns to the same boundary, choose an innermost disk $D$ cut off by such an arc. Its side on $ \bm{\beta}$ contributes a full nonzero $X$-block, while the other misses $\alpha$, contradicting $\alpha\cdot\partial D=0$. Thus all arcs cross the annulus. If $q=0$, then $ pm_1=s=\ord (C)=m_1 $,
	so $p=1$. Otherwise, $p,q>0$ and
	$$ pm_1 + q m_2 = s, \quad \lcm(m_1,m_2) = s. $$
	Let $ m_i' = \frac{m_i}{\gcd(m_1, m_2)}, \ i = 1,2 $ and $ s' = \frac{s}{\gcd(m_1, m_2)} $. We obtain
	$$ pm'_1 + q m'_2 = s' = \dfrac{\lcm(m_1,m_2)}{\gcd(m_1, m_2)} = m_1' m_2'. $$
	It implies $ m_2' \mid p $, and $ m_1' \mid q $. Note that $ p \geq 1 $, so $ p \geq m_2' $, we then have 
	$$ pm_1'+qm_2' \geq m_1'm_2'+ qm_2' \geq
	m_1'm_2'. $$
	This forces $ q = 0 $. That is, all curves in $\bm{\beta}$ are parallel and
	$$pm_1=s, \quad \ord(C) = m_1. $$
	While we assume $ \ord(C) = s $, which follows that $p=1$, i.e., $\bm{\beta}$ is a single curve.
\end{proof}


\begin{proof}[Alternative proof of Proposition \ref{prop:2bridge}]
	The case $a=0$ is immediate. Assume $a>0$. Set $s=2a$, $ n = 2a+b $ and write $ b = ms-r, \ 0<r<s $. Since $\gcd(s,b)=1$, $r$ is odd.  As in the first part of the proof of Proposition (\ref{prop:2bridge}), the parameters of $ D(a, 0 ,b, 2a) $ are
	$$\vec{K}=(r,2a-r),\quad\vec{H}=(m,m+1), \quad \vec L=(1,1). $$
	The associated matrix is
	$$C=\mtrx{p}{&&&I_{2a-r}\\&&I_r&\\&I_r&&\\I_{2a-r}&&&}\mtrx{p}{J_{2a}&\\&J_{2a}}=\mtrx{p}{&&J_r&\\&&&J_{2a-r}\\J_{2a-r}&&&\\&J_r&&},$$
	which can be written as
	$$ C=
	\begin{pmatrix}
		0&M\\
		M^T&0
	\end{pmatrix}
	\begin{pmatrix}
		J_s&0\\
		0&J_s
	\end{pmatrix}, $$
	where $M=\mtrx{p}{&I_{2a-r}\\I_{r}&}$. A direct computation gives
	$$ C^2 
	=\mtrx{p}{M^2&\\&(M^T)^2}. $$
	Note that $M$ represents a cyclic shift by $r$ positions and $\gcd(2a,r)=1$, we have
	$$ \ord(M)=s=2a, \quad \ord(C^2)=a. $$
	Moreover, $C$ exchanges the two blocks of size $s$, so its order is even. Therefore,
	$$ \ord(C) =2 \ord (C^2)=s. $$
	By Proposition \ref{thm:connected}, $ \bm{\beta} $ consists of a single curve $\beta$.
	
	Since both rainbow pairings reverse the parity of the indices, the signs alternate along $S$. As $r$ is odd, we obtain
	$$ |\alpha\cdot\beta| = |\Delta_1h_1+\Delta_3h_3| =|-m+(m+1)|=1. $$
	Therefore, $D(a,0,b,2a)$ is geometric, and specifies a knot in $ S^3 $. 
\end{proof}

\subsection{Transition matrices of formal diagrams}\label{sec:transition matrix for diagram}\hfill

Let $ \mfd(a,b,\vec{h},\vec{k}) $ be a non-isotropic standard diagram representing a (1,1) knot in $ L(p,q) $, where $ 0 \leq q < p $. Since $\beta$ is connected, tracing it from any $q_i^B \in T_B$ gives a sequence of $2s$ distinct points in $T_A \cup T_B$:
$$\{\sigma_C(q_i^B),\sigma_B\circ\sigma_C(q_i^B),\sigma^2_C(q_i^B),\sigma_B\circ\sigma_C^2(q_i^B),\cdots,\sigma_C^s(q_i^B),\sigma_B\circ\sigma_C^s(q_i^B)\}$$ 
To record the tracing order, we assign the weight $\lambda^i \in F $ to the $i$-th pair of points, where $ F = \bbz[\lambda]/(\lambda^s-1) $. Specifically, starting from $q_{\sigma_C(1)}^{B}\in T_B$, the $(2i-1)$-th and $(2i)$-th points encountered are $q_{\sigma_C^{i}(1)}^B \in T_B$ and $q_{\sigma_B\circ\sigma_C^{i}(1)}^A \in T_A$, respectively. Thus, the tracing order is encoded by
$$t=t_A+t_B=\sum_{i=1}^{s}\lambda^{i}q_{\sigma_B\circ\sigma_C^{i}(1)}^A+\sum_{i=1}^{s}\lambda^{i}q_{\sigma_C^{i}(1)}^B.$$
Changing the starting point corresponds to multiplication by a common power of $\lambda$, while reversing the tracing direction interchanges $q_i^A$ and $q_i^B$ and replaces $\lambda$ by $\lambda^{-1}$, up to a common power of $\lambda$. Since $\beta$ is connected, the two opposite tracing directions correspond to the two orbits of $\sigma_C$. Once the tracing order is known, the corresponding relator can be recovered directly from the diagram.

For computational convenience, express the tracing process in matrix form. Identify each point $ q_i $ with a weight $ \lambda $ to the matrix
$$ D_{2s}(i, \lambda) := \diag \{1, \cdots, 1, \lambda, 1, \cdots, 1 \} $$
where $\lambda$ is the $ i $-th element in the diagonal. Then the next point after $ q_i^A $ or $ q_i^B $ is determined by
$$D_{2s}(\sigma_A(i),\lambda) = A^TD_{2s}(i,\lambda)A, \qquad D_{2s}(\sigma_B(i),\lambda) = B^TD_{2s}(i,\lambda)B.$$
In this way, the $ (2i-1) $-th point $q_{\sigma_C^{i}(1)}^B $ in $ t $ with weight $ \lambda^i $ is identified to
$$D_i := D_{2s}(\sigma_C^i(1),\lambda^i) = (C^T)^iD_{2s}(1,\lambda^i) C^i, $$
and $ B^T D_i B $ for $(2i)$-th point $q_{\sigma_B\circ\sigma_C^{i}(1)}^A$ with weight $ \lambda^i $. In this way, it suffices to record the points in $t_B$, whose tracing order is encoded by
$$\widehat{N}=\left(\prod_{i=1}^{s}D_i\right)B.$$
Notice that all $ D_i $ are diagonal matrices, $ \widehat{N} $ has the same block structure as $ B $. Write
$$ \widehat{N} = \mtrx{p}{&N'\\N''&}, \quad N'=\mtrx{p}{&&N'_3\\&N'_2&\\N'_1&&}, \quad N''=\mtrx{p}{&&N''_1\\&N''_2&\\N''_3&&}, $$
where $ N'_j, N''_j \in M_{k_j}(F) $ for $ j=1,2,3 $.
The matrix $\widehat N$ has $2s$ nonzero entries, of which $s-1$ differ from $1$. Let $r_j'$ and $r_j''$ count the diagonal entries different from $1$ in $N_j'$ and $N_j''$, respectively.

During the tracing, the points $ q_i^B $ with $ i \leq s $ and $ i > s $ correspond to opposite directions through the arcs of $ D_B $. 
Since $\beta$ is connected, exactly one endpoint of each arc is encountered in the chosen direction. Hence
$$ r'_1 +  r''_1 = k_1, \quad r'_2 + r''_2 = k_2, \quad r'_3 + r''_3 + 1 = k_3, $$
$$ r'_1 -  r''_1 = \delta_1, \quad r'_2 - r''_2 = \delta_2, \quad r'_3 - r''_3 + 1 = \delta_3, $$
where $ (\delta_1, \delta_2,\delta_3) $ is computed in the initial tracing direction. 
The additional 1 accounts for the point $q_1^B$, whose assigned weight is $\lambda^s=1$. Consequently,
\begin{equation}\label{eq_Delta}
	(r'_1 -  r''_1) h_1 + (r'_2 - r''_2) h_2 + (r'_3 - r''_3 + 1)h_3 = \pm p. 
\end{equation}
The matrices $N'$ and $N''$ contain complementary information, allowing them to be combined into a matrix of size $s$. 

For the remainder of this subsection, we consider formal diagrams satisfying
$$ \gcd(n,d)<s. $$
This condition ensures that the orbit chains cover all intersection points and that $k_3>0$. Thus, whenever $ \bm{\beta}$ is connected, the preceding construction applies equally to such formal diagrams, except for Equation \eqref{eq_Delta}. By Proposition \ref{prop:test}, every candidate formal diagram satisfies this condition.

\begin{mydef}\label{def:transition matrix}
	Let $D(a,b,\vec h,\vec k)$ be a formal diagram with connected $\beta$, and set $s=2a+b$ and $F=\bbz [\lambda]/(\lambda^s-1)$.
	Choose an orientation of $\beta$, requiring $\alpha\cdot\beta>0$ whenever $ \alpha\cdot\beta \neq 0 $. 
	The \emph{transition matrix} $N\in M_s(F)$ of the diagram $ D (a,b,\vec{h},\vec{k}) $ records the order and heights of the arcs in the subdiagram $D_B$ connecting $q_1,\cdots,q_s$ to $q_{s+1},\cdots,q_{2s}$.
	Specifically, enumerate these $s$ arcs cyclically in the chosen direction, assigning the weight $\lambda^s=1$ to the arc incident to $q_1$;
	if $q_i, (1\leq i\leq s)$ is connected to $q_{s+j}$ by an arc of height $h_k$, and this arc is the $o_i$-th in the tracing order, then
	$ N_{ij}=h_k\lambda^{o_i} $.
	All other entries in the $i$-th row are zero.
\end{mydef}

The transition matrix can be obtained by tracing the diagram directly, see Example \ref{eg:D(3,2,27,30)}. The following proposition provides a method for computing it solely from the parameters $a, b, \vec{h}$, and $\vec{k}$.

\begin{prop}\label{prop:transition matrix}
	Let $ D (a,b,\vec{h},\vec{k}) $ be a formal diagram, and define
	\begin{equation}\label{eq:BA}
		N_0=\mtrx{p}{&&I_{k_3}\\&I_{k_2}&\\I_{k_1}&&}, \quad B=\mtrx{p}{&N_0\\N_0^T&}, \quad A=\mtrx{p}{J_{2a}&&&\\&&I_b&\\&I_b&&\\&&&J_{2a}}
	\end{equation}
	and $ C = BA $. Set $ s = 2a+b $. If $ \ord C = s $, then the transition matrix $N$ of the formal diagram can be computed as follows.
	\begin{enumerate}[{\bf S1.}]
		\item\label{step:Nhat} For $i=1,\dots,s$, compute
		$$\quad D_i=(C^T)^iD_{2s}(1,\lambda^i)C^i$$
		where $ D_{2s}(1, \lambda^i) := \diag \{\lambda^i, 1, \cdots, 1 \} $. Then set
		$$\widehat{N}=\left(\prod_{i=1}^sD_i\right)B.$$
		
		\item\label{step:delta} Write $\widehat{N} $ as $ \mtrx{p}{&N'\\N''&}$, where $ N'=\mtrx{p}{&&N'_3\\&N'_2&\\N'_1&&}, \ N''=\mtrx{p}{&&N''_1\\&N''_2&\\N''_3&&} $. For $j=1,2,3$, let $r_j'$ and $r_j''$ denote the numbers of diagonal entries different from 1 in $N_j'$ and $N_j''$, respectively. Compute
		$$\Delta = h_3+\sum_{j=1}^3(r'_j-r''_j)h_j.$$
		
		\item\label{step:N} Set $H={\rm diag} \{ h_3I_{k_3}, h_2I_{k_2},h_1I_{k_1}\} $. Then
		$$ N = \left\{ \begin{aligned}
			& HN_0N''N', \qquad & & \Delta > 0; \\
			& HN_0\overline{N''N'}, \qquad & & \Delta < 0.
		\end{aligned} \right. $$
		When $\Delta=0$, we define $N=HN_0N''N'$ by convention and also call it the transition matrix.
	\end{enumerate}
\end{prop}

\begin{proof}
	By Proposition \ref{thm:connected}, $ \ord C = s $ guarantees that the curve $ \beta $ is connected.
	Steps \ref{step:Nhat} and \ref{step:delta} follow from the preceding construction. It remains to verify Step \ref{step:N}. 
	
	First suppose that $\Delta>0$. Since $H$ records the arc heights, it suffices to show that $N_0N''N'$ records the tracing order. Consider an arc in the subdiagram $D_B$ connecting $q_i$ to $q_{s+j}$.
	Denote by $(M)_{k,l}$ the item at $(k,l)$ in a matrix $M$.
	By the definitions of $N_0$, $N'$, and $N''$, we have $ (N_0)_{ij}=1 $, and the two corresponding entries $(N')_{ij}$ and $(N'')_{ji}$ record the weights assigned to the opposite endpoints of this arc. Exactly one endpoint is encountered in the chosen tracing direction, while the other has weight 1. Hence,
	$$ (N')_{ij}(N'')_{ji}=\lambda^{o_i}, $$
	where $o_i$ is the position of this arc in the tracing order.
	Since $N_0$, $N'$, and $N''$ have the same underlying arc connections, the unique nonzero entry in the $i$-th row of $N_0N''N'$ is
	$$ (N_0N''N')_{ij} =(N_0)_{ij}(N'')_{ji}(N')_{ij} =\lambda^{o_i}. $$
	Thus, $N_0N''N'$ records the tracing order of the arcs in the subdiagram $D_B$. Multiplication by $H$ assigns their corresponding heights, giving
	$$ N=HN_0N''N'. $$
	If $\Delta<0$, the tracing direction is reversed to satisfy the orientation convention in Definition \ref{def:transition matrix}. Keeping the arc of weight $\lambda^s=1$ fixed, this reverses the cyclic order of the remaining weights, corresponding to the substitution $\lambda\mapsto\lambda^{-1}$. Hence, $ N=HN_0\overline{N''N'} $.
	The matrix obtained in Step \ref{step:N} satisfies Definition \ref{def:transition matrix} in both cases.

\end{proof}

\begin{remark}
	The procedure in Proposition \ref{prop:transition matrix} depends only on the parameters $a,b,\vec{h},\vec{k}$ and can be carried out even when $ {\ord}(C) \neq s $. However, the resulting matrix need not be a transition matrix in the sense of Definition \ref{def:transition matrix}; see Example \ref{eg:presentation with no R_N}.
	
	The quantities computed in this procedure can also be used to test certain properties of a formal diagram. Specifically, $\beta$ is connected if and only if $ {\ord}(C) = s $, and in this case, $\Delta=0$ if and only if $\alpha\cdot\beta=0$. 
	When $\Delta=0$, the orientation of $\beta$ cannot be determined by the condition in Definition  \ref{def:transition matrix}. We therefore adopt the tracing direction used in Step 1 and define the transition matrix by convention, as specified in Step \ref{step:N}. 
\end{remark}

The matrix $N_0$ records the arc connections in the subdiagram $D_B$, while $N''N'$, or its conjugate, encodes their tracing order. Multiplication by $H$ assigns the corresponding arc heights. Thus, the transition matrix $N$, together with the fixed arc structure in the subdiagram $D_A$, allows us to recover the associated $(2,1)$-presentation $ \langle X,Y \,|\, R(X,Y)\rangle$ without explicitly constructing the entire diagram. This procedure is illustrated in the following example.

\begin{example}\label{eg:D(3,2,27,30)}
	The standard diagram $\mfd(3,2,27,30)$,  as illustrated in Figure \ref{fig:D(3,2,27,30)}, has height and bunch parameters
	$$ \vec{h}=(1,7,6), \quad \vec{k}=(3,2,3). $$
	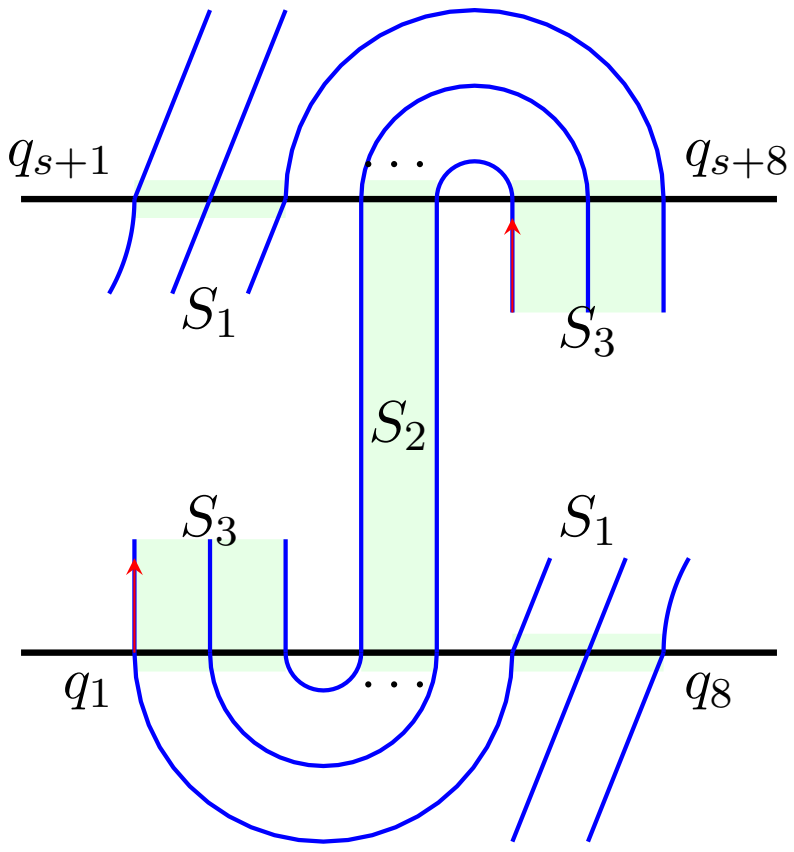
\begin{figure}[htbp]
		\centering
		\begin{tikzpicture}
		\def\y{2.5}
		
		\draw[draw = none, fill = green!10]
		(0.3*\y,-0.05*\y) -- (0.3*\y,0.3*\y)  -- (0.7*\y,0.3*\y) -- (0.7*\y,-0.05*\y);
		\draw[draw = none, fill = green!10]
		(1.3*\y,1.25*\y) -- (1.3*\y,0.9*\y)  -- (1.7*\y,0.9*\y) -- (1.7*\y,1.25*\y);
		
		\draw[draw = none, fill = green!10]
		(0.9*\y,-0.05*\y) -- (0.9*\y,1.25*\y)  -- (1.1*\y,1.25*\y) -- (1.1*\y,-0.05*\y);
		
		\draw[draw = none, fill = green!10]
		(0.3*\y,1.25*\y) -- (0.3*\y,1.15*\y)  -- (0.7*\y,1.15*\y) -- (0.7*\y,1.25*\y);
		\draw[draw = none, fill = green!10]
		(1.3*\y,-0.05*\y) -- (1.3*\y,0.05*\y)  -- (1.7*\y,0.05*\y) -- (1.7*\y,-0.05*\y);
		
		\draw[very thick] (0,1.2*\y) -- (2*\y,1.2*\y)
		(0,0) -- (2*\y,0);
		\draw[thick,blue]
		(0.3*\y, 0) -- (0.3*\y, 0.3*\y)
		(0.5*\y, 0) -- (0.5*\y, 0.3*\y)
		(0.7*\y, 0) -- (0.7*\y, 0.3*\y);
		\draw[thick,blue]
		(1.3*\y, 0.9*\y) -- (1.3*\y, 1.2*\y)
		(1.5*\y, 0.9*\y) -- (1.5*\y, 1.2*\y)
		(1.7*\y, 0.9*\y) -- (1.7*\y, 1.2*\y);
		
		\draw[thick,blue]
		(0.9*\y, 0) -- (0.9*\y, 1.2*\y)
		(1.1*\y, 0) -- (1.1*\y, 1.2*\y);
		
		\draw[thick,blue] (1.3*\y, 0) -- (1.4*\y, 0.25*\y)
		(1.5*\y, 0) -- (1.6*\y, 0.25*\y);
		\draw[thick,blue,domain=180:150] plot ({2.2*\y + 0.5*\y*cos(\x)}, {0.5*\y*sin(\x)});
		
		\draw[thick,blue] (0.7*\y, 1.2*\y) -- (0.6*\y, 0.95*\y)
		(0.5*\y, 1.2*\y) -- (0.4*\y, 0.95*\y);
		\draw[thick,blue,domain=330:360] plot ({-0.2*\y + 0.5*\y*cos(\x)}, {1.2*\y + 0.5*\y*sin(\x)});
		
		\draw[thick,blue,domain=180:360] plot ({0.8*\y + 0.5*\y*cos(\x)}, {0.5*\y*sin(\x)});
		\draw[thick,blue,domain=180:360] plot ({0.8*\y + 0.3*\y*cos(\x)}, {0.3*\y*sin(\x)});
		\draw[thick,blue,domain=180:360] plot ({0.8*\y + 0.1*\y*cos(\x)}, {0.1*\y*sin(\x)});
		\draw[thick,blue] (1.5*\y, 0) -- (1.3*\y, -0.5*\y)
		(1.7*\y, 0) -- (1.5*\y, -0.5*\y);
		
		\draw[thick,blue,domain=180:0] plot ({1.2*\y + 0.5*\y*cos(\x)}, {1.2*\y + 0.5*\y*sin(\x)});
		\draw[thick,blue,domain=180:0] plot ({1.2*\y + 0.3*\y*cos(\x)}, {1.2*\y + 0.3*\y*sin(\x)});
		\draw[thick,blue,domain=180:0] plot ({1.2*\y + 0.1*\y*cos(\x)}, {1.2*\y + 0.1*\y*sin(\x)});
		\draw[thick,blue] (0.5*\y, 1.2*\y) -- (0.7*\y, 1.7*\y)
		(0.3*\y, 1.2*\y) -- (0.5*\y, 1.7*\y);
		
		\draw[black] (0.3*\y, 0) node[below left] {$ q_1 $}
		(1.0*\y, 0) node[below] {$ \cdots $}
		(1.7*\y, 0) node[below right] {$ q_8 $};
		
		\draw[black] (0.3*\y, 1.2*\y) node[above left] {$ q_{s+1} $}
		(1.0*\y, 1.2*\y) node[above] {$ \cdots $}
		(1.7*\y, 1.2*\y) node[above right] {$ q_{s+8} $};
		
		\draw (0.5*\y, 0.35*\y) node {$ S_3 $};
		\draw (\y, 0.6*\y) node {$ S_2 $};
		\draw (1.5*\y, 0.35*\y) node {$ S_1 $};
		\draw (0.5*\y, 0.9*\y) node {$ S_1 $};
		\draw (1.5*\y, 0.85*\y) node {$ S_3 $};
		
		\draw[thin, red, ->] (0.3*\y, 0) -- (0.3*\y, 0.25*\y);
		\draw[thin, red, ->] (1.3*\y, 0.9*\y) -- (1.3*\y, 1.15*\y);
		\end{tikzpicture}
		\caption{The standard diagram $ \mfd (3,2,27,30) $. The heights of the arc corresponding to the set $ S_1, S_2, S_3 $ are $ 1,7,6 $, respectively.} 
	\label{fig:D(3,2,27,30)}
\end{figure}
The transition matrix $ N $ can be found by tracing the diagram. For instance, the point $ q_1 $ is connected to $ q_{s+6} $ by an arc of height $ 6 $, so that $ (N)_{1,6} = 6 $; the next point of $ q_{s+6} $ is $ q_{s+5} $, which is connected to $ q_5 $ by an arc of height $ 7 $, thus $ (N)_{5,5} = 7\lambda $; the next two points are $ q_2 $ and $ q_{s+7} $ with the arc of height $ 6 $, thus $ (N)_{2,7} = 6\lambda^2 $, and so on.
	Alternatively, we apply Proposition \ref{prop:transition matrix} to get the transition matrix. In step $1$, we set 
	$$N_0=\mtrx{p}{&&I_3\\&I_2&\\I_3&&}. $$
	By computing all $D_i, \ (i=1, \cdots, 8)$, we can obtain $\widehat{N}=\mtrx{p}{&N'\\N''&} $,
	where 
	$$N'=\mtrx{p}{&&&&&1&&\\&&&&&&\lambda^2&\\&&&&&&&\lambda^4\\
		&&&1&&&&\\&&&&1&&&\\
		1&&&&&&&\\&1&&&&&&\\&&1&&&&&}, \quad
	N''=\mtrx{p}{&&&&&\lambda^7&&\\&&&&&&\lambda^6&\\&&&&&&&\lambda^5\\
		&&&\lambda^3&&&&\\&&&&\lambda&&&\\
		1&&&&&&&\\&1&&&&&&\\&&1&&&&&}.$$
	In step $2$, it is clear that $ r'_1=r'_2=r''_3=0,\ r''_1=3,\ r'_3=r''_2=2 $, and $\Delta =1 $.
	So we get the transition matrix $ N $ in step $3$:
	
	\begin{align*}
		\begin{tikzpicture}
        	\begin{scope}[shift={(2.3, 0)}]
            	\draw[thick, blue] (-2.7, 2) -- (-2.1, 3.9)
            	(-2.1, 2) -- (-1.5, 3.9)
            	(-4.5, -0.85) -- (-3.5, -1.15)
            	(-4.5, -1.3) -- (-3.5, -1.6);
            	\draw[->, dashed, thick, blue] (-2.7, 3) -- (-1.5, 3);
            	\draw[->, dashed, thick, blue] (-4, -0.85) -- (-4, -1.6);
            	\draw [thick, blue, domain=0:180, ->] 
            	plot ({0.8 + 1.9*cos(\x)}, {2 + 1.9*sin(\x)})
            	plot ({0.8 + 1.1*cos(\x)}, {2 + 1.1*sin(\x)})
            	plot ({0.8 + 0.3*cos(\x)}, {2 + 0.3*sin(\x)});
            	\draw [thick, blue, domain=90:270, <-] 
            	plot ({-3.5 + 0.1*cos(\x)}, {0.5 + 0.1*sin(\x)})
            	plot ({-3.5 + 0.55*cos(\x)}, {0.5 + 0.45*sin(\x)})
            	plot ({-3.5 + 1.0*cos(\x)}, {0.5 + 1.0*sin(\x)});
            	\draw[dashed] (-3, 0.5) -- (3, 0.5)
            	(-3, -0.85) -- (3, -0.85)
            	(-1.6, -2) -- (-1.6, 2)
            	(0.8, -2) -- (0.8, 2);
        	\end{scope} 
        	\draw (0,0) node {
        		$ N =HN_0N''N' = \quad \quad \quad \quad 
        		\mtrx{p}{&&&&&6&&\\&&&&&&6\lambda^2&\\&&&&&&&6\lambda^4\\
        			&&&7\lambda^3&&&&\\&&&&7\lambda&&&\\
        			\lambda^7&&&&&&&\\&\lambda^6&&&&&&\\&&\lambda^5&&&&&}$.};
    	\end{tikzpicture}
	\end{align*}
	
	To recover the relator $R(X,Y)$, partition the matrix $N$ into blocks of sizes $(a+a+b)\times(b+a+a)$, corresponding to the arc types in the subdiagram $ D_A$. 
	Each nonzero entry determines a segment of the relator.
	For example, the entry $N_{1,6}=6$ represents an arc of height 6 connecting $q_1$ to $q_{14}$ in the subdiagram $D_B$. Following the chosen tracing direction, the arcs on the left side of the subdiagram $D_A$ contribute $\Xm Y$ before reaching $q_1$. The arc from $q_1$ to $q_{14}$ in $D_B$ contributes $X^6$. After passing through $q_{14}$, the bottom rainbow joining $ q_{14} $ to $ q_{13} $ in $D_A$ contributes $Y \Xm $. 
	Combining these contributions gives the subword
	$\Xm YX^6Y\Xm$.
	Continuing the tracing from $q_{14}$ through $D_A$, we reach $q_{13}$, which corresponds to the next entry $N_{5,5}=7\lambda$. Following the same procedure, we obtain the subword $ XY\Xm^7YX $.
	Proceeding in increasing order of the powers of $\lambda$, we obtain the following subwords:
	\begin{align*}
		6 &:\quad\Xm YX^6Y\Xm\\
		7\lambda &:\quad XY\Xm^7YX\\
		6\lambda^2 &:\quad\Xm YX^6Y\Xm\\
		7\lambda^3 &:\quad XY\Xm^7YX\\
		6\lambda^4 &:\quad\Xm YX^6Y\Xm\\
		\lambda^5 &:\quad XY\Xm Y\Xm\\
		\lambda^6 &:\quad\Xm Y\Xm Y\Xm\\
		\lambda^7 &:\quad\Xm Y\Xm Y\Xm.
	\end{align*}
	These subwords overlap at their endpoints, so their shared portions must not be counted twice. Starting from the first occurrence of $X^6$, we obtain the presentation
	$$\langle X,Y \,|\, R(X,Y)=X^6Y\Xm^7 YX^6Y\Xm^7 YX^6Y\Xm Y\Xm Y\Xm Y\rangle.$$
	This agrees with the presentation obtained by tracing the original diagram $\mfd(3,2,27,30)$ directly. 
\end{example}


\subsection{Immersed transition matrices of presentations}\label{sec:immersed transition matrix from the presentation}\hfill

We now introduce a transition matrix for an admissible presentation, analogous to the one defined for formal diagrams in Definition \ref{def:transition matrix}. The main difficulty in constructing a formal diagram from an admissible presentation is determining the arrangement of the intersection points corresponding to the $X$-letters in $R(X,Y)$. To overcome this, we allow the endpoint matchings between the two subdiagrams to introduce self-intersections of the resulting curve, thereby obtaining an immersed diagram. 

Recall that the arcs in the subdiagrams $D_A$ and $D_B$ correspond to subwords of the forms $X^{\pm1}Y^{\epsilon_i}X^{\pm1}$ and $X^{\nu_j}$, respectively. Let
$$ \pi=\langle X,Y \,|\, R(X,Y)=X^{\nu_1}Y^{\epsilon_1}X^{\nu_2}Y^{\epsilon_2}\cdots X^{\nu_s}Y^{\epsilon_s} \rangle
$$
be an admissible presentation. Consider the collection of subwords
$$ S= \{ Y^{\epsilon_{i-1}}X^{\nu_i}Y^{\epsilon_i} \,|\, 1\leq i\leq s \}, $$
where the indices are taken modulo $s$, and repeated occurrences are distinguished by their indices. Recall that $S$ is partitioned into $S_1,S_2,S_3$, as described in Section \ref{sec:presentation2K}.

We construct the two subdiagrams by following the cyclic order of the subwords in $R(X,Y)$. After a cyclic permutation if necessary, assume that $\nu_1>0$.
Starting with $X^{\nu_1}$, suppose that
$ Y^{\epsilon_s}X^{\nu_1}Y^{\epsilon_1}\in S_j $.
We choose the leftmost unused arc of type $ S_j $ in the subdiagram $D^I_B$. 
In $D_A^I$, we choose the leftmost possible starting point for $X^{\nu_1}$ and reserve the arc incident to it for $Y^{\epsilon_s}$. Next, the subword $X^{\pm1}Y^{\epsilon_1}X^{\pm1}$ determines the type and direction of the corresponding arc in $D^I_A$. 
We choose the leftmost available slash line or the rainbow arc of the appropriate type whose initial endpoint in the tracing direction is the leftmost available one. 
We continue this procedure for the remaining subwords in their cyclic order. For each $X^{\nu_i}$, we select the leftmost unused arc in $D^I_B$ corresponding to the class of $Y^{\epsilon_{i-1}}X^{\nu_i}Y^{\epsilon_i}$. 
Similarly, for each intervening subword $X^{\pm1}Y^{\epsilon_i}X^{\pm1}$, $ 1 \leq i < s $, we choose an arc in $D_A^I$ according to the same rule. Finally, we use the reserved arc corresponding to $Y^{\epsilon_s}$ to complete the tracing cycle.

\begin{figure}[htbp]
	\centering
	\begin{tikzpicture}
		\def\y{2.5}
		
		\draw (1.4*\y,0.3*\y) circle(0.07) node[below] {$ w $};
		\draw[fill=black] (0.6*\y,1.7*\y) circle(0.07) node[above] {$ z $};
		
		\draw[draw = none, fill = green!10]
		(3.2*\y,0.6*\y) --  (3.2*\y,0.8*\y)  -- (3.6*\y,0.8*\y)
		-- (3.6*\y,0.6*\y);
		\draw[draw = none, fill = green!10]
		(3.8*\y,0.6*\y) --  (3.8*\y,0.8*\y)  -- (4.2*\y,0.8*\y)
		-- (4.2*\y,0.6*\y);
		\draw[draw = none, fill = green!10]
		(4.4*\y,0.6*\y) --  (4.4*\y,0.8*\y)  -- (4.8*\y,0.8*\y)
		-- (4.8*\y,0.6*\y);
		\draw[draw = none, fill = green!10]
		(3.2*\y,1.2*\y) --  (3.2*\y,1.4*\y)  -- (3.6*\y,1.4*\y)
		-- (3.6*\y,1.2*\y);
		\draw[draw = none, fill = green!10]
		(3.8*\y,1.2*\y) --  (3.8*\y,1.4*\y)  -- (4.2*\y,1.4*\y)
		-- (4.2*\y,1.2*\y);
		\draw[draw = none, fill = green!10]
		(4.4*\y,1.2*\y) --  (4.4*\y,1.4*\y)  -- (4.8*\y,1.4*\y)
		-- (4.8*\y,1.2*\y);
		\draw[very thick,blue]
		(3.2*\y,0) --  (3.2*\y,0.2*\y)
		(3.6*\y,0) --  (3.6*\y,0.2*\y)
		(3.8*\y,0) --  (3.8*\y,0.2*\y)  
		(4.2*\y,0) --  (4.2*\y,0.2*\y)
		(4.4*\y,0) --  (4.4*\y,0.2*\y)  
		(4.8*\y,0) --  (4.8*\y,0.2*\y)
		(3.2*\y,0.4*\y) -- (3.2*\y,0.6*\y)
		(4.8*\y,0.4*\y) -- (4.8*\y,0.6*\y)
		(3.2*\y,0.6*\y) --  (3.2*\y,0.8*\y)
		(3.6*\y,0.6*\y) --  (3.6*\y,0.8*\y)
		(3.8*\y,0.6*\y) --  (3.8*\y,0.8*\y)  
		(4.2*\y,0.6*\y) --  (4.2*\y,0.8*\y)
		(4.4*\y,0.6*\y) --  (4.4*\y,0.8*\y)  
		(4.8*\y,0.6*\y) --  (4.8*\y,0.8*\y)
		(3.2*\y,1.2*\y) --  (3.2*\y,1.4*\y)  
		(3.6*\y,1.2*\y) --  (3.6*\y,1.4*\y)
		(3.8*\y,1.2*\y) --  (3.8*\y,1.4*\y)  
		(4.2*\y,1.2*\y) --  (4.2*\y,1.4*\y)
		(4.4*\y,1.2*\y) --  (4.4*\y,1.4*\y)  
		(4.8*\y,1.2*\y) --  (4.8*\y,1.4*\y)
		(3.2*\y,1.4*\y) -- (3.2*\y,1.6*\y)
		(4.8*\y,1.4*\y) -- (4.8*\y,1.6*\y)
		(3.2*\y,1.8*\y) --  (3.2*\y,2*\y)  
		(3.6*\y,1.8*\y) --  (3.6*\y,2*\y)
		(3.8*\y,1.8*\y) --  (3.8*\y,2*\y)  
		(4.2*\y,1.8*\y) --  (4.2*\y,2*\y)
		(4.4*\y,1.8*\y) --  (4.4*\y,2*\y)  
		(4.8*\y,1.8*\y) --  (4.8*\y,2*\y);
		\draw[very thick]
		(3.1*\y,0.2*\y) --  (4.9*\y,0.2*\y)
		(3.1*\y,0.4*\y) --  (4.9*\y,0.4*\y)
		(3.1*\y,1.6*\y) --  (4.9*\y,1.6*\y)
		(3.1*\y,1.8*\y) --  (4.9*\y,1.8*\y)
		(3.1*\y,0.2*\y) --  (3.1*\y,0.4*\y)
		(3.1*\y,1.6*\y) --  (3.1*\y,1.8*\y)
		(4.9*\y,0.2*\y) --  (4.9*\y,0.4*\y)
		(4.9*\y,1.6*\y) --  (4.9*\y,1.8*\y);
		\draw (3.4*\y, 0.1*\y) node {$ a $};
		\draw (4.0*\y, 0.1*\y) node {$ a $};
		\draw (4.6*\y, 0.1*\y) node {$ b $};
		\draw (3.4*\y, 0.7*\y) node {$ S_3 $};
		\draw (4.0*\y, 0.7*\y) node {$ S_2 $};
		\draw (4.6*\y, 0.7*\y) node {$ S_1 $};
		\draw (3.4*\y, 1.3*\y) node {$ S_1 $};
		\draw (4.0*\y, 1.3*\y) node {$ S_2 $};
		\draw (4.6*\y, 1.3*\y) node {$ S_3 $};
		\draw (3.4*\y, 1.9*\y) node {$ b $};
		\draw (4.0*\y, 1.9*\y) node {$ a $};
		\draw (4.6*\y, 1.9*\y) node {$ a $};
		\draw (4.0*\y, 0.3*\y) node {$ \sigma_P $};
		\draw (4.0*\y, 1.7*\y) node {$ \sigma_Q $};
		\draw[very thick, blue] (0.2*\y, 2*\y) -- (0.2*\y, 1.7*\y)
		(1.0*\y, 2*\y) -- (1.0*\y, 1.7*\y)
		(0.5*\y, 2*\y) -- (0.5*\y, 1.7*\y)
		(0.7*\y, 2*\y) -- (0.7*\y, 1.7*\y);
		\draw[thin, blue] (0.3*\y, 2*\y) -- (0.3*\y, 1.7*\y)
		(0.4*\y, 2*\y) -- (0.4*\y, 1.7*\y)
		(0.8*\y, 2*\y) -- (0.8*\y, 1.7*\y)
		(0.9*\y, 2*\y) -- (0.9*\y, 1.7*\y);
		\draw [very thick, blue,domain=-180:0] plot ({0.6*\y + 0.4*\y*cos(\x)}, {1.7*\y + 0.4*\y*sin(\x)});
		\draw [thin, blue,domain=-180:0] plot ({0.6*\y + 0.3*\y*cos(\x)}, {1.7*\y + 0.3*\y*sin(\x)});
		\draw [thin, blue,domain=-180:0] plot ({0.6*\y + 0.2*\y*cos(\x)}, {1.7*\y + 0.2*\y*sin(\x)});
		\draw [very thick, blue,domain=-180:0] plot ({0.6*\y + 0.1*\y*cos(\x)}, {1.7*\y + 0.1*\y*sin(\x)});
		\draw[very thick, blue] (1.0*\y, 0) -- (1.0*\y, 0.3*\y)
		(1.3*\y, 0) -- (1.3*\y, 0.3*\y)
		(1.5*\y, 0) -- (1.5*\y, 0.3*\y)
		(1.8*\y, 0) -- (1.8*\y, 0.3*\y);
		\draw[thin, blue] (1.1*\y, 0) -- (1.1*\y, 0.3*\y)
		(1.2*\y, 0) -- (1.2*\y, 0.3*\y)
		(1.6*\y, 0) -- (1.6*\y, 0.3*\y)
		(1.7*\y, 0) -- (1.7*\y, 0.3*\y);
		\draw [very thick, blue,domain=180:0] plot ({1.4*\y + 0.4*\y*cos(\x)}, {0.3*\y + 0.4*\y*sin(\x)});
		\draw [thin, blue,domain=180:0] plot ({1.4*\y + 0.3*\y*cos(\x)}, {0.3*\y + 0.3*\y*sin(\x)});
		\draw [thin, blue,domain=180:0] plot ({1.4*\y + 0.2*\y*cos(\x)}, {0.3*\y + 0.2*\y*sin(\x)});
		\draw [very thick, blue,domain=180:0] plot ({1.4*\y + 0.1*\y*cos(\x)}, {0.3*\y + 0.1*\y*sin(\x)});
		\draw[very thick,blue](0.2*\y, 0) --  (1.4*\y, 2*\y)
		(0.6*\y, 0) --  (1.8*\y, 2*\y);
		\draw[thin,blue] (0.3*\y, 0) --  (1.5*\y, 2*\y)
		(0.4*\y, 0) --  (1.6*\y, 2*\y) (0.5*\y, 0) --  (1.7*\y, 2*\y);
		
		\draw[very thick] (0,2*\y) -- (2*\y,2*\y)
		(0,0) -- (2*\y,0)    (3*\y,2*\y) -- (5*\y,2*\y)    
		(3*\y,0) -- (5*\y,0)    (3*\y,0.6*\y) -- (5*\y,0.6*\y)
		(3*\y,1.4*\y) -- (5*\y,1.4*\y);

		\draw[blue] (0.2*\y, 0) node[below] {$ q^A_{s+1} $}
		(1.0*\y, 0) node[below] {$ \cdots $}
		(1.8*\y, 0) node[below] {$ q^A_{2s} $}
		(3.2*\y, 0) node[below] {$ q^A_{1} $}
		(4.0*\y, 0) node[below] {$ \cdots $}
		(4.8*\y, 0) node[below] {$ q^A_{s} $};
		
		\draw[blue] (0.2*\y, 2*\y) node[above] {$ q^A_1 $}
		(1.0*\y, 2*\y) node[above] {$ \cdots $}
		(1.8*\y, 2*\y) node[above] {$ q^A_{s} $}
		(3.2*\y, 2*\y) node[above] {$ q^A_{s+1} $}
		(4.0*\y, 2*\y) node[above] {$ \cdots $}
		(4.8*\y, 2*\y) node[above] {$ q^A_{2s} $};
		
		\draw[blue] (3.2*\y, 0.6*\y) node[below left] {\small $ q^B_1 $}
		(4.0*\y, 0.6*\y) node[below] {$ \cdots $}
		(4.8*\y, 0.6*\y) node[below right] {\small $ q^B_{s} $}
		(3.2*\y, 1.4*\y) node[above left] {\small $ q^B_{s+1} $}
		(4.0*\y, 1.4*\y) node[above] {$ \cdots $}
		(4.8*\y, 1.4*\y) node[above right] {\small $ q^B_{2s} $};
	\end{tikzpicture}
	\caption{The subdiagrams $D^I_A$ (left) and $D^I_B$ (right) of the immersed diagram $ D^I $ associated with the relator $R(X,Y)$. The regions labeled $\sigma_P$ and $\sigma_Q$ represent the permutation matchings between the corresponding endpoints.}
	\label{fig:two parts of generalized HNF}
\end{figure}
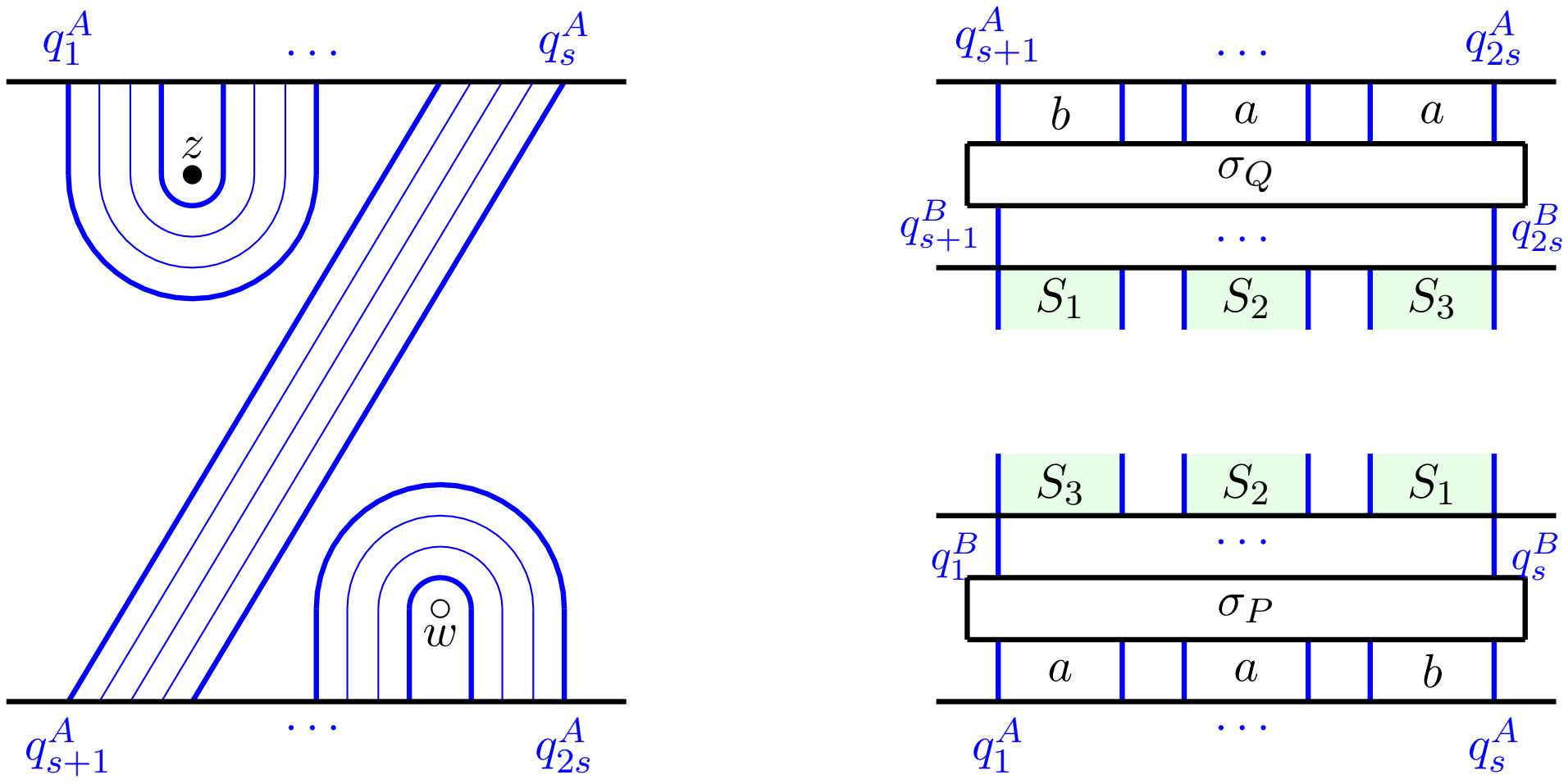

In this way, we obtain two subdiagrams $D_A^I$ and $D_B^I$ with the same arc structures as $D_A$ and $D_B$ in Figure \ref{fig:two parts of HNF}. Unlike in a formal diagram, however, the corresponding endpoints $q_i^A$ and $q_i^B$ need not be identified directly. More precisely, the matching between $q_1^A,\ldots,q_s^A$ and $q_1^B,\ldots,q_s^B$ is described by a permutation $\sigma_P$, while the matching between $q_{s+1}^A,\ldots,q_{2s}^A$ and $q_{s+1}^B,\ldots,q_{2s}^B$ is described by another permutation $\sigma_Q$. These matchings are realized by connecting arcs that may intersect in the regions labeled $\sigma_P$ and $\sigma_Q$, respectively, as illustrated in Figure \ref{fig:two parts of generalized HNF}.
We denote the resulting immersed diagram by $D^I$, with subdiagrams $D^I_A$ and $D^I_B$, and its immersed curve by $\beta^I$. By construction, $\beta^I$ is connected, and tracing it in the prescribed direction recovers the relator $R(X,Y)$, up to cyclic permutation.

As in Definition \ref{def:transition matrix}, we associate a transition matrix with the immersed diagram $D^I$, and hence with the presentation $\pi$.

\begin{mydef}\label{def:immersed transition matrix}
	Let $\pi=\langle X,Y\mid R(X,Y)\rangle$ be an admissible presentation, and let $D^I$ be its associated immersed diagram constructed above. Set $ F=\bbz [\lambda]/(\lambda^s-1) $.
	The \emph{immersed transition matrix} $M\in M_s(F)$ records the connections, heights, and tracing order of the arcs in $D^I_B$.
	Specifically, for each subword $X^{\nu_k}$, suppose that its corresponding arc in $D^I_B$, together with the endpoint matchings, gives the path
	$ q_i^A\rightarrow q_l^B
	\rightarrow q_{l'}^B
	\rightarrow q_{s+j}^A$,
	where $1\leq i,j\leq s$.
	This path is traversed in the displayed direction if $\nu_k>0$ and in the reverse direction if $\nu_k<0$.
	We define
	$ M_{ij}=|\nu_k|\lambda^k$,
	where $|\nu_k|$ records the height of the arc and $\lambda^k$ records its position in the cyclic tracing order. All other entries are zero.
\end{mydef}

Since the endpoint matchings are bijections, each row and each column of $M$ contains exactly one nonzero entry. We also call $M$ the \emph{transition matrix of the presentation} $\pi$.

The immersed transition matrix can also be computed directly from the subwords of the relator $R(X,Y)$, without explicitly constructing $D^I$. The following proposition provides such a procedure. 

\begin{prop}\label{prop:immersed transition matrix}
	Let
	$ \pi = \left<X,Y \,|\, R(X,Y)=X^{\nu_1}Y^{\epsilon_1}X^{\nu_2}Y^{\epsilon_2}\cdots X^{\nu_s}Y^{\epsilon_s}\right> $
	be an admissible presentation with $ \nu_1 > 0 $ and $ s\geq2 $. The immersed transition matrix $ M $ for $ \pi $ can be computed by the following steps:
	\begin{enumerate}[\bf S1]
		\item\label{step:block} Partition $M$ into nine submatrices:
		$$M=\mtrx{p}{M_1^{(a\times b)}&M_2^{(a\times a)}&M_3^{(a\times a)}\\M_4^{(a\times b)}&M_5^{(a\times a)}&M_6^{(a\times a)}\\M_7^{(b\times b)}&M_8^{(b\times a)}&M_9^{(b\times a)}}.$$
		For each subword $ X^{\nu_k} $, place the entry $ |\nu_k| \lambda^k$ in the submatrix determined by the sign pattern $(\nu_{k-1}, \epsilon_{k-1}, \nu_{k}, \epsilon_{k}, \nu_{k+1})$ as follows
		$$\mtrx{p}{-++-+/-+--+&&-++--/++--+&&-+++-/+---+\\
			--+-+/-+-++&&--+--/++-++&&--++-/+--++\\
			+-+-+/-+-+-&&+-+--/++-+-&&+-++-/+--+-}. $$ 
		Here the indices are taken modulo $s$. Let $M_{x_k}$ denote the submatrix containing the entry corresponding to $X^{\nu_k}$. 
		
		\item\label{step:tonext} 
		Impose the restrictions in Step \ref{step:xs} before arranging the entries. 
		Place $|\nu_1|\lambda$ in the first available position of $M_{x_1}$, excluding the positions reserved for the last entry.
		Suppose that $X^{\nu_{k-1}}$ has been assigned the local coordinates $(r_{k-1},c_{k-1})$ in $M_{x_{k-1}}$. Let $(r_k,c_k)$ be the local coordinates of $X^{\nu_k}$ in $M_{x_k}$. Determine one coordinate according to the following rules:
		\begin{itemize}
		\item If $\nu_{k-1}<0$ and $\nu_k>0$, then $r_k=a+1-r_{k-1}$.
		\item If $\nu_{k-1}>0$ and $\nu_k<0$, then $c_k=a+1-c_{k-1}$.
		\item If $\nu_{k-1}>0$ and $\nu_k>0$, then $r_k=c_{k-1}$.
		\item If $\nu_{k-1}<0$ and $\nu_k<0$, then $c_k=r_{k-1}$.
		\end{itemize}
		Choose the remaining coordinate to be the smallest unused index in the corresponding row or column group, subject to the restrictions in Step \ref{step:xs}. Here a position is available only if its row and column are both unused in the entire matrix $M$.
		
		\item\label{step:xs}
		The following positions are reserved for the last entry $X^{\nu_s}$ throughout the construction:
		\begin{itemize}
		\item If $M_{x_1}\in\{M_1,M_2,M_3\}$, reserve the last row of $M_4,M_5,M_6$.
		\item If $M_{x_1}\in\{M_4,M_5,M_6\}$, reserve the last row of $M_1,M_2,M_3$.
		\item If $M_{x_1}\in\{M_7,M_8,M_9\}$, reserve the first column of $M_1,M_4,M_7$.
		\end{itemize}
		These positions remain unavailable until the last entry is assigned. In particular, when $M_{x_1}=M_7$, the first entry is placed at $(1,2)$, rather than $(1,1)$.
	\end{enumerate}
\end{prop}

\begin{proof}
	By the sign classification in Step \ref{step:block}, the submatrix containing each entry is determined by the sign pattern of the corresponding subword. We first verify the coordinate rules and then show that the construction can be completed without premature termination. 
	
	Let $R_1,R_2,R_3$ and $C_1,C_2,C_3$ denote the row and column sets of $M$, of sizes $a,a,b$ and $b,a,a$, respectively. The arcs in $D_A^I$ induce the following endpoint pairing $\iota$:
	$$ (R_1,i) \longleftrightarrow(R_2,a+1-i),\quad
	(C_2,i) \longleftrightarrow(C_3,a+1-i),\quad
	(R_3,i) \longleftrightarrow(C_1,i).$$
	The first two are rainbow connections, while the third consists of slash lines.
	Since an arc corresponding to $X^{\nu_k}$ is traversed from its row endpoint to its column endpoint when $\nu_k>0$, and in the opposite direction when $\nu_k<0$, these pairings give
	$$ \begin{array}{c|c}
		(\operatorname{sgn}\nu_{k-1},
		\operatorname{sgn}\nu_k)&
		\text{Coordinate relation}\\
		\hline
		(-,+)&r_k=a+1-r_{k-1}\\
		(+,-)&c_k=a+1-c_{k-1}\\
		(+,+)&r_k=c_{k-1}\\
		(-,-)&c_k=r_{k-1}\\
	\end{array} $$
	which are exactly the four rules in Step \ref{step:tonext}.
	
	We now show that the arrangement cannot terminate prematurely. Let $e_k^-$ and $e_k^+$ denote the incoming and outgoing endpoints of the arc corresponding to $X^{\nu_k}$, respectively. Then
	$$ e_k^-=\iota(e_{k-1}^+),\qquad 2\leq k\leq s.$$
	Step \ref{step:xs} reserves $w=\iota(e_1^-)$ for the outgoing endpoint of the last arc.
	
	Suppose that the first $k-1$ arcs have been placed, where $2\leq k\leq s$. The used endpoints consist of $k-2$ complete $\iota$-pairs together with $e_1^-$ and $e_{k-1}^+$. Since $e_{k-1}^+\neq w=\iota(e_1^-)$, its partner
	$$ e_k^-=\iota(e_{k-1}^+) $$
	is unused. Thus, each prescribed incoming endpoint is available.

	By the sign classification, the three row sets contain $a,a,b$ entries and the three column sets contain $b,a,a$ entries, matching their respective sizes. Hence, the remaining coordinates can also be chosen from unused positions, with $w$ reserved for the last entry.
	Finally, the last arc uses $w$ to close the tracing cycle. Thus every row and column is used exactly once, and the resulting matrix is the immersed transition matrix of the immersed diagram $D^I$.
\end{proof}

\begin{remark}
	The restrictions in Step \ref{step:xs} must be imposed throughout Step \ref{step:tonext}; otherwise, the prescribed row or column may already be occupied before all entries have been arranged.
\end{remark}

\begin{example}
	Consider the admissible presentation
	$$ \langle X,Y \,|\, R(X,Y)=X_1^2\Ym\Xm_2^2\Ym X^2_3\Ym X_4\Ym X_5 \Ym \rangle.$$
	If the restrictions in Step \ref{step:xs} are ignored, the first three subwords $X_1^2, \Xm_2^2$, and $X_3^2$, are assigned to $M_8,M_3$, and $M_4$, respectively, giving the partial matrix
	$$M=\strx{ccc:c:c}{&&&&2\lambda^2\\
		\hdashline
		2\lambda^3&&&&\\
		\hdashline
		&&&2\lambda&\\&0&&&\\
		&&0&&\\}$$
	The fourth subword $X_4$ must then be placed in the first row of $\mtrx{p}{M_7&M_8&M_9}$, which is already occupied by the first entry. Consequently, the construction cannot proceed. 
	
	However, since the first entry lies in $M_8$, Step \ref{step:xs} reserves the first column of $ M_1,M_4$, and $M_7$ for the last entry. Consequently, the third entry is placed in the second column of $M_4$, allowing the fourth entry to occupy the second row of  $\mtrx{p}{M_7&M_8&M_9}$ without conflict. This illustrates why the restrictions in Step \ref{step:xs} must be imposed from the beginning.
\end{example}

Since we consider presentations up to the equivalence defined in Section \ref{sec:preliminaries}, the immersed transition matrix need not be unique. However, the submatrix containing each $X$-block depends only on its surrounding sign pattern. Thus, matrices obtained from different starting points have the same multisets of nonzero entries in corresponding submatrices, up to multiplication by a common power of $\lambda$.

\begin{example}\label{eg:M for D(3,2,27,30)}
	Consider the presentation
	$$\langle X,Y \,|\, R(X,Y)=X^6Y\Xm^7 YX^6Y\Xm^7 YX^6Y\Xm Y\Xm Y\Xm Y \rangle $$
	obtained from the standard diagram $ \mfd(3,2,27,30)$ in Example \ref{eg:D(3,2,27,30)}.
	We apply Proposition \ref{prop:immersed transition matrix} to compute its immersed transition matrix. Here $a=3, b=2 $, and $s=8$. The sign pattern associated with the first $X$-block $X^6$ is $(-,+,+,+,-) $, so the corresponding entry $6\lambda$ belongs to $M_3$ and is placed at position $(1,1)$.
	For the next block $ \Xm^7 $, the sign pattern is $(+,+,-,+,+) $, hence, $ 7\lambda^2 $ belongs to $M_5$. By the coordinate rule in Step \ref{step:tonext}, it is placed in the first row and third column of $ M_5$. 
	Continuing this procedure for the remaining $X$-blocks, we obtain
	$$M=\strx{cc:ccc:ccc}{
		&&&&&6\lambda&&\\
		&&&&&&&6\lambda^5\\
		&&&&&&6\lambda^3&\\
		\hdashline
		&&&&7\lambda^2&&&\\
		&&&7\lambda^4&&&&\\
		&1&&&&&&\\
		\hdashline
		&&\lambda^6&&&&&\\
		\lambda^7&&&&&&&\\}.$$
	The powers of $\lambda$ record the cyclic order of the eight $X$-blocks. Reading the nonzero entries of $M$ in this order recovers the original relator $R(X,Y)$, as in Example \ref{eg:D(3,2,27,30)}.
\end{example}


More generally, since the immersed diagram $D^I$ is constructed from the prescribed subwords of $R(X,Y)$, its immersed transition matrix $M$ recovers the original relator. This construction does not require the associated formal diagram to be standard or to satisfy the connectedness condition ${\ord}(C)=s$, as illustrated in the following example.

\begin{example}\label{eg:presentation with no R_N}
	Consider the presentation
	$$ \langle X,Y \,|\, X^3Y\Xm^4\Ym X^4Y\Xm Y\Xm Y \rangle, $$
	The associated parameters give the formal diagram $ D(2,1, (1,4,3), (2,2,1))$. 
	The associated permutation matrix $C$ has $ \ord C = 6 \neq 5 $.
	By Proposition \ref{thm:connected}, the $\bm{\beta}$ curve of this formal diagram is not connected. Hence, the formal diagram is not standard. Nevertheless, the immersed transition matrix of the presentation can still be obtained from Proposition \ref{prop:immersed transition matrix}, which is
	$$ M=\strx{c:cc:cc}{
		&&&3\lambda&\\
		&&4\lambda^2&&\\
		\hdashline
		&&&&4\lambda^3\\
		1&&&&\\
		\hdashline
		&\lambda^4&&&\\}.$$
	Each nonzero entry corresponds to a subword determined by the fixed arc structure in $D^I_A $. Reading the entries in tracing order gives
	\begin{align*}
		3\lambda&:\quad \Xm YX^3Y\Xm\\
		4\lambda^2&:\quad XY\Xm^4\Ym X\\
		4\lambda^3&:\quad \Xm\Ym X^4Y\Xm\\
		1\lambda^4&:\quad XY\Xm Y\Xm\\
		1&:\quad \Xm Y\Xm YX
	\end{align*}
	As in Example \ref{eg:D(3,2,27,30)}, consecutive subwords overlap at their endpoints. Removing these overlaps and starting from $X^3$, we obtain
	$$R_M(X,Y)=X^3Y\Xm^4\Ym X^4Y\Xm Y\Xm Y,$$
	which agrees with the original relator.
\end{example}

\newpage

\section{A matrix criterion for geometric presentations}\label{sec:criterionpresentation}\hfill

Let $ \pi $ be an admissible $(2,1)$-presentation. As described in Section \ref{sec:presentation2K}, we can associate with $ \pi $ a unique candidate formal diagram $ D(a,b,\vec{h},\vec{k}) $.
To determine whether $ \pi \in {\rm Im}\mff $, 
one may first determine whether the candidate formal diagram is geometric and, if so, compare its induced presentation with $ \pi $.
In this section, we provide an algebraic criterion for this comparison using transition matrices.

Let the admissible presentation $ \pi $ be of the form
$$ \pre{ X, Y \,|\, R(X, Y) = X^{\nu_1} Y^{\epsilon_1} X^{\nu_2} Y^{\epsilon_2} \cdots X^{\nu_s} Y^{\epsilon_s} }, $$
and let $ D(a,b,\vec{h},\vec{k}) $ be its associated formal diagram. 
We assume that its $ {\beta} $ curve is connected so that the transition matrix $ N $ can be obtained by Proposition \ref{prop:transition matrix}. 
Let $ M $ be the immersed transition matrix of $ \pi $.
Note that each nonzero entry of $ M $ has the form $ |\nu_i| \lambda^i $, corresponding to the subword $ X^{\nu_i}$, $ 1\leq i \leq s$; while each nonzero entry of $N$ has the form $h_k\lambda^{o_i}$, $k = 1,2,3, \ 1\leq i \leq s$, and likewise corresponds to some subword $X^{\nu_j}$, where $|\nu_j|=h_k$ and $o_i$ records the order in which the corresponding $X$-block is encountered when tracing the formal diagram. Throughout this section, the exponents of $\lambda$ are taken modulo $s$.
Therefore, if $\pi \in {\rm Im}\mff $, then, after a suitable choice of starting point, the nonzero entries of $M$ and $N$ are in one-to-one correspondence. To describe this correspondence, we partition both matrices into nine blocks according to the row sizes $(a,a,b)$ and column sizes $(b,a,a)$, writing
$$M=\begin{pmatrix}
	M_1&M_2&M_3\\
	M_4&M_5&M_6\\
	M_7&M_8&M_9
\end{pmatrix},
\qquad
N=\begin{pmatrix}
	N_1&N_2&N_3\\
	N_4&N_5&N_6\\
	N_7&N_8&N_9
\end{pmatrix}. $$
The following lemma establishes the relationship between the corresponding entries of these matrices.


\begin{lemma}\label{lm:different items}
	Let $ M $ and $ N $ be the immersed transition matrix and the transition matrix associated with a geometric admissible $(2,1)$-presentation $ \pi \in {\rm Im}\mff $, respectively. Then the nonzero entries of each matrix are pairwise distinct; moreover, there exists an integer $l$, $0\le l<s$, such that the multisets of nonzero entries of $\lambda^l M_i$ and $N_i$ agree for every $ 1 \leq i \leq 9 $.
\end{lemma}
\begin{proof}
	The nonzero entries of each matrix are distinct, as they are of the forms $|\nu_i|\lambda^i$ and $h_k\lambda^{o_i}$, respectively, with exponents distinct modulo $s$.
	
	Since $\pi$ is geometric and both constructions use the orientation with positive algebraic intersection number, they yield the same cyclic sequence of $X$-blocks, up to a cyclic shift. 
	Each $X$-block corresponds to a nonzero entry in both $M$ and $N$, with the same coefficient.
	Moreover, the submatrix containing each entry is determined by the signs of the five consecutive terms
	$$ (\nu_{i-1}, \epsilon_{i-1}, \nu_i, \epsilon_i, \nu_{i+1}), $$
	which determine the types of the adjacent arcs in $D_A$. Hence, corresponding entries in $M$ and $N$ belong to the same submatrix.
	The exponents of $\lambda$ record the order in which the $X$-blocks are encountered. Since the two constructions may use different starting points in the same cyclic sequence, their indices differ by a fixed cyclic shift $l$ modulo $s$. Thus, corresponding entries differ by the common factor $\lambda^l$. Consequently, the multisets of nonzero entries of  $\lambda^l M_i$ and $N_i$ agree for every $ 1 \leq i \leq 9 $.
\end{proof}

\begin{mydef}\label{def:torquenumber}
	Let $ M $ and $ N $ be the immersed transition matrix and the transition matrix associated with an admissible $(2,1)$-presentation $ \pi $ whose candidate formal diagram has connected $\beta$ curve. We call an integer $l$, $0\le l<s$, a \emph{torque number} from $M$ to $N$ if the multisets of nonzero entries of $\lambda^lM_i$ and $N_i$ coincide for every $1 \leq i \leq 9 $.
\end{mydef}

By definition, the torque number can be determined by comparing the nonzero entries of $\lambda^lM_i$ and $ N_i $ for all $1 \leq i \leq 9 $. Indeed, only a few items need to be compared.

Note that the nonzero elements in $ N $ are of the form $ h_k\lambda^{o_i} $. Let $n_k$, $(1\le k\le3)$ be the sum of the exponents of all nonzero entries in $N$ whose coefficients are equal to $h_k$. In particular, if $h_1=h_3=1$, all entries with this common coefficient are included in the computations of both $n_1$ and $n_3$. Let $n_a$ and $n_b$ denote the sums of the exponents of the nonzero entries in the first $a$ rows and the last $b$ rows of $N$, respectively. Define $ m_k, \ (1\le k\le 3) $, $m_a$ and $m_b$ similarly for $M$.

Then the torque number $ l $ satisfies the following Equation \eqref{eq:torque number}.

\begin{prop}\label{prop:torque number}
	Let $ \pi \in {\rm Im}\mff $, and let $M$ and $N$ be its associated immersed transition matrix and transition matrix, respectively. If all $h_k$ are distinct, then the torque number $l$ from $M$ to $N$ is the unique solution of the following system of congruences:
	\begin{align}\label{eq:torque number}
		\begin{cases}
			k_1l=n_1-m_1\ & \pmod s,\\
			k_2l=n_2-m_2 & \pmod s,\\
			k_3l=n_3-m_3 & \pmod s,\\
			a l=n_a-m_a & \pmod s,\\
			b l=n_b-m_b & \pmod s.
		\end{cases}
	\end{align}
	If $h_1=h_3=1$, the first and third congruences are replaced by
	$$ (k_1+k_3)l\equiv n_1-m_1\pmod{s}. $$
	In this case, the solution is unique whenever $\gcd(a,b,k_1+k_3,k_2)=1$. 
\end{prop}
\begin{proof}
	By Lemma \ref{lm:different items}, the torque number $l$ exists.
	
	Suppose that $ h_1,h_2,h_3$ are pairwise distinct.
	The $k_1$ $X$-blocks of length $h_1$ in the relator $R(X,Y)$ correspond bijectively to the nonzero entries with coefficient $|h_1|$ in both $M$ and $N$. 
	Since corresponding entries differ by the factor $\lambda^l$, the products of these entries satisfy
	$$ |h_1|^{k_1}\lambda^{m_1}\cdot\lambda^{k_1l}
	=|h_1|^{k_1}\lambda^{n_1}, $$
	which gives
	$$ k_1l+m_1\equiv n_1\pmod{s}. $$
	The same argument for $X^{\pm h_2}$ and $ X^{\pm h_3}$ yields
	$$ k_il+m_i\equiv n_i\pmod{s},
	\qquad i=2,3. $$
	If $h_1=h_3=1$, all $k_1+k_3$ subwords $X^{\pm1}$ are counted together. Their corresponding entries satisfy $ \lambda^{m_1}\cdot\lambda^{(k_1+k_3)l}
	=\lambda^{n_1} $, which yields
	$$ (k_1+k_3)l+m_1\equiv n_1\pmod{s}. $$
	The congruence corresponding to $h_2$ remains unchanged.
	
	Next, by definition, $m_a$ and $n_a$ are the sums of the exponents of $\lambda$, taken modulo $s$, of the nonzero entries in the first $a$ rows of $M$ and $ N $ respectively. 
	The corresponding entries differ by the factor $\lambda^l$, and their products differ by $\lambda^{al}$. Hence,
	$$ al+m_a\equiv n_a\pmod{s}. $$
	Similarly, comparing the nonzero entries in the last $b$ rows gives
	$$ bl+m_b\equiv n_b\pmod{s}. $$
	Thus the torque number satisfies the stated system of congruences.
	
	Finally, suppose that $ h_1,h_2,h_3$ are pairwise distinct. Recall that by Corollary \ref{cor:gcd(K_1,K_3)=gcd(n,d)} and Proposition \ref{cor:gcd(a,b,c,K_1,K_3)=1},
	$$\gcd(a,b,k_1,k_2,k_3)= \gcd(a,b,\gcd(n,d,s)) = \gcd(a,b,n,d) = \gcd(a,b,c,d) = 1 $$
	holds for the geometric diagram under consideration.
	Therefore, the system of congruences has a unique solution modulo $s$. 
	The unique representative $l$ satisfying $0\le l<s$ is precisely the torque number.
	
	When $h_1=h_3=1$, suppose that $l$ and $l'$ are two solutions of the modified system. Then
	$$ u(l-l')\equiv0\pmod s $$
	for every $ u\in\{a,b,k_1+k_3,k_2\} $. If $\gcd(a,b,k_1+k_3,k_2)=1$, then $l\equiv l'\pmod s$. Thus the solution is unique modulo $s$.
\end{proof}

Proposition \ref{prop:torque number} provides a method for determining possible torque numbers from $M$ and $N$. For each such value, we can construct matrices $P$ and $Q$ describing the possible row and column permutations relating $\lambda^l M$ to $N$.

\begin{lemma}\label{lm:P,Q expression from M,N}
	Let $\bm{1}_s=(1,1,\cdots,1)_s$. For an integer $l$, $0\le l<s$, define $P, \ Q \in M_s(\bbz) $ by
	$$(P)_{i,j}=\begin{cases}
		1,\ &(\lambda^lM\bm{1}_s^T)_{i}=(N\bm{1}_s^T)_{j},\\ 0,&(\lambda^lM\bm{1}_s^T)_{i}\ne(N\bm{1}_s^T)_{j},
		\end{cases} \qquad
		(Q)_{i,j}=\begin{cases}
		1,\ &(\lambda^lM^T\bm{1}_s^T)_{j}=(N^T\bm{1}_s^T)_{i},\\ 0,&(\lambda^lM^T\bm{1}_s^T)_{j}\ne(N^T\bm{1}_s^T)_{i},
		\end{cases}. $$
	Then $\lambda^lM=PNQ$ if and only if $P$, $Q$ are non-degenerate.
\end{lemma}
\begin{proof}
	The key point is that each row and column of $M$ and $N$ contains exactly one nonzero entry, and these entries are pairwise distinct. Hence, by definition, each row and column of $P$ and $Q$ contains at most one nonzero entry, which is $1$.
	
	Suppose that $\lambda^lM=PNQ$. Since $\lambda^lM$ has no zero rows or columns, neither $P$ nor $Q$ can have a zero row or column. Thus $P$ and $Q$ are permutation matrices and hence non-degenerate.
	
	Conversely, suppose that $P$ and $Q$ are non-degenerate. Then each row and column of  $P$ and $Q$ contains exactly one nonzero entry, so both are permutation matrices. By their definitions, 
	$$ \lambda^lM\mathbf1_s^T=PN\mathbf1_s^T,
	\quad
	\lambda^lM^T\mathbf1_s^T=Q^TN^T\mathbf1_s^T. $$
	Since $P$ and $Q$ are permutation matrices, these equations imply
	\begin{equation}\label{eq:lambda^lM=PNQ}
		\begin{cases}
			\lambda^lM\bm{1}_s^T=PNQ\bm{1}_s^T,\\
			\lambda^l\bm{1}_sM=\bm{1}_sPNQ.
		\end{cases}
	\end{equation}
	Thus $\lambda^lM$ and $PNQ$ have the same row and column sums. Since each matrix has exactly one nonzero entry in every row and column, and all these entries are distinct, their positions and values are uniquely determined by these sums. Therefore,
	$$ \lambda^lM=PNQ. $$
\end{proof}

We can now establish a criterion for geometric presentations in terms of $M$, $N$ and $l$.

\begin{thm}\label{thm:criterion for hnf}
	Let
	$$ \pi=\langle X,Y \,|\, R(X,Y)=X^{\nu_1}Y^{\epsilon_1}\cdots X^{\nu_s}Y^{\epsilon_s}\rangle $$
	be an admissible $(2,1)$-presentation, and let $ D(a,b,\vec{h},\vec{k})$ be its associated formal diagram with connected $ \beta$ curve.
	Let $M$ and $ N $ be the immersed transition matrix and the transition matrix, respectively.
	Then $\pi$ is geometric if and only if there exists an integer $l$, $0\le l<s$, satisfying the system of congruences \eqref{eq:torque number} in Proposition \ref{prop:torque number} (with the stated modification when $h_1=h_3=1$), and the following conditions:
	\begin{enumerate}
		\item The matrices $ P,Q\in M_s(\bbz)$, defined by
		\begin{equation}\label{eq:expression of P,Q}
			(P)_{i,j}=\begin{cases}
				1,\ &(\lambda^lM\bm{1}_s^T)_{i}=(N\bm{1}_s^T)_{j},\\ 0,&(\lambda^lM\bm{1}_s^T)_{i}\ne(N\bm{1}_s^T)_{j},
			\end{cases}\qquad (Q)_{i,j}=\begin{cases}
				1, \ &(\lambda^lM^T\bm{1}_s^T)_{j}=(N^T\bm{1}_s^T)_{i},\\ 0,&(\lambda^lM^T\bm{1}_s^T)_{j}\ne(N^T\bm{1}_s^T)_{i},
			\end{cases}
		\end{equation}
		are non-degenerate.
		
		\item The matrices $P$ and $Q$ have the block structures
		$$P=\mtrx{p}{P_1^{(a\times a)}&&\\&P_2^{(a\times a)}&\\&&P_3^{(b\times b)}},\quad Q=\mtrx{p}{Q_1^{(b\times b)}&&\\&Q_2^{(a\times a)}&\\&&Q_3^{(a\times a)}}$$
		where $ P_1,P_2,Q_2,Q_3$ are $a\times a$ matrices and $P_3,Q_1$ are $b\times b$ matrices, satisfying
		\begin{equation}\label{eq:criterion}
			P_1=J_aP_2J_a,\quad Q_3=J_aQ_2J_a,\quad P_3Q_1=I_b,
		\end{equation}
		where $J_a=\mtrx{p}{&&1\\&\iddots&\\1&&}_{a\times a}$.
	\end{enumerate}

\end{thm}
\begin{proof}
	Suppose the presentation $ \pi $ is geometric. By Lemma \ref{lm:different items} and Proposition \ref{prop:torque number}, there exists an integer $l$ satisfying the required congruences \eqref{eq:torque number} and the blockwise matching condition. By Lemma \ref{lm:P,Q expression from M,N}, there is a unique pair of permutation matrices $ P,Q $, defined by \eqref{eq:expression of P,Q}, such that
	$$ \lambda^lM=PNQ. $$
	Moreover, $P$ and $Q$ have the stated block structures.
	
	Since the corresponding nonzero entries of $\lambda^lM$ and $N$ agree, we can label the lines in $D_B$ and $D^I_B$ accordingly. 
	Thus, after matching the corresponding arcs, the immersed subdiagram $D_B^I$ can be represented as $D_P\cup D_B\cup D_Q$, as shown in Figure \ref{fig:three parts of Dhat_B},
	where $D_P$ and $D_Q$ represent the permutations $P$ and $Q$, respectively.	
	\begin{figure}[htbp]
    	\centering
    	\begin{tikzpicture}
    		\def\y{2.25}
    		\draw[draw = none, fill = green!10]
    		(0.2*\y,1*\y) --  (0.2*\y,1.4*\y)  -- (0.6*\y,1.4*\y)
    		-- (0.6*\y,1*\y);
    		\draw[draw = none, fill = green!10]
    		(0.8*\y,1*\y) --  (0.8*\y,1.4*\y)  -- (1.2*\y,1.4*\y)
    		-- (1.2*\y,1*\y);
    		\draw[draw = none, fill = green!10]
    		(1.4*\y,1*\y) --  (1.4*\y,1.4*\y)  -- (1.8*\y,1.4*\y)
    		-- (1.8*\y,1*\y);
    		\draw[draw = none, fill = green!10]
    		(0.2*\y,1.6*\y) --  (0.2*\y,2*\y)  -- (0.6*\y,2*\y)
    		-- (0.6*\y,1.6*\y);
    		\draw[draw = none, fill = green!10]
    		(0.8*\y,1.6*\y) --  (0.8*\y,2*\y)  -- (1.2*\y,2*\y)
    		-- (1.2*\y,1.6*\y);
    		\draw[draw = none, fill = green!10]
    		(1.4*\y,1.6*\y) --  (1.4*\y,2*\y)  -- (1.8*\y,2*\y)
    		-- (1.8*\y,1.6*\y);
    		\draw[very thick,blue]
    		(0.2*\y,0) --  (0.2*\y,0.2*\y)
    		(0.6*\y,0) --  (0.6*\y,0.2*\y)
    		(0.8*\y,0) --  (0.8*\y,0.2*\y)  
    		(1.2*\y,0) --  (1.2*\y,0.2*\y)
    		(1.4*\y,0) --  (1.4*\y,0.2*\y)  
    		(1.8*\y,0) --  (1.8*\y,0.2*\y)
    		(0.2*\y,0.4*\y) --  (0.2*\y,0.6*\y)
    		(0.6*\y,0.4*\y) --  (0.6*\y,0.6*\y)
    		(0.8*\y,0.4*\y) --  (0.8*\y,0.6*\y)  
    		(1.2*\y,0.4*\y) --  (1.2*\y,0.6*\y)
    		(1.4*\y,0.4*\y) --  (1.4*\y,0.6*\y)  
    		(1.8*\y,0.4*\y) --  (1.8*\y,0.6*\y)
    		(0.2*\y,1*\y) --  (0.2*\y,1.4*\y)
    		(0.6*\y,1*\y) --  (0.6*\y,1.4*\y)
    		(0.8*\y,1*\y) --  (0.8*\y,1.4*\y)  
    		(1.2*\y,1*\y) --  (1.2*\y,1.4*\y)
    		(1.4*\y,1*\y) --  (1.4*\y,1.4*\y)  
    		(1.8*\y,1*\y) --  (1.8*\y,1.4*\y)
    		(0.2*\y,1.6*\y) --  (0.2*\y,2*\y)  
    		(0.6*\y,1.6*\y) --  (0.6*\y,2*\y)
    		(0.8*\y,1.6*\y) --  (0.8*\y,2*\y)  
    		(1.2*\y,1.6*\y) --  (1.2*\y,2*\y)
    		(1.4*\y,1.6*\y) --  (1.4*\y,2*\y)  
    		(1.8*\y,1.6*\y) --  (1.8*\y,2*\y)
    		(0.2*\y,2.4*\y) --  (0.2*\y,2.6*\y)  
    		(0.6*\y,2.4*\y) --  (0.6*\y,2.6*\y)
    		(0.8*\y,2.4*\y) --  (0.8*\y,2.6*\y)  
    		(1.2*\y,2.4*\y) --  (1.2*\y,2.6*\y)
    		(1.4*\y,2.4*\y) --  (1.4*\y,2.6*\y)  
    		(1.8*\y,2.4*\y) --  (1.8*\y,2.6*\y)
    		(0.2*\y,2.8*\y) --  (0.2*\y,3*\y)  
    		(0.6*\y,2.8*\y) --  (0.6*\y,3*\y)
    		(0.8*\y,2.8*\y) --  (0.8*\y,3*\y)  
    		(1.2*\y,2.8*\y) --  (1.2*\y,3*\y)
    		(1.4*\y,2.8*\y) --  (1.4*\y,3*\y)  
    		(1.8*\y,2.8*\y) --  (1.8*\y,3*\y);
    		\draw[thick]
    		(0.15*\y,0.2*\y) --  (0.65*\y,0.2*\y)
    		(0.15*\y,0.4*\y) --  (0.65*\y,0.4*\y)
    		(0.75*\y,0.2*\y) --  (1.25*\y,0.2*\y)
    		(0.75*\y,0.4*\y) --  (1.25*\y,0.4*\y)
    		(1.35*\y,0.2*\y) --  (1.85*\y,0.2*\y)
    		(1.35*\y,0.4*\y) --  (1.85*\y,0.4*\y)
    		(0.15*\y,2.6*\y) --  (0.65*\y,2.6*\y)
    		(0.15*\y,2.8*\y) --  (0.65*\y,2.8*\y)
    		(0.75*\y,2.6*\y) --  (1.25*\y,2.6*\y)
    		(0.75*\y,2.8*\y) --  (1.25*\y,2.8*\y)
    		(1.35*\y,2.6*\y) --  (1.85*\y,2.6*\y)
    		(1.35*\y,2.8*\y) --  (1.85*\y,2.8*\y)
    		(0.15*\y,0.2*\y) --  (0.15*\y,0.4*\y)
    		(0.15*\y,2.6*\y) --  (0.15*\y,2.8*\y)
    		(0.65*\y,0.2*\y) --  (0.65*\y,0.4*\y)
    		(0.65*\y,2.6*\y) --  (0.65*\y,2.8*\y)
    		(0.75*\y,0.2*\y) --  (0.75*\y,0.4*\y)
    		(0.75*\y,2.6*\y) --  (0.75*\y,2.8*\y)
    		(1.25*\y,0.2*\y) --  (1.25*\y,0.4*\y)
    		(1.25*\y,2.6*\y) --  (1.25*\y,2.8*\y)
    		(1.35*\y,0.2*\y) --  (1.35*\y,0.4*\y)
    		(1.35*\y,2.6*\y) --  (1.35*\y,2.8*\y)
    		(1.85*\y,0.2*\y) --  (1.85*\y,0.4*\y)
    		(1.85*\y,2.6*\y) --  (1.85*\y,2.8*\y);
    		\draw (0.4*\y, 0.1*\y) node {$ a $};
    		\draw (1.0*\y, 0.1*\y) node {$ a $};
    		\draw (1.6*\y, 0.1*\y) node {$ b $};
    		\draw (0.4*\y, 0.5*\y) node {$ a $};
    		\draw (1.0*\y, 0.5*\y) node {$ a $};
    		\draw (1.6*\y, 0.5*\y) node {$ b $};
    		\draw (0.4*\y, 1.2*\y) node {$ S_3 $};
    		\draw (1.0*\y, 1.2*\y) node {$ S_2 $};
    		\draw (1.6*\y, 1.2*\y) node {$ S_1 $};
    		\draw (0.4*\y, 1.8*\y) node {$ S_1 $};
    		\draw (1.0*\y, 1.8*\y) node {$ S_2 $};
    		\draw (1.6*\y, 1.8*\y) node {$ S_3 $};
    		\draw (0.4*\y, 2.5*\y) node {$ b $};
    		\draw (1.0*\y, 2.5*\y) node {$ a $};
    		\draw (1.6*\y, 2.5*\y) node {$ a $};
    		\draw (0.4*\y, 2.9*\y) node {$ b $};
    		\draw (1.0*\y, 2.9*\y) node {$ a $};
    		\draw (1.6*\y, 2.9*\y) node {$ a $};
    		\draw (0.4*\y, 0.3*\y) node {$ \sigma_{P_1} $};
    		\draw (1.0*\y, 0.3*\y) node {$ \sigma_{P_2} $};
    		\draw (1.6*\y, 0.3*\y) node {$ \sigma_{P_3} $};
    		\draw (0.4*\y, 2.7*\y) node {$ \sigma_{Q_1} $};
    		\draw (1.0*\y, 2.7*\y) node {$ \sigma_{Q_2} $};
    		\draw (1.6*\y, 2.7*\y) node {$ \sigma_{Q_3} $};
    		
    		
    		
    		\draw[very thick] (0,0*\y) -- (2*\y,0*\y)
    		(0,0.6*\y) -- (2*\y,0.6*\y)
    		(0,1*\y) -- (2*\y,1*\y)
    		(0,2*\y) -- (2*\y,2*\y)
    		(0,2.4*\y) -- (2*\y,2.4*\y)
    		(0,3*\y) -- (2*\y,3*\y);
    		
    		\draw[blue] 
    		(0.2*\y, 0) node[below] {$ p'_{1} $}
    		(1.0*\y, 0) node[below] {$ \cdots $}
    		(1.8*\y, 0) node[below] {$ p'_{s} $};
    		
    		\draw[blue]
    		(0.2*\y, 3*\y) node[above] {$ p'_{s+1} $}
    		(1.0*\y, 3*\y) node[above] {$ \cdots $}
    		(1.8*\y, 3*\y) node[above] {$ p'_{2s} $};
    		
    		\draw[blue] (0.2*\y, 0.8*\y) node {$ p_1 $}
    		(1.0*\y, 0.8*\y) node {$ \cdots $}
    		(1.8*\y, 0.8*\y) node {$ p_{s} $}
    		(0.2*\y, 2.2*\y) node {$ p_{s+1} $}
    		(1.0*\y, 2.2*\y) node {$ \cdots $}
    		(1.8*\y, 2.2*\y) node {$ p_{2s} $};
    		
    		\draw (2.0*\y, 0.3*\y) node[right] {$D_P$};
    		\draw (2.0*\y, 1.5*\y) node[right] {$D_B$};
    		\draw (2.0*\y, 2.7*\y) node[right] {$D_Q$};

    	\end{tikzpicture}
    	\caption{Decomposition of $D^I_B$ into three parts: $D_P$, $D_B$ and $D_Q$, arranged from bottom to top.}
    	\label{fig:three parts of Dhat_B}
    \end{figure}
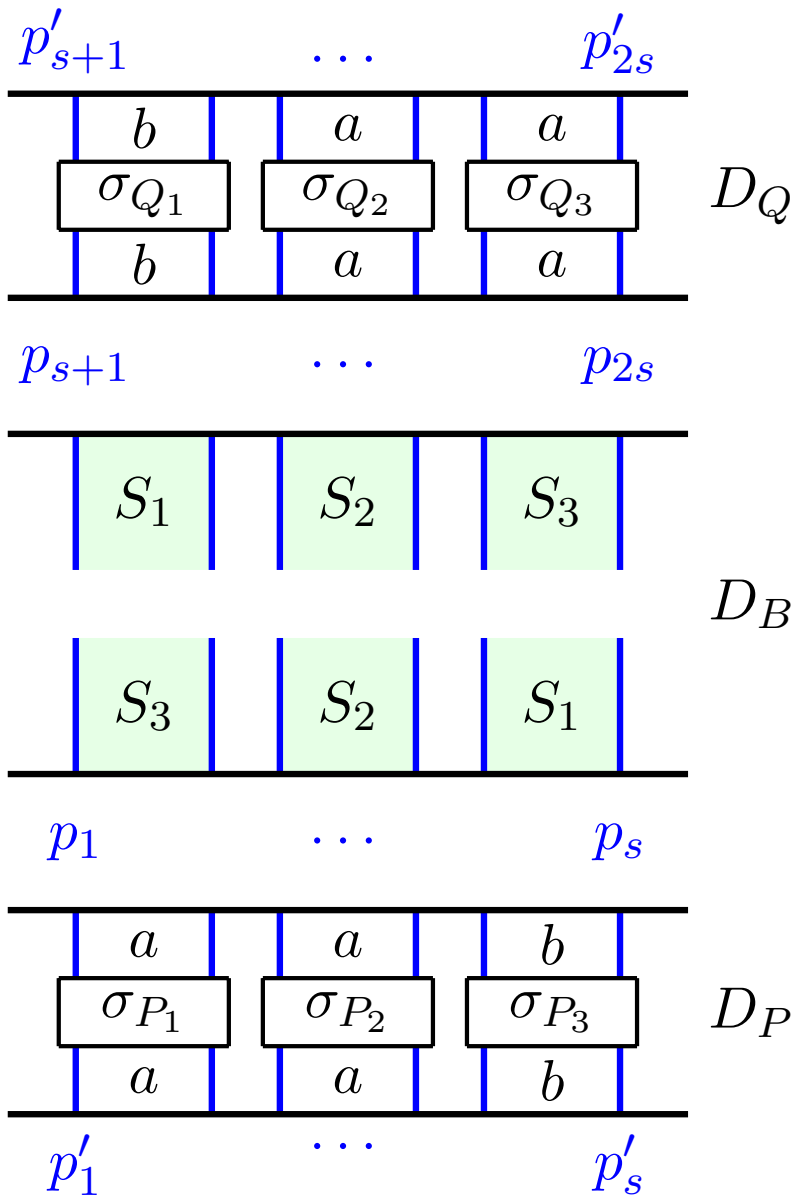

	Since both constructions yield the same cyclic relator, the correspondence between their $X$-blocks preserves the adjacent arcs in $D_A$. Hence the endpoint pairings in $D_A$ and $D_Q\cup D_A^I\cup D_P$ agree.
	Moving the permutation rectangles into $ D^I_A$, as illustrated in Figure \ref{fig:resolve intersections of generalized HNF},
	\begin{figure}[htbp]
    	\centering
    	\begin{tikzpicture}
    		\def\y{2.5}
    		
    		\draw (1.5*\y,0.5*\y) circle(0.07) node[below] {$ w $};
    		\draw[fill=black] (0.5*\y,1.5*\y) circle(0.07) node[above] {$ z $};
    		
    		\draw[very thick, blue] (0.2*\y, 2*\y) -- (0.2*\y, 1.9*\y)
    		(0.6*\y, 2*\y) -- (0.6*\y, 1.5*\y)
    		(0.4*\y, 2*\y) -- (0.4*\y, 1.9*\y)
    		(0.8*\y, 2*\y) -- (0.8*\y, 1.5*\y)
    		(0.2*\y, 1.7*\y) -- (0.2*\y, 1.5*\y)
    		(0.4*\y, 1.7*\y) -- (0.4*\y, 1.5*\y);
    		\draw[thin, blue] (0.3*\y, 2*\y) -- (0.3*\y, 1.9*\y)
    		(0.3*\y, 1.7*\y) -- (0.3*\y, 1.5*\y)
    		(0.7*\y, 2*\y) -- (0.7*\y, 1.5*\y);
    		\draw [very thick, blue,domain=-180:0] plot ({0.5*\y + 0.3*\y*cos(\x)}, {1.5*\y + 0.3*\y*sin(\x)});
    		\draw [thin, blue,domain=-180:0] plot ({0.5*\y + 0.2*\y*cos(\x)}, {1.5*\y + 0.2*\y*sin(\x)});
    		\draw [very thick, blue,domain=-180:0] plot ({0.5*\y + 0.1*\y*cos(\x)}, {1.5*\y + 0.1*\y*sin(\x)});
    		\draw [very thick] (0.1*\y,1.7*\y) -- (0.5*\y,1.7*\y)
    		(0.1*\y,1.9*\y) -- (0.5*\y,1.9*\y)
    		(0.1*\y,1.7*\y) -- (0.1*\y,1.9*\y)
    		(0.5*\y,1.7*\y) -- (0.5*\y,1.9*\y);
    		\draw (0.3*\y, 1.8*\y) node {$ \sigma_{P_a} $};
    		\draw[very thick, blue] (1.2*\y, 0) -- (1.2*\y, 0.5*\y)
    		(1.4*\y, 0) -- (1.4*\y, 0.5*\y)
    		(1.6*\y, 0) -- (1.6*\y, 0.1*\y)
    		(1.8*\y, 0) -- (1.8*\y, 0.1*\y)
    		(1.6*\y, 0.3*\y) -- (1.6*\y, 0.5*\y)
    		(1.8*\y, 0.3*\y) -- (1.8*\y, 0.5*\y);
    		\draw[thin, blue] (1.3*\y, 0) -- (1.3*\y, 0.5*\y)
    		(1.7*\y, 0.3*\y) -- (1.7*\y, 0.5*\y)
    		(1.7*\y, 0) -- (1.7*\y, 0.1*\y);
    		\draw [very thick, blue,domain=180:0] plot ({1.5*\y + 0.3*\y*cos(\x)}, {0.5*\y + 0.3*\y*sin(\x)});
    		\draw [thin, blue,domain=180:0] plot ({1.5*\y + 0.2*\y*cos(\x)}, {0.5*\y + 0.2*\y*sin(\x)});
    		\draw [very thick, blue,domain=180:0] plot ({1.5*\y + 0.1*\y*cos(\x)}, {0.5*\y + 0.1*\y*sin(\x)});
    		\draw [very thick] (1.5*\y,0.1*\y) -- (1.9*\y,0.1*\y)
    		(1.5*\y,0.3*\y) -- (1.9*\y,0.3*\y)
    		(1.5*\y,0.1*\y) -- (1.5*\y,0.3*\y)
    		(1.9*\y,0.1*\y) -- (1.9*\y,0.3*\y);
    		\draw (1.7*\y, 0.2*\y) node {$ \sigma_{Q_a} $};
    		\draw[very thick,blue](0.2*\y, 0) --  (0.8*\y, 0.9*\y)
    		(0.8*\y, 1.1*\y) --  (1.4*\y, 2*\y)
    		(0.6*\y, 0) --  (1.2*\y, 0.9*\y)
    		(1.2*\y, 1.1*\y) --  (1.8*\y, 2*\y);
    		\draw[thin,blue] (0.3*\y, 0) --  (0.9*\y, 0.9*\y)
    		(0.9*\y, 1.1*\y) --  (1.5*\y, 2*\y)
    		(0.4*\y, 0) --  (1.0*\y, 0.9*\y)
    		(1.0*\y, 1.1*\y) --  (1.6*\y, 2*\y) 
    		(0.5*\y, 0) --  (1.1*\y, 0.9*\y)
    		(1.1*\y, 1.1*\y) --  (1.7*\y, 2*\y);
    		\draw [very thick] (0.6*\y,0.9*\y) -- (1.4*\y,0.9*\y)
    		(0.6*\y,1.1*\y) -- (1.4*\y,1.1*\y)
    		(0.6*\y,0.9*\y) -- (0.6*\y,1.1*\y)
    		(1.4*\y,0.9*\y) -- (1.4*\y,1.1*\y);
    		\draw (1.0*\y, 1*\y) node {$ \sigma_{P_3}\circ\sigma_{Q_1} $};
    		
    		\draw[very thick] (0*\y,2*\y) -- (2*\y,2*\y)
    		(0*\y,0) -- (2*\y,0);

    		\draw[blue] (0.2*\y, 0) node[below] {$ p_{s+1} $}
    		(1.0*\y, 0) node[below] {$ \cdots $}
    		(1.8*\y, 0) node[below] {$ p_{2s} $};
    		
    		\draw[blue] (0.2*\y, 2*\y) node[above] {$ p_1 $}
    		(1.0*\y, 2*\y) node[above] {$ \cdots $}
    		(1.8*\y, 2*\y) node[above] {$ p_{s} $};

    	\end{tikzpicture}
    	\caption{The combined diagram $D_Q\cup D^I_A\cup D_P$. Here $\sigma_{P_a}$ is obtained by composing $\sigma_{P_1}$ and $\sigma_{P_2}$, 
    	and $\sigma_{Q_a}$ by composing $\sigma_{Q_2}$ and $\sigma_{Q_3}$, taking into account the reversal of endpoint order.}
    	\label{fig:resolve intersections of generalized HNF}
    \end{figure}
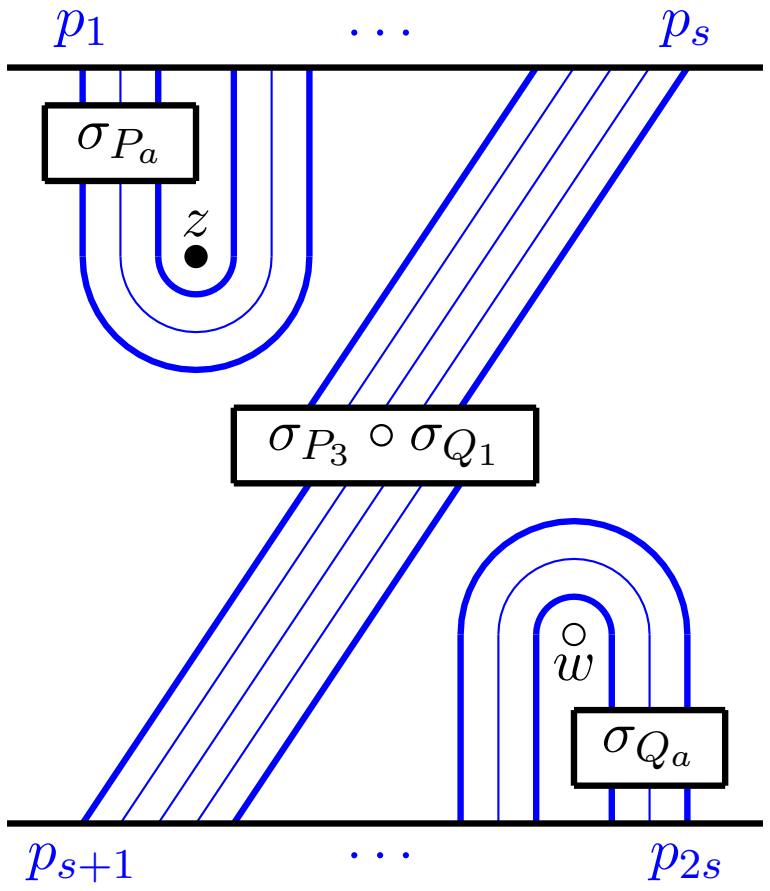
	gives
	$$P_a=P_1^TJ_aP_2J_a=I_a,\qquad Q_a=Q_3J_aQ_2^TJ_a=I_a,\qquad Q_1P_3=I_b, $$
	which are equivalent to Equation \eqref{eq:criterion}.
	
	Conversely, suppose that there exists an integer $l$ satisfying the stated conditions. By Lemma \ref{lm:P,Q expression from M,N}, $\lambda^lM=PNQ$, and hence
	$$ N=\lambda^lP^TMQ^T. $$
	
	Let $R_M(X,Y)$ denote the relator read from $M$. Multiplication by $\lambda^l$ only changes the starting point in the cyclic relator. 
	Moreover, the block structures of $P,Q$ and the relations in \eqref{eq:criterion} ensure that the endpoint pairings in $D^I_A$ are preserved under these permutations. By the following Lemma \ref{lm:samerelator}, the relator read from $ P^TMQ^T$ is cyclically conjugate to $R_M(X,Y)$.
	Consequently, the relator $R_N(X,Y)$ read from $N$ is cyclically conjugate to $R_M(X,Y)=R(X,Y)$.
	Since $N$ is the transition matrix of the associated formal diagram with connected $\beta$, this diagram yields the given relator. Moreover, its algebraic intersection number is $\sum_{i=1}^s\nu_i=p>0$. Hence the diagram is geometric, and therefore $ \pi\in {\rm Im}\mff $.
\end{proof}
	
\begin{lemma}\label{lm:samerelator}
	Suppose that $P$ and $Q$ are permutation matrices with the block structures given in Theorem \ref{thm:criterion for hnf}, satisfying Equation \eqref{eq:criterion}. Then the relators read from $P^TMQ^T$ and $M$ are conjugate.
\end{lemma}
\begin{proof}
	Let $h_i\lambda^k$ and $h_j\lambda^{k\pm1}$ be two nonzero entries of $M$ whose corresponding arcs are connected by an arc in $D_A^I$. Denote their local coordinates in the respective submatrices by $(r_k,c_k)$ and $(r_{k\pm1},c_{k\pm1})$, and those of the corresponding entries in $P^TMQ^T$ by $(r'_k,c'_k)$ and $(r'_{k\pm1},c'_{k\pm1})$, respectively.
	
	Recall the endpoint pairing $\iota$ in the proof of Proposition \ref{prop:immersed transition matrix}. According to the type of the connecting arc in $D_A^I$, we consider the following three cases, interchanging the two entries if necessary.
	
	\begin{itemize}
		\item The two arcs are connected by a rainbow joining their column endpoints in $C_2$ and $C_3$, respectively. Then
		$$ c_k+c_{k\pm1}=a+1. $$
		Since $Q_3=J_aQ_2J_a$, we have
		$$ \begin{aligned}
			c'_k+c'_{k\pm1}
			&=\sigma_{Q_2^T}(c_k)
			+\sigma_{Q_3^T}(c_{k\pm1})\\
			&=\sigma_{J_aQ_3^TJ_a}(c_k)
			+\sigma_{Q_3^T}(c_{k\pm1})\\
			&=a+1-\sigma_{Q_3^T}(a+1-c_k)
			+\sigma_{Q_3^T}(c_{k\pm1})\\
			&=a+1.
		\end{aligned} $$
		
		\item The two arcs are connected by a rainbow joining their row endpoints in $R_1$ and $R_2$, respectively. Then
		$$ r_k+r_{k\pm1}=a+1. $$
		Since $P_1=J_aP_2J_a$, we have
		$$ \begin{aligned}
			r'_k+r'_{k\pm1}
			&=\sigma_{P_1}(r_k)
			+\sigma_{P_2}(r_{k\pm1})\\
			&=\sigma_{P_1}(r_k)
			+\sigma_{J_aP_1J_a}(r_{k\pm1})\\
			&=\sigma_{P_1}(r_k)+a+1
			-\sigma_{P_1}(a+1-r_{k\pm1})\\
			&=a+1.
		\end{aligned} $$
		
		\item The two arcs are connected by a slash line joining the column endpoint of the first arc in $C_1$ to the row endpoint of the second arc in $R_3$. Then
		$$ c_k=r_{k\pm1}. $$
		Since $P_3Q_1=I_b$, we have $Q_1^T=P_3$, and hence
		$$ c'_k =\sigma_{Q_1^T}(c_k) =\sigma_{P_3}(r_{k\pm1})=r'_{k\pm1}. $$
	\end{itemize}
	In all three cases, the endpoint pairings are preserved. Moreover, since $P$ and $Q$ are block diagonal, the corresponding entries remain in the same submatrices. Thus, tracing the corresponding arcs in the same direction preserves both the signed $X$-blocks and the intervening $Y$-letters. Consequently, $P^TMQ^T$ and $M$ determine the same cyclic relator, possibly with different starting points.
\end{proof}


\begin{example}
	For the presentation
	$$\langle X,Y \,|\, R(X,Y)=X^6Y\Xm^7 YX^6Y\Xm^7 YX^6Y\Xm Y\Xm Y\Xm Y\rangle,$$
	We have computed the transition matrix
	$$N=\strx{cc:ccc:ccc}{
		&&&&&6&&\\
		&&&&&&6\lambda^2&\\
		&&&&&&&6\lambda^4\\
		\hdashline
		&&&7\lambda^3&&&&\\
		&&&&7\lambda&&&\\
		\lambda^7&&&&&&&\\
		\hdashline
		&\lambda^6&&&&&&\\
		&&\lambda^5&&&&&\\}$$
	in Example \ref{eg:D(3,2,27,30)} and the immersed transition matrix
	$$M=\strx{cc:ccc:ccc}{
		&&&&&6\lambda&&\\
		&&&&&&&6\lambda^5\\
		&&&&&&6\lambda^3&\\
		\hdashline
		&&&&7\lambda^2&&&\\
		&&&7\lambda^4&&&&\\
		&1&&&&&&\\
		\hdashline
		&&\lambda^6&&&&&\\
		\lambda^7&&&&&&&\\}$$ 
	in Example \ref{eg:M for D(3,2,27,30)}.
	We now apply Theorem \ref{thm:criterion for hnf} to verify that this presentation is geometric. Note that $ \vec{k}=(3,2,3) $, the torque number $l$ from $M$ to $N$ can be found by solving the following system of congruences 
	$$\begin{cases}
		3l=18-13\ & \pmod 8,\\
		2l=4-6 & \pmod 8,\\
		3l=6-9 & \pmod 8,\\
		3l=6-9 & \pmod 8,\\
		2l=11-13 & \pmod 8,
	\end{cases} $$
	Its unique solution is $l=7$, which also satisfies the blockwise matching condition in Definition \ref{def:torquenumber}. The corresponding permutation matrices $P$ and $Q$ are given by
	$$P=\strx{ccc:ccc:cc}{
		1&&&&&&&\\
		&&1&&&&&\\
		&1&&&&&&\\
		\hdashline
		&&&&1&&&\\
		&&&1&&&&\\
		&&&&&1&&\\
		\hdashline
		&&&&&&&1\\
		&&&&&&1&\\},\qquad
	Q=\strx{cc:ccc:ccc}{
		&1&&&&&&\\
		1&&&&&&&\\
		\hdashline
		&&1&&&&&\\
		&&&1&&&&\\
		&&&&1&&&\\
		\hdashline
		&&&&&1&&\\
		&&&&&&1&\\
		&&&&&&&1\\}.$$
	Both $ P $ and $ Q $ are non-degenerate and have the required block structures.
	Moreover, the following equations
	$$JP_2J=\mtrx{p}{&&1\\&1&\\1&&}\mtrx{p}{&1&\\1&&\\&&1}\mtrx{p}{&&1\\&1&\\1&&}=\mtrx{p}{1&&\\&&1\\&1&}=P_1,$$
	$$JQ_2J=J^2=I=Q_3,$$
	$$Q_1P_3=\mtrx{p}{&1\\1&}\mtrx{p}{&1\\1&}=I$$
	hold. Hence, the presentation is geometric by Theorem \ref{thm:criterion for hnf}.
\end{example}

\begin{remark}
	The congruences in Proposition \ref{prop:torque number} restrict the possible values of $l$. By Lemma \ref{lm:P,Q expression from M,N} and the argument in Proposition \ref{prop:torque number}, these congruences are automatically satisfied whenever the matrices $P$ and $Q$ defined in \eqref{eq:expression of P,Q} are non-degenerate and have the block diagonal forms specified in Theorem \ref{thm:criterion for hnf}.
\end{remark}

\begin{example}\label{eg:presentation with R_N != R}
	For the presentation 
	$$ \pi = \langle X,Y \,|\, R(X,Y) = X^3\Ym_1\Xm^3\Ym_2 X^4\Ym_3\Xm^3 \textcolor{red}{Y_4}X^3Y_5\Xm Y_6\Xm Y_7 \Xm Y_8 \rangle. $$
	The possible formal diagram is $ D(3,2,(1,4,3), (3,1,4)) $ (or say $ D(3,2,11,14) $). The process in Proposition \ref{prop:transition matrix} gives
	$$N=\strx{cc:ccc:ccc}{
		&&&&3&&&\\
		&&&&&3\lambda&&\\
		&&&&&&3\lambda^3&\\
		\hdashline
		&&&&&&&3\lambda^4\\
		&&&4\lambda^2&&&&\\
		\lambda^7&&&&&&&\\
		\hdashline
		&\lambda^6&&&&&&\\
		&&\lambda^5&&&&&\\}.$$
	However, the relator read from the matrix $N$ is
	$$R_N(X,Y)=X^3\Ym_1\Xm^3\Ym_2 X^4\Ym_3\Xm^3\textcolor{red}{\Ym_4}X^3Y_5\Xm Y_6\Xm Y_7 \Xm Y_8.$$
	The only difference between $R$ and $R_N$ is the sign of the fourth $Y$-letter (marked in red). Thus, the presentation $ \pi $ does not arise from a standard diagram, i.e., $\pi$ is not geometric.
	
	Alternatively, we can verify this using the immersed transition matrix $M$, given by
	$$M=\strx{cc:ccc:ccc}{
		&&3\lambda&&&&&\\
		&&&&&&&3\lambda^2\\
		&&&&&3\lambda^5&&\\
		\hdashline
		&&&&&&3\lambda^4&\\
		&&&4\lambda^3&&&&\\
		&1&&&&&&\\
		\hdashline
		&&&&\lambda^6&&&\\
		\lambda^7&&&&&&&\\}.$$
	If $\pi$ is geometric, Proposition \ref{prop:torque number} would give the following system of congruences:
	$$\begin{cases}
		3l=18-13\ & \pmod 8,\\
		1l=2-3 & \pmod 8,\\
		4l=8-12 & \pmod 8,\\
		3l=4-8 & \pmod 8,\\
		2l=11-13 & \pmod 8.
	\end{cases}$$
	However, this system has no solution. Indeed, the second congruence gives $l=7$, which does not satisfy the fourth congruence. Therefore, $\pi$ is not geometric.
\end{example}

\begin{example} Consider the presentation
	$$\langle X,Y \,|\, R(X,Y)=XY\Xm YX^2Y\Xm^2\Ym X^2Y\Xm Y\rangle.$$
	The corresponding formal diagram is $ D(3, 0,(1,2,1),(2,3,1)) $. Compute $$N=\strx{ccc:ccc}{
		&&&&&1\\
		&&2\lambda^2&&&\\
		&&&2\lambda^3&&\\
		\hdashline
		&&&&2\lambda^4&\\
		\lambda&&&&&\\
		&\lambda^5&&&&\\}, \quad
		M=\strx{ccc:ccc}{
		&&&\lambda&&\\
		&2\lambda^4&&&&\\
		&&&&2\lambda^3&\\
		\hdashline
		&&\lambda^2&&&\\
		&&&&&2\lambda^5\\
		1&&&&&\\}.$$
	Since $h_1=h_3=1$ and $\vec k=(2,3,1)$, if $\pi$ were geometric, Proposition \ref{prop:torque number} would imply that $l$ satisfies the following system of congruences: 
	$$\begin{cases}
		(2+1) l=6-3\ & \pmod 6,\\
		3l=9-12 & \pmod 6,\\
		3l=5-8 & \pmod 6,
	\end{cases} $$
	The solutions are $ l=1,3,5 $. Comparing the nonzero entries of $\lambda^lM$ and $N$, we find that only $l=5$ gives non-degenerate matrices $P$ and $Q$. These are the unique permutation matrices satisfying $\lambda^5M=PNQ$, given by
	$$P=\strx{ccc:ccc}{
		1&&&&&\\
		&&1&&&\\
		&1&&&&\\
		\hdashline
		&&&&1&\\
		&&&1&&\\
		&&&&&1\\},\qquad 
	Q=\strx{ccc:ccc}{
		&&1&&&\\
		1&&&&&\\
		&&&&1&\\
		\hdashline
		&1&&&&\\
		&&&&&1\\
		&&&1&&\\}.$$
	Although $P$ has the required block structure and satisfies $P_1=J_3P_2J_3$, the matrix $Q$ does not have the required block structure. Hence, the conditions of Theorem \ref{thm:criterion for hnf} are not satisfied, and the presentation is not geometric.
\end{example}


\newpage


\begin{thebibliography}{10}
	
	\bibitem{ACS21}
	Antonio Alfieri, Daniele Celoria and Andr\'as Stipsicz. 
	\newblock Upsilon invariants from cyclic branched covers. 
	\newblock {\em Studia Scientiarum Mathematicarum Hungarica. Combinatorics,
		Geometry and Topology (CoGeTo)}, 58(4), 457--488, 2021.
	
	
	\bibitem{BZ23}
	Fraser Binns and Hugo Zhou. 
	\newblock (1,1) almost L-space knots. 
	\newblock {\em Indiana University Mathematics Journal}, 74(5):1257–1291, 2025.
	
	\bibitem{Fuj96}
	Hirozumi Fujii. 
	\newblock Geometric indices and the Alexander polynomial of a knot. 
	\newblock {\em Proceedings of the American Mathematical Society}, 124(9):2923–2933, 1996.
	
	
	\bibitem{GMM05}
	Hiroshi Goda, Hiroshi Matsuda and Takayuki Morifuji.
	\newblock Knot Floer homology of (1,1)-knots,
	\newblock {\em Geometriae Dedicata}, 112(1):197-214, 2005.
	
	\bibitem{Him24}
	Keisuke Himeno.
	\newblock New family of hyperbolic knots whose {U}psilon invariants are convex,
	\newblock {\em Topology and its Applications}, 373:109441, 2025.
	
	\bibitem{GLV18}
	Joshua Evan Greene, Sam Lewallen, and Faramarz Vafaee.
	\newblock (1,1) L-space knots. 
	\newblock {\em Compositio Mathematica}, 154(5):918–933, 2018.
	
	\bibitem{HO05}
	Matthew Hedden and Philip Ording.
	\newblock The Ozsv\'ath-Szab\'o and Rasmussen concordance invariants are not equal,
	\newblock {\em American Journal of Mathematics}, 130(2):441--453, 2008.
	
	\bibitem{HWY23}
	Matthew Hedden, Jiajun Wang, and Xiliu Yang.
	\newblock Knot Floer homology and the fundamental group of $ (1,1) $ knots.
	\newblock {\em Pacific Journal of Mathematics}, 333(1):81–113, 2024.
	
	\bibitem{KM10}
	Peter Kronheimer and Tomasz Mrowka.
	\newblock Knots, sutures, and excision.
	\newblock{\em Journal of Differential Geometry}, 84(2):301–-364, 2010.
	
	\bibitem{Lip06}
	Robert Lipshitz.
	\newblock A cylindrical reformulation of Heegaard Floer homology, 
	\newblock {\em Geometry \& Topology}, 10(2):955–1096, 2006.

	\bibitem{LY22}
	Zhenkun Li, Fan Ye.
	\newblock Instanton Floer homology, sutures, and Heegaard diagrams.
	\newblock {\em Journal of Topology}, 15(1):39-107, 2022.
		
	\bibitem{LY23}
	Zhenkun Li, Fan Ye.
	\newblock Instanton Floer homology, sutures, and Euler characteristics.
	\newblock {\em Quantum Topology}, 14(2):201–284, 2023.
	
	
	\bibitem{Nie19}
	Zipei Nie. 
	\newblock Topologically slice (1,1)-knots which are not smoothly slice. 
	\newblock {\em arXiv:1901.07774 [math.GT]}, 2019.
	
	
	\bibitem{OS01a}
	Peter Ozsv\'{a}th and Zolt\'{a}n Szab\'{o}.
	\newblock Holomorphic disks and topological invariants for closed three-manifolds.
	\newblock {\em Annals of Mathematics. Second Series}, 159(3):1027--1158, 2004.
	
	\bibitem{OS01b}
	Peter Ozsv\'{a}th and Zolt\'{a}n Szab\'{o}.
	\newblock Holomorphic disks and three-manifold invariants: properties and applications.
	\newblock {\em Annals of Mathematics. Second Series}, 159(3):1159--1245, 2004.
	
	\bibitem{OS04a}
	Peter Ozsv{\'a}th and Zolt{\'a}n Szab{\'o}.
	\newblock Holomorphic disks and knot invariants.
	\newblock {\em Advances in Mathematics}, 186(1):58--116, 2004.
	
	\bibitem{Ras02}
	Jacob Rasmussen.
	\newblock Floer homology of surgeries on two-bridge knots,
	\newblock {Algebraic \& Geometric Topology}, 2(2):757--789, 2002.
	
	\bibitem{Ras03}
	Jacob Rasmussen.
	\newblock {\em Floer homology and knot complements}.
	\newblock ProQuest LLC, Ann Arbor, MI, 2003.
	\newblock Thesis (Ph.D.)--Harvard University.
	
	\bibitem{Ras05}
	Jacob Rasmussen.
	\newblock Knot polynomials and knot homologies.
	\newblock In {\em  Geometry and Topology of Manifolds}, volume 47 of {\em Fields Institute Communications}, pages 261–280. American Mathematical Society, Providence, RI, 2005.
	

	\bibitem{Ye23}
	Fan Ye.
	\newblock Constrained knots in lens spaces.
	\newblock {\em Algebraic \& Geometric Topology}, 23(3):1097-1166, 2023.
		
	
\end{thebibliography}
\end{document}